\documentclass[reqno]{amsart}
\usepackage[margin=1in]{geometry}
\usepackage{amsmath, amssymb, amsthm, mathtools, amsfonts, bbm}
\usepackage[utf8]{inputenc}
\usepackage[all]{xy}
\usepackage{graphicx, epsfig, wrapfig}
\usepackage{multirow, makecell, diagbox}
\usepackage{enumerate, xcolor, color}
\usepackage[inline]{enumitem}
\usepackage[colorlinks,allcolors=blue]{hyperref} 
\usepackage{cleveref}
\crefname{claim}{claim}{claims}
\Crefname{claim}{Claim}{Claims}
\usepackage{appendix,pdfsync}
\usepackage{float}
\usepackage{setspace}
\usepackage{xpatch}
\usepackage{subcaption}
\usepackage{pst-node}
\usepackage{tikz-cd}
\usetikzlibrary{positioning}
\usetikzlibrary{shapes,arrows}
\usepackage{tikz}
\usepackage{verbatim}

\tikzset{
	gvertex/.style={circle, fill=black, inner sep=0pt, minimum size=2.5pt},
	glabel/.style={font=\fontsize{5}{5}\selectfont, inner sep=1pt}
}

\newtheorem{theorem}{Theorem}[section]
\newtheorem{proposition}[theorem]{Proposition}
\newtheorem{conjecture}[theorem]{Conjecture}
\newtheorem{corollary}[theorem]{Corollary}
\newtheorem{lemma}[theorem]{Lemma}
\newtheorem{claim}[theorem]{Claim}
\newtheorem{question}[theorem]{Question}
\newtheorem{remark}[theorem]{Remark}

\theoremstyle{definition}
\newtheorem{definition}[theorem]{Definition}

\AddToHook{env/proposition/begin}{\crefalias{theorem}{proposition}}
\AddToHook{env/proposition/end}{\crefalias{proposition}{theorem}}
\AddToHook{env/conjecture/begin}{\crefalias{theorem}{conjecture}}
\AddToHook{env/conjecture/end}{\crefalias{conjecture}{theorem}}
\AddToHook{env/corollary/begin}{\crefalias{theorem}{corollary}}
\AddToHook{env/corollary/end}{\crefalias{corollary}{theorem}}
\AddToHook{env/lemma/begin}{\crefalias{theorem}{lemma}}
\AddToHook{env/lemma/end}{\crefalias{lemma}{theorem}}
\AddToHook{env/claim/begin}{\crefalias{theorem}{claim}}
\AddToHook{env/claim/end}{\crefalias{claim}{theorem}}
\AddToHook{env/question/begin}{\crefalias{theorem}{question}}
\AddToHook{env/question/end}{\crefalias{question}{theorem}}
\AddToHook{env/remark/begin}{\crefalias{theorem}{remark}}
\AddToHook{env/remark/end}{\crefalias{remark}{theorem}}
\AddToHook{env/definition/begin}{\crefalias{theorem}{definition}}
\AddToHook{env/definition/end}{\crefalias{definition}{theorem}}
\AddToHook{env/example/begin}{\crefalias{theorem}{example}}
\AddToHook{env/example/end}{\crefalias{example}{theorem}}

\newcommand{\mdg}{M(\Delta_3(\mathcal{L}_n^t))}
\newcommand{\mcl}[1]{\mathcal{#1}}
\newcommand{\Fpq}[2]{{F_q({#1},{#2})}}
\newcommand{\Falbt}[2]{{F({#1},{#2})}}
\def\al{\alpha}
\def\bt{\beta}
\def\gm{\gamma}
\def\s{\sigma}
\def\P{\Psi}
\def\lo{\prec_{L}}
\def\so{\prec_{S}}
\def\A{\mcl{A}}
\def\B{\mcl{B}}
\def\C{\mcl{C}}
\def\Sp{\mcl{S}}
\def\AB{\A\sqcup\B}
\def\BC{\B\sqcup\C}
\def\ABC{\A\sqcup\B\sqcup\C}

\begin{document}

\title{Shellability of $3$-cut complexes of circular and M\"obius ladders}

\author{Pratiksha Chauhan}
\address{School of Mathematical and Statistical Sciences, IIT Mandi, India}
\email{d22037@students.iitmandi.ac.in\\samir@iitmandi.ac.in}

\author{Samir Shukla}


\begin{abstract}
    For a positive integer $k$, the $k$-cut complex $\Delta_k(G)$ of a graph $G$ is the simplicial complex whose facets are the $(|V(G)|-k)$-subsets $\s$ of the vertex set $V(G)$ of $G$ such that the induced subgraph $G[V(G)\setminus \s]$ is disconnected. Let $P_2\square C_n$ denote the circular ladder, which is the Cartesian product of the path graph $P_2$ and the cycle graph $C_n$, and let $M_{2n}$ denote the M\"obius ladder on $2n$ vertices. Recently, Agarwal et al.\ determined the homotopy types of $\Delta_k(P_2\square C_n)$ and $\Delta_k(M_{2n})$ for $n\ge 5$ and $3\le k\le 2n-5$. They asked whether these complexes are shellable. In this article, we answer this question affirmatively for $k=3$. We prove that $\Delta_3(P_2\square C_n)$ and $\Delta_3(M_{2n})$ are shellable for $n\ge 5$ by providing an explicit shelling order on their facets. Moreover, we characterize and count the spanning facets for this shelling order to obtain $\Delta_3(P_2\square C_n)\simeq\Delta_3(M_{2n})\simeq \bigvee_{2n^2-8n+1}\mathbb{S}^{2n-4}$. This gives another proof of the result of Agarwal et al.\ for $k=3$.
\end{abstract}

\maketitle

\section{Introduction}\label{section:introduction}

Throughout this article, all graphs are finite and simple ({\it i.e.}, without loops or multiple edges). For a graph $G$, we write $V(G)$ and $E(G)$ for its vertex set and edge set, respectively.

Simplicial complexes associated with graphs, called graph complexes, are a central object of study in topological combinatorics. These complexes are constructed using certain properties of the underlying graph. Classical examples are the neighborhood complex \cite{Bjorner2003,Lovasz1978,Samir2016}, the independence complex \cite{Barmak2013,SSA2021, Meshulam_domination}, the clique complex \cite{Adamaszek_2013, Aharoni_Berger_Meshulam, Clique_line_2022} and the matching complex \cite{Bjorner1994,Wachs2001,Wachs2007}. Their simplices are the vertex sets with a common neighbor, the independent sets, the cliques and the matchings of the graph, respectively.

In this article, we study a more recent family of graph complexes, namely the cut complexes. 
For a positive integer $k$,  the {\it $k$-cut complex} $\Delta_k(G)$ of a graph $G$ is the simplicial complex whose facets (maximal simplices) are $\s \subseteq V(G)$ such that $|\s| = |V(G)|-k$ (where $|\cdot |$ denotes cardinality) and the induced subgraph $G[V(G) \setminus \s]$ is disconnected. These complexes first appeared in the master's thesis of Denker \cite{Denker2018} in connection with a theorem of Fr\"oberg in commutative algebra, and were later studied in detail by Bayer et al.\ \cite{Bayer2024Cutcomplex,bayer2025topology}.

Let $\Delta$ be a simplicial complex whose Stanley–Reisner ideal $I_{\Delta}$ is generated by quadratic square-free monomials. Fr{\"o}berg's theorem \cite[Theorem 1]{Froberg1990} states that $I_{\Delta}$ has a $2$-linear resolution if and only if $\Delta$ is the clique complex\footnote{The clique complex of a graph $G$ is the simplicial complex whose simplices are $\sigma \subseteq V(G)$ such that the induced subgraph $G[\sigma]$ is a complete graph.} of a chordal graph.  Eagon and Reiner \cite{Eagon1998} reformulated this theorem in terms of the Alexander dual of the clique complex of a graph $G$. They proved that $G$ is chordal if and only if the Alexander dual of its clique complex is Cohen–Macaulay, which holds if and only if the Alexander dual is vertex decomposable. For the definitions of Cohen--Macaulay and vertex decomposable complexes, see~\cite[Section 11]{bjorner1996}. Observe that $\Delta_2(G)$ is the Alexander dual of the clique complex of $G$. Since a pure vertex decomposable complex is shellable (see \Cref{definition:shellability}) and a pure shellable complex is Cohen--Macaulay, the result of Eagon and Reiner implies that \begin{equation}\label{equation:equivalence}
    G  \ \text{is chordal} \Longleftrightarrow  \Delta_2(G) \  \text{is shellable}.
\end{equation} 
This relation motivates the study of cut complexes. Fr{\"o}berg's theorem focuses on ideals generated by degree-two monomials. Consideration of higher-degree monomials leads to the cut complexes $\Delta_k(G)$ for $k \geq 3$, as natural generalizations of $\Delta_2(G)$ (see \cite[Section 1]{Bayer2024Cutcomplex}).

In view of \eqref{equation:equivalence}, it is natural to ask for which graphs $G$ the complexes $\Delta_k(G)$ are shellable when $k \ge 3$.
This article focuses on the shellability of the 3-cut complexes of circular and M\"obius ladders. Shellability is a strong combinatorial property of a simplicial complex and has several important topological consequences. In particular, a pure shellable complex is homotopy equivalent to a wedge of spheres of its top dimension (see \Cref{theorem:wedge}).  The notion of shellability first proved to be useful in the study of polytopes \cite{Bruggesser_Mani_1972, McMullen_1970}. It has found applications in many other areas, including the study of posets \cite{Bjorner_Cohen_1980, Bjorner_lexicographically_1983}, Coxeter groups \cite{Bjorner_Coxeter_1984,Bruhat_order_1982}, subgroup lattices \cite{Welker_1994} and graph complexes  \cite{Woodroofe2009, Ziegler_chessboard_1994}.

Several families of graphs are known to have shellable $k$-cut complexes for general $k$. In~\cite{Bayer2024Cutcomplex}, Bayer et al.\ characterized the complete bipartite graphs, and more generally the complete multipartite graphs, whose $k$-cut complexes are shellable. Moreover, they proved that the $k$-cut complexes of cycle graphs are shellable for $k \geq 3$. In a subsequent article~\cite{bayer2025topology}, they showed that the cut complexes of squared path graphs are shellable. Chandrakar et al.~\cite{chandrakar2024topology} proved that the $k$-cut complexes of the $2 \times n$ grid graphs are shellable for $3 \leq k \leq 2n-3$. For $k=3$, it was shown in~\cite{Bayer2024Cutcomplex} that $\Delta_3(G)$ is shellable for every chordal graph $G$, while for each $k \geq 4$ there is a chordal graph whose $k$-cut complex is not shellable. Besides chordal graphs, the shellability of $3$-cut complexes has been proved for grid graphs~\cite{bayer2025topology}, squared cycle graphs~\cite{Shellability_squaredcycles}, powers of cycle graphs~\cite{Shellability_poweredcycles} and hexagonal grid graphs~\cite{chandrakar2026hexagonal}.

Grid graphs are examples of Cartesian products of graphs. The \textit{Cartesian product} of graphs $G$ and $H$, denoted by $G \square H$, is the graph with $V(G \square H) = V(G) \times V(H)$ and $\{(u_1,v_1), (u_2,v_2)\} \in E(G \square H)$ if and only if either $u_1=u_2$ and $\{v_1,v_2\} \in E(H)$, or $v_1=v_2$ and $\{u_1,u_2\}\in E(G)$. 

For $n\ge 1$, let $P_n$ and $K_n$ denote the path graph and the complete graph on $n$ vertices, respectively, and for $n\ge 3$, let $C_n$ denote the cycle graph on $n$ vertices. Observe that the $m\times n$ grid graph is the Cartesian product $P_m\square P_n$. Bayer et al.~\cite{bayer2025topology} determined the homotopy types of $\Delta_k(P_m\square P_n)$ for $k\in\{3,4\}$, and Chandrakar et al.~\cite{chandrakar2024topology} studied $\Delta_k(P_2\square P_n)$ for general $k$. In~\cite{Shukla_Chauhan_Vinayak_2025}, the authors determined the homotopy types of $\Delta_2(K_m\square P_n)$ and $\Delta_2(K_m\square C_n)$.  They further computed the homology groups of the $3$-cut complexes of $K_m\square C_n$ for small values of $m$ and $n$ using SageMath. For $m=2$, they proposed the following conjecture.

\begin{conjecture}[{\cite[Conjecture~4.6 (ii)]{Shukla_Chauhan_Vinayak_2025}}]\label{conjecture:homology_Cn_P2}
	For $n \ge 5$,
	$$\tilde{H}_i(\Delta_3(K_2 \square C_n)) =
		\begin{cases}
			\mathbb{Z}^{2n^2-8n+1} & \text{if } i = 2n-4,\\
			0 & \text{otherwise.}
		\end{cases}$$
\end{conjecture}

Since $K_2=P_2$, the graph $K_2\square C_n$ is the circular ladder $P_2\square C_n$. It is obtained from the grid graph $P_2\square P_n$ by joining the two end vertices of each copy of $P_n$ by an edge. If we instead join the first vertex of each copy of $P_n$ to the last vertex of the other copy, then we get the M\"obius ladder $M_{2n}$ on $2n$ vertices (see \Cref{definition:Mobius_ladder}). Let $\mathcal{L}_n^0:=P_2\square C_n$ and $\mathcal{L}_n^1:=M_{2n}$. Both $\mathcal{L}_n^0$ and $\mathcal{L}_n^1$ are cubic ({\it i.e.}, $3$-regular) graphs. Moreover, $M_{2n}$ is a $3$-regular circulant graph, and $P_2\square C_n$ is a Cayley graph of the dihedral group of order $2n$ (see \Cref{section:preliminaries} for the definitions of circulant and Cayley graphs).  It is well known that, for $n\ge3$, every connected $3$-regular circulant graph  on $2n$ vertices is isomorphic to either $M_{2n}$ or $P_2 \square C_n$  \cite{Davis_2022}.

 Recently, Agarwal et al.~\cite{Agarwal_ladders_2026} determined the homotopy type of $\Delta_k(\mathcal{L}_n^t)$ for $t\in\{0,1\}$, $n\ge 5$ and $3\le k\le 2n-5$. They showed that these complexes are homotopy equivalent to wedges of spheres of dimension $2n-k-1$. In particular, their result for $k=3$ and $t=0$ proves \Cref{conjecture:homology_Cn_P2}. For $k=3$ and $t=1$, their result was also proved by Abdullayev~\cite{Abdullayev_Mobius_2026}, who included the case $n = 4$. The proofs in \cite{Agarwal_ladders_2026} and \cite{Abdullayev_Mobius_2026} use discrete Morse theory and elementary collapses on the Alexander dual, respectively.
Based on a computer search for $n\in\{5,6\}$, Agarwal et al.\ asked whether the complexes $\Delta_k(\mathcal{L}_n^t)$ are shellable for $t\in\{0,1\}$, $n\ge 5$ and $3\le k\le 2n-5$ \cite[Question~9.3]{Agarwal_ladders_2026}. Here, we give an affirmative answer to this question for $k=3$. The main result is the following.

\begin{theorem}\label{theorem:main_ladders}
	Let $n\ge 5$ and $t\in\{0,1\}$. Then $\Delta_3(\mathcal{L}_n^t)$ is shellable. Moreover,
	$$\Delta_3(\mathcal{L}_n^t)\simeq \bigvee_{2n^2-8n+1}\mathbb{S}^{2n-4}.$$
\end{theorem}
For $k=3$, \Cref{theorem:main_ladders} gives another proof of~\cite[Theorem~1.1]{Agarwal_ladders_2026}, and hence of the result of Abdullayev~\cite{Abdullayev_Mobius_2026} for $n\ge 5$.

To prove \Cref{theorem:main_ladders}, we construct an explicit order on the facets of $\Delta_3(\mathcal{L}_n^t)$ and show that it is a shelling order. Since $\mathcal{L}_n^0$ and $\mathcal{L}_n^1$ differ only in two edges, we treat both graphs together. We then characterize and count the spanning facets for this shelling order, which gives the number of spheres in the wedge.

This article is organized as follows. In \Cref{section:preliminaries}, we present some basic definitions and results from graph theory and simplicial complexes.  \Cref{section:mainproof_ladders} deals with the proof of \Cref{theorem:main_ladders}. We define an order on the facets of  $\Delta_3(\mathcal{L}_n^t)$, and in \Cref{subsection:shelling_order_ladders}, we show that this order is a shelling order. The spanning facets for this shelling order are characterized and counted in \Cref{subsection:spanning_ladders}. Finally, in \Cref{section:conclusion}, we discuss the conclusions and future directions.

\section{Preliminaries}\label{section:preliminaries}

In this section, we recall some basic definitions and results.

\subsection{Graphs}\label{subsection:graph}
A \textit{graph} $G$ is a pair $(V(G), E(G))$, where $V(G)$ is the set of vertices of $G$, and the set of edges $E(G)$ is a set of $2$-subsets of $V(G)$. For any $u,v\in V(G)$, we say that $u$ and $v$ are \textit{adjacent} if $\{u,v\} \in E(G)$. We write $u\sim v$ if $u$ and $v$ are adjacent, and $u\nsim v$ otherwise. A \textit{subgraph} $H$ of $G$ is a graph with $V(H) \subseteq V(G)$ and $E(H) \subseteq E(G)$. For a subset $U \subseteq V(G)$, the \textit{induced subgraph} $G[U]$ is the subgraph with $V(G[U]) = U$ and $E(G[U]) = \{\{a, b\} \in E(G) \ | \ a, b \in U\}$. 

For $u,v\in V(G)$, a {\it path} from $u$ to $v$ is a sequence of distinct vertices $u=v_0,v_1, \ldots, v_r=v$ such that $v_i \sim v_{i+1}$ for all $0 \le i\le r-1$.
A graph is \textit{connected} if there exists a path between each pair of its vertices; otherwise, it is \textit{disconnected}. The graph with the empty set $\emptyset$ as its set of vertices is considered connected.

\begin{figure}[ht]
	\centering
	\def\ro{1.15}
    \def\ri{0.72}
\begin{subfigure}[b]{0.45\textwidth}
	\centering
\begin{tikzpicture}
	\foreach \i in {0,...,11}
		\node[gvertex, label={[glabel]120-30*\i:$\i$}] (\i) at (120-30*\i:\ro) {};
	
	\foreach \i/\j in {0/1,1/2,2/3,3/4,4/5,5/6,6/7,7/8,8/9,9/10,10/11,11/0}
		\draw (\i) -- (\j);
	
	\foreach \i/\j in {0/6,1/7,2/8,3/9,4/10,5/11}
		\draw (\i) -- (\j);
\end{tikzpicture}
	\caption{$C_{12}$ with opposite vertices joined}
	\label{fig:M12_cycle}
\end{subfigure}
	\hfill
\begin{subfigure}[b]{0.45\textwidth}
	\centering
\begin{tikzpicture}
	\foreach \i/\a in {0/150,1/90,2/30,3/-30,4/-90,5/-150}
		\node[gvertex, label={[glabel]\a:$\i$}] (\i) at (\a:\ro) {};
	\foreach \i/\a/\p in {6/150/-5,7/90/-90,8/30/-177,9/-30/-185,10/-90/90,11/-150/10}
		\node[gvertex, label={[glabel]\p:$\i$}] (\i) at (\a:\ri) {};

	\foreach \i/\j in {0/1,1/2,2/3,3/4,4/5,5/6,6/7,7/8,8/9,9/10,10/11,11/0}
		\draw (\i) -- (\j);
    
	\foreach \i/\j in {0/6,1/7,2/8,3/9,4/10,5/11}
		\draw (\i) -- (\j);
\end{tikzpicture}
	\caption{$P_2\square P_6$ together with two crossing edges}
	\label{fig:M12_ladder}
\end{subfigure}\vskip-.15cm
	\caption{Two isomorphic forms of the M\"obius ladder $M_{12}$}
	\label{fig:M12}
\end{figure}
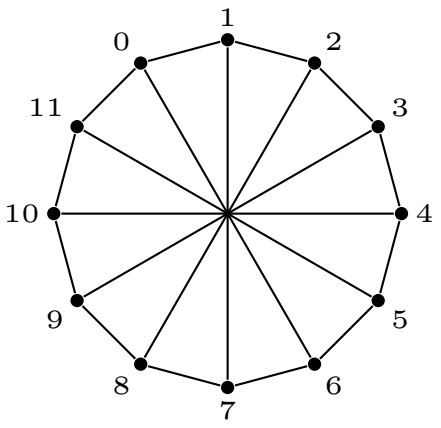
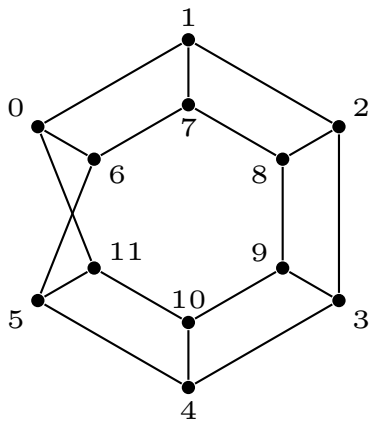

\begin{definition}\label{definition:Mobius_ladder}
	Let $n \ge 3$. The \textit{M\"obius ladder} $M_{2n}$ is the graph with $V(M_{2n}) = \{0, 1, \ldots, 2n-1\}$ and
	$$E(M_{2n}) = \{\{i, i+1\ (\text{mod $2n$})\} \ | \ 0 \le i \le 2n-1\} \cup \{\{i, i+n\} \ | \ 0 \le i \le n-1\}.$$
\end{definition}
Observe that $M_{2n}$ consists of the cycle graph $C_{2n}$ together with the edges joining each pair of opposite vertices. Moreover, it is isomorphic to the graph obtained from the grid graph $P_2\square P_n$ by joining the first vertex of each copy of $P_n$ to the last vertex of the other copy.
For $n = 6$, these two isomorphic graphs are shown in \Cref{fig:M12}.

\begin{definition}\label{definition:Cayley}
	Let $\Gamma$ be a group, and let $S\subset\Gamma$ be such that the identity element is not in $S$. The \textit{Cayley graph} of $\Gamma$ with respect to $S$ is the graph $G(\Gamma,S)$ with vertex set $\Gamma$, where $\{u, v\}\in E(G(\Gamma,S))$ if and only if $uv^{-1} \in S \cup S^{-1}$. Here, $S^{-1} = \{x^{-1} \ | \ x \in S\}$. Let $\mathbb{Z}_m$ denote  the cyclic group of order $m$. For $m\ge 2$ and $S \subset\mathbb{Z}_m$ such that $0 \notin S$,  the   Cayley graph $G(\mathbb{Z}_m,S)$ is called the \textit{circulant graph}  on the generating set $S$.
\end{definition}

Clearly, $M_{2n}$ is the circulant graph $G(\mathbb{Z}_{2n}, \{1, n\})$. For $n \ge 3$, let $D_n = \langle r, s \ | \ r^n = s^2 = 1, \ srs = r^{-1} \rangle$ denote the dihedral group of order $2n$. The graph $P_2 \square C_n$ is isomorphic to the Cayley graph $G(D_n, \{r, s\})$. Further, if $n$ is odd, then $P_2 \square C_n$ is isomorphic to the circulant graph $G(\mathbb{Z}_{2n}, \{2, n\})$.

We refer the reader to~\cite{bondy1976graph} and~\cite{west} for more details about graphs.

\subsection{Simplicial complexes}

A {\it finite abstract simplicial complex} $\Delta$ is a finite collection of finite sets such that if $\tau \in\Delta$ and $\s \subset \tau$, then $\s \in\Delta$. 
The elements of $\Delta$ are called {\it simplices} of $\Delta$. If $\s \subset \tau$, we say that $\s$ is a {\it face} of $\tau$. The \textit{dimension of a simplex} $\s$ is $|\s|-1$. 
If a simplex has dimension $d$, it is said to be $d$-{\it dimensional}. The $0$-dimensional simplices are called \textit{vertices} of $\Delta$. The \textit{dimension of an abstract simplicial complex} is the maximum of the dimensions of its simplices.  The {\it boundary} of a $d$-dimensional simplex $\sigma $ is the simplicial complex consisting of  all  faces of $\sigma$ of dimension at most $d-1$, and it is denoted by $Bd(\sigma).$

A simplex that is not a face of any other simplex is called a {\it maximal simplex} or \textit{facet}. The set of maximal simplices of $\Delta$ is denoted by $M(\Delta)$. 
A simplicial complex is called {\it pure $d$-dimensional} if all of its maximal simplices are of dimension $d$. A \textit{subcomplex} $\Delta'$ of $\Delta$ is a simplicial complex such that $\sigma\in\Delta'$ implies $\sigma\in\Delta$. 

In this article, we consider any simplicial complex as a topological space, namely, its geometric realization (see \cite{Kozlov2008} for details). For terminology related to algebraic topology, we refer to \cite{hatcher2005algebraic}.

For a set of facets (maximal simplices)  $\sigma_1,\ldots , \sigma_m$, we denote by $\langle\sigma_1,\ldots , \sigma_m\rangle$, the  simplicial complex consisting of all faces  of $\sigma_1,\ldots , \sigma_m$.

\begin{definition}[{\cite[Definition 12.1]{Kozlov2008}}]\label{definition:shellability} 
    A simplicial complex $\Delta$ is called \textit{shellable} if its facets can be arranged in a linear order $F_1, F_2, \ldots, F_j$ in such a way that the subcomplex $\langle F_1,F_2,\ldots,F_{s-1}\rangle\cap\langle F_s\rangle$ is pure and of dimension $(\dim F_s-1)$ for all $2\le s\le j$. Such an ordering of facets is called a \textit{shelling order}.
\end{definition} 

Equivalently, an ordering $F_1, F_2, \ldots, F_j$ of the facets of a simplicial complex $\Delta$ is a \textit{shelling order}  if and only if for any $p, q$ satisfying $1\le p<q\le j$, there exists $1\le r<q$ such that $F_r\cap F_q=F_q\setminus\{u\}$ for some $u\in F_q\setminus F_p$.

For a given shelling order, a facet $F_i$ $(1<i \le j)$ is called {\it spanning} if $Bd(F_i) \subseteq \langle F_1,F_2, \ldots, F_{i-1}\rangle$.
It is easy to check that $F_i$ is a spanning facet if and only if for each $u\in F_i$, there exists $1\le r<i$ such that $F_r \cap F_i=F_i \setminus\{u\}$.

The following theorem can be inferred from \cite[Theorem 12.3]{Kozlov2008}.

\begin{theorem}\label{theorem:wedge}
    Let $\Delta$ be a pure shellable simplicial complex of dimension $d$. Then $\Delta$ has the homotopy type of a wedge of $\bt$ spheres of dimension  $d$, where $\bt$ is the total number of spanning facets for a given shelling order. Hence $\Delta \simeq \bigvee\limits_{\bt} \mathbb{S}^{d}.$
\end{theorem}

\section{Proof of \Cref{theorem:main_ladders}}\label{section:mainproof_ladders}

Throughout this section, we fix $n\ge 5$ and $t\in\{0,1\}$. Recall that $\mathcal{L}_n^t$ is the circular ladder $P_2\square C_n$ if $t=0$, and the M\"obius ladder $M_{2n}$ if $t=1$. The proof of \Cref{theorem:main_ladders} consists of two parts. First, we construct an order on the facets of $\Delta_3(\mathcal{L}_n^t)$ and prove that it is a shelling order. We then show that this shelling order has exactly $2n^2-8n+1$ spanning facets, which gives the number of spheres in the wedge in the homotopy type of $\Delta_3(\mathcal{L}_n^t)$.

Before proceeding to the main proof, we introduce some notation and prove a few results that will be used later.

Define $\omega_t:=2n-1+t$ and $\omega_t':=2n-t$. Note that $\{\omega_t,\omega_t'\}=\{2n-1,2n\}$. We label the vertices of $\mathcal{L}_n^t$ by $1,2,\ldots,2n$ (see \Cref{fig:Gn}) in such a way that
\begin{align*}
	E(\mathcal{L}_n^t)=\ &\big\{\{2j-1,2j\}\ |\ 1\le j\le n\big\}\cup\big\{\{u,u+2\}\ |\ 1\le u\le 2n-4\big\}\\
	&\cup\big\{\{1,2n-1\},\{2,2n\},\{2n-3,\omega_t\},\{2n-2,\omega_t'\}\big\}.
\end{align*}

\begin{figure}[H]
	\centering
	\def\ro{1.15}
    \def\ri{0.72}
\begin{subfigure}[b]{0.45\textwidth}
	\centering
\begin{tikzpicture}[v/.style={gvertex, label distance=5pt}]
	\foreach \k/\o/\e/\s/\t in {1/1/2/0pt/0pt, 2/3/4/0pt/0pt, 3/5/6/0pt/0pt, 4/7/8/2.5pt/0pt,
    5/{2n-5}/{2n-4}/-14pt/-1pt, 6/{2n-3}/{2n-2}/0pt/-3pt, 7/{2n-1}/{2n}/-2pt/0pt}{
	\pgfmathsetmacro{\a}{90-360/7*(\k-1)}
	\pgfmathsetmacro{\b}{\a+180}
	\node[v, label={[glabel]\a:$\o$}] (o\k) at (\a:\ro) {};
	\node[v, label={[glabel, xshift=\s, yshift=\t]\b:$\e$}] (e\k) at (\a:\ri) {};
	\draw (o\k) -- (e\k);
    }
	\foreach \k/\l in {1/2, 2/3, 3/4, 5/6, 6/7, 7/1}{
		\draw (o\k) -- (o\l);
		\draw (e\k) -- (e\l);
	}
	\draw[dotted, thick] (o4) -- (o5);
	\draw[dotted, thick] (e4) -- (e5);
\end{tikzpicture}
	\caption{\small $\mathcal{L}_n^0=P_2\square C_n$}
\end{subfigure}
	\hfill
\begin{subfigure}[b]{0.45\textwidth}
	\centering
\begin{tikzpicture}[v/.style={gvertex, label distance=5pt}]
	\foreach \k/\o/\e/\s/\t in {1/1/2/0pt/0pt, 2/3/4/0pt/0pt, 3/5/6/0pt/0pt, 4/7/8/2.5pt/0pt,
    5/{2n-5}/{2n-4}/-14pt/-1pt, 6/{2n-3}/{2n-2}/0pt/-3pt, 7/{2n}/{2n-1}/-2pt/0pt}{
	\pgfmathsetmacro{\a}{90-360/7*(\k-1)}
	\pgfmathsetmacro{\b}{\a+180}
	\node[v, label={[glabel]\a:$\o$}] (o\k) at (\a:\ro) {};
	\node[v, label={[glabel, xshift=\s, yshift=\t]\b:$\e$}] (e\k) at (\a:\ri) {};
	\draw (o\k) -- (e\k);
    }
	\foreach \k/\l in {1/2, 2/3, 3/4, 5/6, 6/7}{
		\draw (o\k) -- (o\l);
		\draw (e\k) -- (e\l);
	}
	\draw[dotted, thick] (o4) -- (o5);
	\draw[dotted, thick] (e4) -- (e5);
	\draw (o7) -- (e1);
	\draw (e7) -- (o1);
\end{tikzpicture}
	\caption{\small $\mathcal{L}_n^1=M_{2n}$}
\end{subfigure}\vskip-.2cm
	\caption{}
	\label{fig:Gn}
\end{figure}

Recall that for any $u, v \in V(\mathcal{L}_n^t)$, the notation $u\sim v$ denotes that the vertices $u$ and $v$ are adjacent in $\mathcal{L}_n^t$. If $u$ and $v$ are not adjacent, then we write $u \nsim v$. 
For $u\in V(\mathcal{L}_n^t)$, let $N(u):=\{v\in V(\mathcal{L}_n^t)\ |\ u\sim v\}$. Moreover, for $U\subseteq V(\mathcal{L}_n^t)$, the notation $(u_1,u_2,\ldots,u_m)$ means that $U=\{u_1,u_2,\ldots,u_m\}$ with $u_1<u_2<\cdots<u_m$.

The following remark describes the adjacency relation in $\mathcal{L}_n^t$ in terms of the above labelling of vertices.

\begin{remark}\label{remark:adjacency_of_vertices}
	Let $u,v\in V(\mathcal{L}_n^t)$ with $u<v$. Then $u\sim v$ if and only if one of the following holds:
\begin{enumerate}[label=(\roman*)]
	\item\label{adj_1} $v=u+2$ and $u\le 2n-4$.
	\item\label{adj_2} $u$ is odd and $v=u+1$.
	\item\label{adj_3} $(u,v)\in\{(1,2n-1),(2,2n),(2n-3,\omega_t),(2n-2,\omega_t')\}$.
\end{enumerate}
	In particular, $N(2n-1)=\{1,2n-3+t,2n\}$ and $N(2n)=\{2,2n-2-t,2n-1\}$.
\end{remark}

As a direct consequence of \Cref{remark:adjacency_of_vertices}, we have the following corollary.

\begin{corollary}\label{corollary:x_sim_z_and_x_is_1_or_2}
	Let $u,v\in V(\mathcal{L}_n^t)$ with $v\ge u+3$. Then $u\sim v$ if and only if one of the following holds:
\begin{enumerate}[label=(\roman*)]
	\item\label{cor_pairs_1_2} $(u,v)\in\{(1,2n-1),(2,2n)\}$.
	\item\label{cor_pair_2n-3} $t=1$ and $(u,v)=(2n-3,2n)$.
\end{enumerate}
\end{corollary}

For $\sigma \subseteq V(\mathcal{L}_n^t)$, we denote its complement by $\sigma^c$. Let $$\mcl{T}:=\{\tau \subseteq V(\mathcal{L}_n^t)\ |\ |\tau|=2n-3 \}.$$
We define an order $\lo$ on the elements of $\mcl{T}$, which will be useful later for constructing the required shelling order.

\begin{definition}\label{definition:lexicographic_order}
	The order $\lo$ on $\mcl{T}$ is defined as follows. Let $F,F'\in\mcl{T}$ be two distinct subsets with $F^c=(x_1,x_2,x_3)$ and $F'^c=(y_1,y_2,y_3)$. Then $F\lo F'$ if and only if $F^c$ precedes $F'^c$ lexicographically.
	Equivalently, $F\lo F'$ if and only if $x_i<y_i$, where $i=\min\{1\le j\le3\ |\ x_j\ne y_j\}$.
\end{definition}

Clearly, $\lo$ is a total order on $\mcl{T}$.

\begin{proposition}\label{proposition:lexicographic_order}
	Let $F,F'\in \mcl{T}$, $\al\in F'$ and $\bt\in F'^c$ with $F=(F'\setminus\{\al\})\sqcup\{\bt\}$. Then $F\lo F'$ if and only if $\al<\bt$.
\end{proposition}

\begin{proof}
	First, let $\al<\bt$. We have $F^c=(F'^c\setminus\{\bt\})\sqcup\{\al\}$. Let $F^c=(x_1,x_2,x_3)$ and $F'^c=(y_1,y_2,y_3)$. Note that $\al=x_i$ for some $1\le i\le 3$. Since $\al<\bt$ and $F^c\setminus\{\al\}=F'^c\setminus\{\bt\}$, it follows that $x_j=y_j$ for all $j<i$, and $y_i>\al=x_i$. Hence $F\lo F'$ by \Cref{definition:lexicographic_order}.

	Now, let $F\lo F'$. Suppose $\al>\bt$. We have $\bt\in F$, $\al\in F^c$ and $F'=(F\setminus\{\bt\})\sqcup\{\al\}$. By interchanging $F$ with $F'$ and $\al$ with $\bt$ in the above argument, we get $F'\lo F$, a contradiction. Thus $\al<\bt$.
\end{proof}

Let $\mdg$ denote the set of all the facets of $\Delta_3(\mathcal{L}_n^t)$. By the definition of the $3$-cut complex, every $F\in\mdg$ satisfies $|F|=2n-3$ and the induced subgraph $\mathcal{L}_n^t[F^c]$ is disconnected. Clearly, $\mdg\subseteq \mcl{T}$. Hence the order $\lo$ defined on $\mcl{T}$ can be naturally restricted to a total order on $\mdg$.

The following result gives sufficient conditions for $F\in\mdg$ when $2n-1\in F^c$ or $2n\in F^c$.

\begin{proposition}\label{proposition:disconnected_2n-1_2n}
	Let $F\in \mcl{T}$.
\begin{enumerate}[label=(\roman*)]
	\item\label{disc_2n-1} Let $F^c=\{x,y,2n-1\}$, where $x,y\notin\{1,2n\}$ and $\{x,y\}\notin\big\{\{2n-5+t,2n-3+t\},\{2n-3,2n-2\}\big\}$. Then $F\in\mdg$.
	\item\label{disc_2n} Let $F^c=\{x,y,2n\}$, where $x,y\notin\{2,2n-1\}$ and $\{x,y\}\notin\big\{\{2n-4-t,2n-2-t\},\{2n-3,2n-2\}\big\}$. Then $F\in\mdg$.
	\end{enumerate}
\end{proposition}

\begin{proof}
\begin{enumerate}[label=(\roman*)]
		\item Let $u=2n-3+t$. Using the hypothesis, we get $\{x,y\}\notin\big\{\{u-2,u\},\{u+1-2t,u\}\big\}$. By \Cref{remark:adjacency_of_vertices}, $N(2n-1)=\{1,u,2n\}$ and $N(u)=\{u-2,u+1-2t,2n-1\}$. 

	First, let $u\notin\{x,y\}$. Then $x,y\notin\{1,2n\}$ implies $2n-1\nsim x$ and $2n-1\nsim y$. This gives $F\in\mdg$. Now, without loss of generality, let $y=u$. Then $x\notin N(u)$ (as $x\ne 2n-1$ and $\{x,y\}\notin\big\{\{u-2,u\},\{u+1-2t,u\}\big\}$). Thus $x\nsim u$. Since $x\notin\{1,2n\}$, it follows that $x\nsim 2n-1$. Hence $F\in\mdg$.

		\item Let $u'=2n-2-t$.  By hypothesis, $\{x,y\}\notin\big\{\{u'-2,u'\},\{u'-1+2t,u'\}\big\}$. Moreover, \Cref{remark:adjacency_of_vertices} gives $N(2n)=\{2,u',2n-1\}$ and $N(u')=\{u'-2,u'-1+2t,2n\}$.

	First, let $u'\notin\{x,y\}$. Then $x,y\notin\{2,2n-1\}$ implies $2n\nsim x$ and $2n\nsim y$. It follows that $F\in\mdg$. Now, without loss of generality, let $y=u'$. Then $x\nsim u'$ (as $x\ne 2n$ and $\{x,y\}\notin\big\{\{u'-2,u'\},\{u'-1+2t,u'\}\big\}$). Since $x\notin\{2,2n-1\}$, we have $x\nsim 2n$. Hence $F\in\mdg$.
		\qedhere
\end{enumerate}
\end{proof}

Unlike \Cref{proposition:disconnected_2n-1_2n}, the following result provides sufficient conditions for $F\notin\mdg$.

\begin{proposition}\label{proposition:not_a_facet_x+3_x+4}
	Let $F\in \mcl{T}$ be such that $F^c=(x,y,z)$.
\begin{enumerate}[label=(\roman*)]
	\item\label{z<=x+2} If $z\le x+2$, then $F\notin\mdg$.
	\item\label{z<=x+3} If $x$ is odd and $z\le x+3$, then $F\notin\mdg$.
\end{enumerate}
\end{proposition}

\begin{proof}
\begin{enumerate}[label=(\roman*)]
	\item Suppose $z\le x+2$. Then $x<y<z$ implies $F^c=(x,x+1,x+2)$. First, let $x\le 2n-4$. By \Cref{remark:adjacency_of_vertices}\ref{adj_1}, $x\sim x+2$. If $x$ is odd, then $x\sim x+1$; if $x$ is even, then $x+1$ is odd, and hence $x+1\sim x+2$. Now, let $x\ge 2n-3$. Then $F^c\in\{(2n-3,2n-2,2n-1),(2n-2,2n-1,2n)\}$. By \Cref{remark:adjacency_of_vertices}\ref{adj_2} and \ref{adj_3}, $2n-3\sim 2n-2$, $2n-1\sim 2n$, $2n-3\sim \omega_t$ and $2n-2\sim \omega_t'$, where $\{\omega_t,\omega_t'\}=\{2n-1,2n\}$. In each case, $\mathcal{L}_n^t[F^c]$ is connected. Therefore $F\notin\mdg$.

	\item Suppose $x$ is odd and $z\le x+3$. Then $F^c\subset\{x,x+1,x+2,x+3\}$. Since $x+3\le 2n$, we have $x\le 2n-3$. If $x\le 2n-5$, then $x\sim x+1$, $x+1\sim x+3$, $x+3\sim x+2$ and $x+2\sim x$ by \Cref{remark:adjacency_of_vertices}\ref{adj_1} and \ref{adj_2} (as $x$ is odd). Further, if $x> 2n-5$, then $x=2n-3$ and $F^c\subset\{2n-3,2n-2,2n-1,2n\}$. Note that $2n-3\sim 2n-2$, $2n-2\sim \omega_t'$, $\omega_t'\sim \omega_t$ and $\omega_t\sim 2n-3$. 
	
	 In both cases, $\mathcal{L}_n^t[\{x,x+1,x+2,x+3\}]$ contains a $4$-cycle. Since $F^c\subset\{x,x+1,x+2,x+3\}$ and $|F^c|=3$, it follows that $\mathcal{L}_n^t[F^c]$ is connected. Thus $F\notin\mdg$.
	\qedhere
\end{enumerate}
\end{proof}

The following corollary follows from \Cref{proposition:not_a_facet_x+3_x+4}.

\begin{corollary}\label{corollary:range_of_x_and_z}
	Let $F\in\mdg$ with $F^c=(x,y,z)$. Then $z\ge x+3$. Moreover, if $x$ is odd, then $z\ge x+4$. Consequently, $x\le2n-4$ and $z\ge5$.
\end{corollary}

In order to construct the required shelling order, we now partition the set $\mdg$ of all facets into three pairwise disjoint subsets $\A,\B$ and $\C$.

We begin by defining the set $\B\subset\mdg$ as follows: a facet $F\in\B$ if and only if $F$ satisfies one of the following conditions:
\begin{enumerate}[label=$(\B_{\arabic*})$]
	\item $F^c=(x,x+1,2n-1)$, where $x$ is odd and $5\le x\le2n-5$.
	\item $F^c=(x,x+1,2n)$, where $x$ is odd and $3\le x\le2n-5$.
	\item $F^c=(x,x+2,2n-1)$, where $3\le x\le 2n-4-2t$ and $x\notin\{4,2n-5\}$.
	\item $F^c=(x,x+2,2n)$, where $1\le x\le 2n-6+2t$ and $x\notin\{2,2n-5\}$.
	\item $F^c=(x,x+3,x+4)$, where $x$ is odd and $1\le x\le 2n-5-2t$.
	\item $F^c=(x,x+3,2n-1)$, where $x$ is odd and $5\le x\le2n-7$.
	\item $F^c=(x,x+3,2n)$, where $x$ is odd and $1\le x\le2n-7$.
	\item $F^c=(x,2n-1,2n)$, where $3\le x\le2n-4$ and $x\ne2n-5$.
	\item $F^c=(2n-4,2n-3,\omega_t)$.
\end{enumerate}

We now define $\C$ to be the ordered subset  $\{\P_1,\P_2,\P_3,\P_4,\P_5\}$, where  
$$\P_1^c=(2,4,2n-1),\ \P_2^c=(3,6,2n-1),\ \P_3^c=(4,6,2n-1),\ \P_4^c=(1,4,2n-1),\ \P_5^c=(3,4,2n-1).$$
Since $\mathcal{L}_n^t[\P_i^c]$ is disconnected for each $1\le i\le5$ (as $n\ge 5$), we have $\P_i\in\mdg$. 

Observe that $\B\cap \C=\emptyset$.

Finally, we define $$\A:=\mdg\setminus(\BC).$$ Thus $\mdg=\A\sqcup\BC.$

From the definitions of $\A$, $\B$ and $\C$, we have the following observations.

\begin{remark}\label{remark:F_if_then_A}
	Let $F\in\mdg$ with $F^c=(x,y,z)$.
\begin{enumerate}[label=(\roman*)]
	\item\label{then_F_in_A} If $(y,z)\ne (x+3,x+4)$ and $z\le2n-2$, then $F\in\A$.
	\item\label{y_z_2n-1_2n} If $y=2n-1$, then $3\le x\le 2n-4$. Moreover, $F\in\A$ if and only if $x=2n-5$.
	\item\label{shape_z=2n} If $y\ne 2n-1$ and $z=2n$, then $F$ does not satisfy any of $(\B_1)$, $(\B_3)$, $(\B_5)$, $(\B_6)$ and $(\B_8)$, and $F\notin\C$. Moreover, if $t=0$, then $F$ does not satisfy $(\B_9)$.
\end{enumerate}
\end{remark}

Using \Cref{remark:F_if_then_A}\ref{y_z_2n-1_2n}, we get the following corollary.

\begin{corollary}\label{corollary:x_even_y_le_2n-2}
	Let $F\in\mdg$ with $F^c=(x,y,z)$. If $F\in\A$ and $x\ne2n-5$, then $y\le 2n-2$.
\end{corollary}

\begin{proof}
	Suppose $y=2n-1$. By \Cref{remark:F_if_then_A}\ref{y_z_2n-1_2n}, $F\in\A$ implies $x=2n-5$, a contradiction. Thus $y\ne 2n-1$. Since $y<z\le 2n$, we get $y\le 2n-2$.
\end{proof}

We now discuss some properties of $F^c$ when $F\in\BC$. The following remark is immediate from the definitions of $\B$ and $\C$.
\begin{remark}\label{remark:if_F_in_B_C}
	Let $F\in\BC$ with $F^c=(x,y,z)$. Then the following hold.
\begin{enumerate}[label=(\roman*)]
	\item\label{shape_y} $y\in\{x+1,x+2,x+3\}$ or $(y,z)=(2n-1,2n)$.
	\item\label{shape_x+3} If $y=x+3\le 2n-2$, then $x$ is odd.
	\item\label{shape_x+1} If $y=x+1$ and $x$ is even, then $F^c=(2n-4,2n-3,\omega_t)$.
	\item\label{If_F_in_C} If $F\in\C$, then $x\le 4$, $y\in\{4,6\}$ and $z=2n-1$. Moreover, if $x\in\{1,2\}$, then $y=4$.
\end{enumerate}
\end{remark}

\Cref{corollary:x_sim_z_and_x_is_1_or_2} and \Cref{remark:if_F_in_B_C} yield the following result.

\begin{corollary}\label{corollary:x+3<=y<=2n-2}
	Let $F\subseteq V(\mathcal{L}_n^t)$ with $F^c=\{x,y,z\}$, where $x+3\le y\le 2n-2$. Then the following hold.
\begin{enumerate}[label=(\roman*)]
	\item\label{cor_y_x+3_in_M} If $x\nsim z$ or $y\nsim z$, then $F\in\mdg$.
	\item\label{cor_y_x+3_not_A} Suppose  $x$ is even and $y < z$. If $F\in\mdg$, then $F\in\A$.
\end{enumerate}
\end{corollary}

\begin{proof}
\begin{enumerate}[label=(\roman*)]
	\item Since $y\ge x+3$ and $y\le 2n-2$, \Cref{corollary:x_sim_z_and_x_is_1_or_2} implies $x\nsim y$. Therefore, if $x\nsim z$ or $y\nsim z$, then $F\in\mdg$.
	\item Note that $F^c=(x,y,z)$. Suppose $F\notin\A$. Then $F\in\BC$. Since $y\le 2n-2$, we have $(y,z)\ne(2n-1,2n)$. By \Cref{remark:if_F_in_B_C}\ref{shape_y}, $y\in\{x+1,x+2,x+3\}$. Using $y\ge x+3$, we get $y=x+3$. Therefore, \Cref{remark:if_F_in_B_C}\ref{shape_x+3} implies that $x$ is odd, a contradiction. Hence $F\in\A$.
    \qedhere
\end{enumerate}
\end{proof}

We need a few more properties of $F^c$ when $F\in\BC$.

\begin{proposition}\label{proposition:adjacency_in_BC}
	Let $F\in\BC$ with $F^c=(x,y,z)$. Then the following hold.
\begin{enumerate}[label=(\roman*)]
	\item\label{x_sim_y} If $F$ satisfies one of the conditions from $(\B_1)$ to $(\B_4)$, or $F\in\{\P_1,\P_3,\P_5\}$, then $x\sim y$.

	\item\label{z_isolated} If $F$ satisfies one of the conditions from $(\B_1)$ to $(\B_7)$, then $x\nsim z$ and $y\nsim z$.
\end{enumerate}
\end{proposition}

\begin{proof}
\begin{enumerate}[label=(\roman*)]
	\item If $F$ satisfies $(\B_1)$ or $(\B_2)$, or $F=\P_5$, then $x$ is odd and $y=x+1$. If $F$ satisfies $(\B_3)$ or $(\B_4)$, or $F\in\{\P_1,\P_3\}$, then $y=x+2$ and $x\le 2n-4$ (as $n\ge5$). Hence $x\sim y$ in each case by \Cref{remark:adjacency_of_vertices}\ref{adj_1} and \ref{adj_2}.
    
	\item Suppose $F$ satisfies one of the conditions from $(\B_1)$ to $(\B_4)$. By \ref{x_sim_y}, $x\sim y$. Since $F\in\mdg$, we obtain $x\nsim z$ and $y\nsim z$. 

    Suppose $F$ satisfies $(\B_5)$. Then $x$ is odd, $y=x+3$ and $z=x+4\le 2n-1-2t\le 2n-1$. Since $n\ge 5$, $(x,z)\ne(1,2n-1)$. Thus $x\nsim z$ by \Cref{corollary:x_sim_z_and_x_is_1_or_2}. Note that $y$ is even and $z=y+1$. By \Cref{remark:adjacency_of_vertices}, $y\nsim z$.

    Suppose $F$ satisfies $(\B_6)$. Then $5\le x<y\le 2n-4$ and $z=2n-1$. By \Cref{remark:adjacency_of_vertices}, $N(2n-1)=\{1,2n-3+t,2n\}$. This implies $x\nsim z$ and $y\nsim z$.

	Suppose $F$ satisfies $(\B_7)$. Then $x$ is odd, $4\le y=x+3\le 2n-4$ and $z=2n$. We have $N(2n)=\{2,2n-2-t,2n-1\}$ by \Cref{remark:adjacency_of_vertices}. Since $x$ is odd, $x\ne 2$. Hence $x\nsim z$ and $y\nsim z$. 
    \qedhere
\end{enumerate}
\end{proof}

The next result gives sufficient conditions for a facet $F \in\BC$.

\begin{proposition}\label{proposition:if_this_then_F_in_BC}
	Let $F \in \mdg$ with $F^c=(x,y,z)$, where $z \in \{2n-1,2n\}$. Suppose one of the following conditions is satisfied:
\begin{enumerate}[label=(\roman*)]
	\item\label{y=x+1} $x$ is odd, $1\le x\le 2n-3$ and $y =x+1$.
	\item\label{y=x+2} $1\le x\le 2n-4$, $x\ne 2n-5$ and $y =x+2$.
	\item\label{y=x+3} $x$ is odd, $1\le x\le 2n-7$ and $y =x+3$.
\end{enumerate}
	Then $F \in \BC$.
\end{proposition}

\begin{proof}
	Since $F\in\mdg$, it follows that $\mathcal{L}_n^t[F^c]$ is disconnected. First, let $z=2n-1$.
\begin{itemize}
	\item Suppose \ref{y=x+1} holds. Then $y=x+1$. Note that $\mathcal{L}_n^t[\{1,2,2n-1\}]$ is connected. This gives $x\ne1$. By \Cref{corollary:range_of_x_and_z}, $x\le 2n-4$. Since $x$ is odd, $3\le x\le 2n-5$. It follows that $F=\P_5$ for $x=3$, and $F$ satisfies $(\B_1)$ for $5\le x\le 2n-5$.
	\item Suppose \ref{y=x+2} holds. Then $y=x+2$. Since $\mathcal{L}_n^t[\{1,3,2n-1\}]$ is connected, $x\ne 1$. Moreover, if $t=1$, then $\mathcal{L}_n^t[\{2n-4,2n-2,2n-1\}]$ is connected, which implies $x\le 2n-6$ (as $x\ne 2n-5$). This means that  $2\le x\le 2n-4-2t$ and $x\ne 2n-5$. Therefore,  $F=\P_1$ for $x=2$, $F=\P_3$ for $x=4$, and $F$ satisfies $(\B_3)$ otherwise.
	\item Suppose \ref{y=x+3} holds. Then $F=\P_4$ for $x=1$, $F=\P_2$ for $x=3$, and $F$ satisfies $(\B_6)$ for $x\ge 5$.
\end{itemize}
	Now, let $z=2n$.
\begin{itemize}
	\item Suppose \ref{y=x+1} holds. Then $y=x+1$. Since  $x\le 2n-4$ by \Cref{corollary:range_of_x_and_z} and $\mathcal{L}_n^t[\{1,2,2n\}]$ is connected, we have $3\le x\le 2n-5$ (as $x$ is odd). Hence $F$ satisfies $(\B_2)$.
	\item Suppose \ref{y=x+2} holds. Then $y=x+2$. Since $\mathcal{L}_n^t[\{2,4,2n\}]$ is connected, $x\ne 2$. If $t=0$, then $\mathcal{L}_n^t[\{2n-4,2n-2,2n\}]$ is connected, and hence $x\le 2n-6$ (as $x\ne 2n-5$). Thus  $1\le x\le 2n-6+2t$ and $x\notin\{2, 2n-5\}$. This means that $F$ satisfies $(\B_4)$.
	\item Suppose \ref{y=x+3} holds. Then $F$ satisfies $(\B_7)$.
\end{itemize}
	In each case, $F\in\BC$.
\end{proof}

Using \Cref{proposition:if_this_then_F_in_BC} and the definitions of $\B$ and $\C$, we obtain the following corollary.

\begin{corollary}\label{corollary:same_x_y_z_2n-1_2n}
	Let $F,F'\in\mdg$ with $F^c=(x,y,z)$ and $F'^c=(x,y,z')$, where $z,z'\in\{2n-1,2n\}$. If $F$ satisfies one of $(\B_1)$, $(\B_2)$, $(\B_3)$, $(\B_4)$, $(\B_6)$ and $(\B_7)$, or $F\in\C$, then $F'\in\BC$.
\end{corollary}

We now define an order $\so$ on $\mdg$, and later prove that it is a shelling order. Recall the order $\lo$ defined in \Cref{definition:lexicographic_order} on the elements of $\mcl{T}$.

\begin{definition}\label{definition:shelling_order}
	The order $\so$ on the elements of $\mdg$ is defined as follows. Let $F,F'\in\mdg$. Then $F\so F'$ if and only if one of the following conditions holds:
\begin{enumerate}[label=(\roman*)]
	\item\label{def_so_1} $F, F' \in \A$ or $F, F' \in \B$, and $F\lo F'$.
	\item\label{def_so_2} $F\in\A$ and $F' \in\BC$, or $F\in\B$ and $F' \in\C$.
	\item\label{def_so_3} $F=\P_i$ and $F'=\P_j$ with $1\le i<j\le5$.
\end{enumerate}
\end{definition}

In other words, we first arrange the elements of $\A$ in the order $\lo$, then the elements of $\B$ in the order $\lo$, and then $\P_1,\P_2,\P_3,\P_4,\P_5$ in this order. Note that $\so$ is a total order on $\mdg$.

Let $F\in\mdg$. For $\al\in F$ and $\bt\in F^c$, we introduce the notation $\Falbt{\al}{\bt}$ to represent the set obtained by replacing $\al$ in $F$ with $\bt$, formally defined as $$\Falbt{\al}{\bt}:=(F\setminus\{\al\})\sqcup\{\bt\}.$$ 
It is easy to see that $\Falbt{\al}{\bt}\cap F=F\setminus\{\al\}$ and $(\Falbt{\al}{\bt})^c=(F^c\setminus\{\bt\})\sqcup\{\al\}$. These relations will be used later in our arguments.

Using \Cref{proposition:lexicographic_order} and \Cref{definition:shelling_order}\ref{def_so_1}, we have the following.

\begin{remark}\label{remark:Fr_Fq_both_in_either_A_or_B}
	Let $F\in\mdg$, $\al\in F$ and $\bt\in F^c$ with $\Falbt{\al}{\bt}\in\mdg$. Suppose $\Falbt{\al}{\bt},F\in\A$ or $\Falbt{\al}{\bt},F\in\B$. Then $\Falbt{\al}{\bt}\so F$ if and only if $\al<\bt$.
\end{remark}

\subsection{Shelling order}\label{subsection:shelling_order_ladders}

We now show that $\so$ provides a shelling order for the facets of $\Delta_3(\mathcal{L}_n^t)$. By the definition of shellability, it suffices to prove that for any $F_p, F_q\in\mdg$ with $F_p \so F_q$, there is an $F_r\in\mdg$ such that
\begin{equation}\label{eqn:asterick}
    F_r\so F_q \text{ and } F_r\cap F_q=F_q\setminus\{\al\}\text{ for some }\al\in F_q\setminus F_p. \hfill \tag{\raisebox{-0.35ex}{\huge$\ast$}}
\end{equation}

Let $F_p,F_q\in\mdg$ such that $F_p^c=(p_1,p_2,p_3)$ and $F_q^c=(q_1,q_2,q_3)$. Then $p_1<p_2<p_3$ and $q_1<q_2<q_3$. Throughout this section, we assume $F_p\so F_q$. We need to find an $F_r$ that satisfies \eqref{eqn:asterick}.

\begin{remark}\label{remark:asterisk}
    For $\al\in F_q\setminus F_p$ and $\bt\in F_q^c$, if $\Fpq{\al}{\bt}\in\mdg$ such that $\Fpq{\al}{\bt}\so F_q$, then $F_r=\Fpq{\al}{\bt}$ satisfies \eqref{eqn:asterick} for the pair $F_p \so F_q$.  
\end{remark}

\begin{proposition}\label{proposition:Fr_is_Fp}
    If $|F_p^c\cap F_q^c|=2$, then $F_r=F_p$ satisfies \eqref{eqn:asterick} for the pair $F_p\so F_q$.
\end{proposition}

\begin{proof}
    Let $|F_p^c\cap F_q^c|=2$. Then $F_p^c\setminus F_q^c=\{p_i\}$ and $F_q^c\setminus F_p^c=\{q_j\}$ for some $1\le i,j\le 3$. Thus $F_p=\Fpq{p_i}{q_j}$. Since $p_i\in F_q\setminus F_p$ and $F_p\so F_q$, the result follows from \Cref{remark:asterisk}.
\end{proof}

We consider three cases: $F_q\in\A$, $F_q\in\B$ and $F_q\in\C$. For $F_q\in\A$, the subcases $p_1 = q_1$ and $p_1\ne q_1$ are discussed in \Cref{lemma:subset_A_p1=q1,lemma:subset_A_p1_not=q1}, respectively. The cases $F_q\in\B$ and $F_q\in\C$ are considered in \Cref{lemma:Fq_in_B,lemma:Fq_in_C}, respectively. We begin with some preliminary results.

\begin{proposition}\label{proposition:Fq_p3_beta}
	Suppose $F_q^c=\{p_1,\bt,\gm\}$, $p_3\in F_q\setminus F_p$ and $p_3<\gm$. If $\Fpq{p_3}{\bt}\in\BC$, then $p_3=2n-1$ and $\gm=2n$.
\end{proposition}

\begin{proof}
	We have $(\Fpq{p_3}{\bt})^c=\{p_1,p_3,\gm\}$. Since $p_1<p_3<\gm$, it follows that $(\Fpq{p_3}{\bt})^c=(p_1,p_3,\gm)$. Now, let $\Fpq{p_3}{\bt}\in\BC$. Suppose $p_3\le 2n-2$. Then $(p_3,\gm)\ne(2n-1,2n)$. Using \Cref{corollary:range_of_x_and_z} for $F_p$, we have $p_3\ge p_1+3$. Therefore, \Cref{remark:if_F_in_B_C}\ref{shape_y} implies $p_3=p_1+3$. By \Cref{remark:if_F_in_B_C}\ref{shape_x+3}, $p_1$ is odd. This gives $p_3\ge p_1+4$ by \Cref{corollary:range_of_x_and_z}, a contradiction. Hence $p_3\ge 2n-1$. Since $p_3<\gm\le 2n$, we get $p_3=2n-1$ and $\gm=2n$.
\end{proof}

{\bf Case 1:} $F_q\in\A$.

Here, we will consider the cases $p_1=q_1$ and $p_1 \ne q_1$ separately in two subcases.

{\bf Subcase 1.1:} $p_1=q_1$.

\begin{proposition}\label{proposition:Fq_p2_q2_not_B5_B8_B9}
	Let $F_q\in\A$. Suppose $p_1=q_1$, $p_2<q_2$ and $\Fpq{p_2}{q_2}\in\BC$. Then $\Fpq{p_2}{q_2}$ satisfies one of $(\B_1)$, $(\B_2)$, $(\B_3)$, $(\B_4)$, $(\B_6)$ and $(\B_7)$, or $\Fpq{p_2}{q_2}\in\C$.
\end{proposition}

\begin{proof}
	Since $q_1=p_1<p_2<q_2<q_3$, it follows that $(\Fpq{p_2}{q_2})^c=(q_1,p_2,q_3)$. Moreover, $q_3\ge p_2+2$. This means that $\Fpq{p_2}{q_2}$ satisfies neither $(\B_5)$ nor $(\B_8)$.

	Suppose $\Fpq{p_2}{q_2}$ satisfies $(\B_9)$. Then $q_1=2n-4$, $p_2=2n-3$ and $q_3=\omega_t$. Since $p_2<q_2<q_3$, we have $q_2\in\{2n-2,2n-1\}$. If $q_2=2n-2$, then $F_q^c=(q_1,q_1+2,\omega_t)$, and hence $F_q\in\BC$ by \Cref{proposition:if_this_then_F_in_BC}\ref{y=x+2}. If $q_2=2n-1$, then $q_1=2n-4$ implies $F_q\notin\A$ by \Cref{remark:F_if_then_A}\ref{y_z_2n-1_2n}. Both contradict $F_q\in\A$. Hence $\Fpq{p_2}{q_2}$ does not satisfy $(\B_9)$. Since $\Fpq{p_2}{q_2}\in\BC$, the result follows.
\end{proof}

\begin{proposition}\label{proposition:subset_A_p1=q1_Fq_p2_q2_not_in_A_Fq_p3_q3_in_A}
	Let $F_p,F_q\in\A$. Suppose $p_1=q_1$, $p_2<q_2$, $p_3\notin\{q_2,q_3\}$ and $\Fpq{p_2}{q_2}\notin\A$. Then $q_1\nsim q_2$ and $q_1\nsim p_3$. Moreover, $\Fpq{p_3}{q_3}\in\A$.
\end{proposition}

\begin{proof}
	Note that $(\Fpq{p_2}{q_2})^c=(q_1,p_2,q_3)$. We first prove that $q_1\nsim q_2$. On the contrary, suppose $q_1 \sim q_2$. Let $q_2\ge q_1+3$. Since $q_2<q_3\le 2n$, \Cref{corollary:x_sim_z_and_x_is_1_or_2} gives $q_1=1$, $q_2=2n-1$ and $q_3=2n$. Then $F_q^c=(1,2n-1,2n)$. It follows that $\mathcal{L}_n^t[F_q^c]$ is connected, a contradiction to $F_q\in\mdg$. Hence $q_2\le q_1+2$. Using $q_1<p_2<q_2$, we have $p_2=q_1+1$ and $q_2=q_1+2$. Further, if $q_3 \sim q_1$ or $q_3 \sim q_2$, then $\mathcal{L}_n^t[F_q^c]$ is connected (as $q_1 \sim q_2$), a contradiction. Therefore $q_1 \nsim q_3$ and $q_2\nsim q_3$. We consider two cases.
\begin{itemize}
	\item Let $\Fpq{p_2}{q_2} \in \mdg$. Since $\Fpq{p_2}{q_2} \notin \A$, $\Fpq{p_2}{q_2} \in \BC$. By \Cref{proposition:Fq_p2_q2_not_B5_B8_B9}, $\Fpq{p_2}{q_2}$ does not satisfy $(\B_9)$. We have $(\Fpq{p_2}{q_2})^c = (q_1, q_1+1, q_3)$ (as $p_2=q_1+1$). It follows that $\Fpq{p_2}{q_2}$ satisfies $(\B_1)$ or $(\B_2)$, or $\Fpq{p_2}{q_2} = \P_5$. Thus $q_1$ is odd, $3\le q_1\le 2n-5$ and $q_3 \in \{2n-1, 2n\}$. Since $q_2= q_1+2$, $F_q^c=(q_1,q_1+2,q_3)$. If $q_1\ne 2n-5$, then $F_q \in \BC$ by \Cref{proposition:if_this_then_F_in_BC}\ref{y=x+2}, a contradiction to $F_q \in \A$. Hence $q_1 = 2n-5$, and thus $q_2 = 2n-3$. Since $q_2\nsim q_3$ and $2n-3 \sim \omega_t$, we get $q_3 = \omega_t'$.

	We have $p_1 = q_1 = 2n-5$. By \Cref{corollary:range_of_x_and_z} for $F_p$, $p_3\ge p_1+4=2n-1$ (as $p_1$ is odd). Since $p_3\ne q_3 = \omega_t'$, it follows that $p_3 = \omega_t$. Further, $p_2 = q_1+1 = 2n-4$. Thus $F_p^c = (2n-5, 2n-4, \omega_t)$. By \Cref{proposition:if_this_then_F_in_BC}\ref{y=x+1}, $F_p \in \BC$, a contradiction to $F_p \in \A$.

	\item Let $\Fpq{p_2}{q_2} \notin \mdg$. Then $\mathcal{L}_n^t[(\Fpq{p_2}{q_2})^c]=\mathcal{L}_n^t[\{q_1,p_2,q_3\}]$ is connected. Since $q_1 \nsim q_3$, we have $q_1 \sim p_2$ and $p_2 \sim q_3$. By \Cref{corollary:range_of_x_and_z} for $F_q$, $q_1\le 2n-4$. Using $p_2=q_1+1$, we have $q_1 \sim q_1+1$. By \Cref{remark:adjacency_of_vertices}, $q_1$ is odd. Therefore $q_3\ge q_1+4 = p_2+3$ by \Cref{corollary:range_of_x_and_z}. Since $p_2 = q_1+1$ is even and $p_2 \sim q_3$, \Cref{corollary:x_sim_z_and_x_is_1_or_2} gives $p_2 = 2$ and $q_3 = 2n$. This gives $q_1 = 1$ and $q_2 = 3$. Thus $F_q^c = (1, 3, 2n)$. By \Cref{proposition:if_this_then_F_in_BC}\ref{y=x+2}, $F_q \in \BC$, a contradiction to $F_q \in \A$.
\end{itemize}
	In both cases, we get a contradiction. Hence $q_1\nsim q_2$.

	We now prove that $q_1\nsim p_3$ by considering two cases.
\begin{itemize}
	\item Let $\Fpq{p_2}{q_2} \in \mdg$. Since $\Fpq{p_2}{q_2} \notin \A$, we have $\Fpq{p_2}{q_2} \in \BC$. By \Cref{proposition:Fq_p2_q2_not_B5_B8_B9}, $\Fpq{p_2}{q_2}$ satisfies one of the conditions $(\B_1)$, $(\B_2)$, $(\B_3)$, $(\B_4)$, $(\B_6)$ and $(\B_7)$, or $\Fpq{p_2}{q_2}\in\C$.
\begin{enumerate}[label=(\alph*)]
	\item Suppose $\Fpq{p_2}{q_2}$ satisfies one of the conditions from $(\B_1)$ to $(\B_4)$, or $\Fpq{p_2}{q_2} \in \{\P_1, \P_3, \P_5\}$. Then $q_1 \sim p_2$ by \Cref{proposition:adjacency_in_BC}\ref{x_sim_y}. Since $p_1=q_1$ and $F_p\in\mdg$, we have $F_p^c = (q_1, p_2, p_3)$ and $\mathcal{L}_n^t[F_p^c]$ is disconnected. It follows that $q_1 \nsim p_3$.

	\item Suppose $\Fpq{p_2}{q_2}$ satisfies $(\B_6)$ or $(\B_7)$, or $\Fpq{p_2}{q_2} \in \{\P_2, \P_4\}$. Then $q_1$ is odd, $q_1\le 2n-7$ and $p_2 = q_1+3$. Suppose $q_1 \sim p_3$. Since $p_3 > p_2 = q_1+3$, we get $q_1 = 1$ and $p_3 = 2n-1$ by \Cref{corollary:x_sim_z_and_x_is_1_or_2}. This gives $F_p^c = (1, 4, 2n-1)$. By \Cref{proposition:if_this_then_F_in_BC}\ref{y=x+3}, $F_p \in \BC$, a contradiction to $F_p \in \A$. Hence $q_1 \nsim p_3$.
\end{enumerate}

	\item Let $\Fpq{p_2}{q_2} \notin \mdg$. If $q_1 \sim p_2$, then $q_1 \nsim p_3$ (as $F_p^c = (q_1, p_2, p_3)$ and $\mathcal{L}_n^t[F_p^c]$ is disconnected).

	Now, assume $q_1 \nsim p_2$. Since $\Fpq{p_2}{q_2} \notin \mdg$ and $(\Fpq{p_2}{q_2})^c=(q_1, p_2, q_3)$, we have $q_1 \sim q_3$ and $p_2 \sim q_3$. Moreover, $q_3\ge q_1+3$ (as $q_1 < p_2 < q_2 < q_3$). By \Cref{corollary:range_of_x_and_z} (for $F_q$), $q_1\le 2n-4$. Therefore, $q_1 \sim q_3$ implies $(q_1, q_3) \in \{(1, 2n-1), (2, 2n)\}$ by \Cref{corollary:x_sim_z_and_x_is_1_or_2}. Note that $p_2\le q_3-2$.
\begin{enumerate}[label=(\alph*)]

    \item Let $t=0$. Then $N(2n-1)=\{1,2n-3,2n\}$ and $N(2n)=\{2,2n-2,2n-1\}$. If $(q_1,q_3)=(2,2n)$, then $p_2 \sim q_3$ implies $p_2=2n-2$ and $q_2=2n-1$. This means that $F_q^c=(2,2n-1,2n)$, and hence $\mathcal{L}_n^t[F_q^c]$ is connected, a contradiction. Thus $(q_1,q_3)=(1,2n-1)$ and $p_2=2n-3$.
    Using $p_2<q_2<q_3$, we get $q_2=2n-2$. Since $p_3>p_2$ and $p_3\notin\{q_2,q_3\}$, it follows that $p_3=2n$. Therefore $q_1\nsim p_3$ (as $1\nsim 2n$).
    
    \item Let $t=1$. Then $N(2n-1)=\{1,2n-2,2n\}$ and $N(2n)=\{2,2n-3,2n-1\}$. Here $(q_1,q_3)=(1,2n-1)$ gives $p_2\le 2n-3$, and hence $p_2\nsim q_3$, a contradiction. Thus $(q_1,q_3)=(2,2n)$ and $p_2=2n-3$.
	Moreover, $p_2<q_2<q_3$ implies $q_2\in\{2n-2,2n-1\}$. Since $p_3>p_2$ and $p_3\notin\{q_2,q_3\}$, we get $p_3\in\{2n-2,2n-1\}$. Note that $N(2)=\{1,4,2n\}$ and $4<2n-2$ (as $n\ge 5$). Hence $q_1\nsim p_3$.
\end{enumerate}

\end{itemize}
	In each case, $q_1\nsim p_3$.

	Finally, we prove that $\Fpq{p_3}{q_3}\in\A$. We have $(\Fpq{p_3}{q_3})^c=\{q_1,q_2,p_3\}$. Since $q_1\nsim q_2$ and $q_1\nsim p_3$, it follows that $\Fpq{p_3}{q_3}\in\mdg$. Suppose that $\Fpq{p_3}{q_3}\notin\A$. Then $\Fpq{p_3}{q_3}\in\BC$. Note that $p_3\in F_q\setminus F_p$ and $F_q^c=(p_1,q_2,q_3)$ (as $p_1=q_1$). If $p_3<q_2$, then $q_2=2n$ by \Cref{proposition:Fq_p3_beta} (for $\bt=q_3$ and $\gm=q_2$), a contradiction to $q_2<q_3$. Since $p_3\ne q_2$, we get $q_2<p_3$. This means that $(\Fpq{p_3}{q_3})^c=(q_1,q_2,p_3)$. Since $q_1\nsim q_2$, \Cref{proposition:adjacency_in_BC}\ref{x_sim_y} implies that $\Fpq{p_3}{q_3}$ does not satisfy any of the conditions from $(\B_1)$ to $(\B_4)$, and $\Fpq{p_3}{q_3}\notin\{\P_1,\P_3,\P_5\}$. If $\Fpq{p_3}{q_3}=\P_4$, then $q_1=1$ and $p_3=2n-1$. By \Cref{remark:adjacency_of_vertices}\ref{adj_3}, $q_1\sim p_3$, a contradiction. Thus $\Fpq{p_3}{q_3}$ satisfies one of the conditions from $(\B_5)$ to $(\B_9)$, or $\Fpq{p_3}{q_3}=\P_2$.

\begin{enumerate}[label=(\roman*)]
	\item Suppose $\Fpq{p_3}{q_3}$ satisfies $(\B_5)$. Then $q_1$ is odd, $1\le q_1\le2n-5-2t$ and $(q_2,p_3)=(q_1+3,q_1+4)$. Using $q_3>q_2$ and $q_3\ne p_3$, we have $q_3\ge q_1+5$. 
	
	Further, $q_1=p_1<p_2<q_2$ implies $p_2\in\{q_1+1,q_1+2\}$.
			If $p_2=q_1+2$, then $F_p^c=(q_1,q_1+2,q_1+4)$. Since $q_1\le 2n-5-2t$, \Cref{remark:adjacency_of_vertices}\ref{adj_1} and \ref{adj_3} give $q_1\sim q_1+2$ and $q_1+2\sim q_1+4$. Thus $\mathcal{L}_n^t[F_p^c]$ is connected, a contradiction to $F_p\in\mdg$. Hence $p_2=q_1+1$. 	
			
			Recall that $(\Fpq{p_2}{q_2})^c=(q_1,p_2,q_3)$. Suppose $q_3\le 2n-2$. Since $q_3\ge q_1+5=p_2+4$, it follows that $q_3 \nsim q_1$ and $q_3 \nsim p_2$ by \Cref{corollary:x_sim_z_and_x_is_1_or_2}. Thus $\Fpq{p_2}{q_2} \in \mdg$. Since $p_2=q_1+1$ and $q_3\le 2n-2$, \Cref{remark:F_if_then_A}\ref{then_F_in_A} gives $\Fpq{p_2}{q_2} \in \A$, a contradiction to $\Fpq{p_2}{q_2} \notin \A$. Consequently, $q_3 \in \{2n-1,2n\}$.

	If $q_1\le 2n-7$, then $F_q\in\BC$ by \Cref{proposition:if_this_then_F_in_BC}\ref{y=x+3}, a contradiction to $F_q\in\A$. Therefore $t=0$ and $q_1=2n-5$ (as $q_1$ is odd and $1\le q_1\le2n-5-2t$). This gives $p_3=q_1+4=2n-1$, and thus $F_p^c=(2n-5,2n-4,2n-1)$. By \Cref{proposition:if_this_then_F_in_BC}\ref{y=x+1}, $F_p\in\BC$, again a contradiction (as $F_p\in\A$).

	\item Suppose $\Fpq{p_3}{q_3}$ satisfies $(\B_6)$ or $(\B_7)$, or $\Fpq{p_3}{q_3}=\P_2$. Then $q_1$ is odd, $1\le q_1\le 2n-7$ and $(q_2,p_3)=(q_1+3,z)$ for some $z\in\{2n-1,2n\}$. We get $F_p^c=(q_1,p_2,z)$. Further, $q_1=p_1<p_2<q_2$ implies $p_2\in\{q_1+1,q_1+2\}$. If $p_2=q_1+1$, then $F_p\in\BC$ by \Cref{proposition:if_this_then_F_in_BC}\ref{y=x+1}. If $p_2=q_1+2$, then $F_p\in\BC$ by \Cref{proposition:if_this_then_F_in_BC}\ref{y=x+2}. In either case, this contradicts $F_p\in\A$.

	\item Suppose $\Fpq{p_3}{q_3}$ satisfies $(\B_8)$. Then $(q_2,p_3)=(2n-1,2n)$. Since $q_3>q_2$, we have $q_3=2n=p_3$, a contradiction.

	\item Suppose $\Fpq{p_3}{q_3}$ satisfies $(\B_9)$. Then $q_1=2n-4$ and $q_2=2n-3$. This contradicts $q_1=p_1<p_2<q_2$.
\end{enumerate}
	In each case, we get a contradiction. Hence $\Fpq{p_3}{q_3}\in\A$.
\end{proof}

\begin{proposition}\label{proposition:subset_A_p1=q1_q3<p3_Fq_p2_q3_in_A}
	Let $F_p,F_q\in\A$. Suppose $p_1=q_1$, $p_2<q_2$, $p_3>q_3$ and $\Fpq{p_2}{q_2}\notin\A$. Then $\Fpq{p_2}{q_3}\in\A$.
\end{proposition}

\begin{proof}
	Since $q_1=p_1<p_2<q_2<q_3$, we have $(\Fpq{p_2}{q_2})^c=(q_1,p_2,q_3)$. We first show that $\Fpq{p_2}{q_2}\notin\mdg$. On the contrary, suppose that $\Fpq{p_2}{q_2}\in\mdg$. Then $\Fpq{p_2}{q_2}\in\BC$ (as $\Fpq{p_2}{q_2}\notin\A$). By \Cref{proposition:Fq_p2_q2_not_B5_B8_B9}, $\Fpq{p_2}{q_2}$ satisfies one of the conditions $(\B_1)$, $(\B_2)$, $(\B_3)$, $(\B_4)$, $(\B_6)$ and $(\B_7)$, or $\Fpq{p_2}{q_2}\in\C$. Since $q_3<p_3\le 2n$, we have $q_3\ne 2n$. Hence $\Fpq{p_2}{q_2}$ does not satisfy any of $(\B_2)$, $(\B_4)$ and $(\B_7)$. It follows that $\Fpq{p_2}{q_2}$ satisfies $(\B_1)$ or $(\B_3)$ or $(\B_6)$, or $\Fpq{p_2}{q_2}\in\C$, which implies $q_3=2n-1$. Therefore $p_3=2n$, and thus $F_p^c=(q_1,p_2,2n)$. By \Cref{corollary:same_x_y_z_2n-1_2n} (for $F=\Fpq{p_2}{q_2}$ and $F'=F_p$), $F_p\in\BC$, a contradiction to $F_p\in\A$. Hence $\Fpq{p_2}{q_2}\notin\mdg$.

	Now, we prove that $\Fpq{p_2}{q_3}\in\A$. We consider two cases: $(i)$ $q_1\sim q_3$ and $(ii)$ $q_1\nsim q_3$.
\begin{enumerate}[label=(\roman*)]
	\item Let $q_1\sim q_3$. Since $q_1<p_2<q_2<q_3$, we have $q_3\ge q_1+3$. Using $q_3<p_3\le 2n$ and \Cref{corollary:x_sim_z_and_x_is_1_or_2}, we get $q_1=1$ and $q_3=2n-1$. This gives $p_3=2n$. Further, $\Fpq{p_2}{q_2}\notin\mdg$ implies $q_1\sim p_2$ or $q_3\sim p_2$.

	Suppose $q_1\sim p_2$. By \Cref{remark:adjacency_of_vertices}, $N(q_1)=N(1)=\{2,3,2n-1\}$. Note that $p_2\le 2n-3$ (as $p_2<q_2<q_3=2n-1$). This means that $p_2\in\{2,3\}$. If $p_2=2$, then $F_p^c=(1,2,2n)$, which implies $F_p\notin\mdg$, a contradiction. If $p_2=3$, then $F_p^c=(1,3,2n)$, and hence $F_p\in\BC$ by \Cref{proposition:if_this_then_F_in_BC}\ref{y=x+2}, a contradiction to $F_p\in\A$. Therefore $q_1\nsim p_2$.
	
	It follows that $q_3\sim p_2$.  If $t=1$, then $N(q_3)=N(2n-1)=\{1,2n-2,2n\}$. Since $1\le p_1<p_2\le 2n-3$, we get $q_3\nsim p_2$, a contradiction. Thus $t=0$. In this case, $N(2n-1)=\{1,2n-3,2n\}$, which implies $p_2=2n-3$. Hence $q_2=2n-2$ (as $p_2<q_2<q_3$). We get $(\Fpq{p_2}{q_3})^c=(q_1,p_2,q_2)=(1,2n-3,2n-2)$. Clearly, $\Fpq{p_2}{q_3}\in\mdg$. Since $p_2\ne q_1+3$ and $q_2=2n-2$, \Cref{remark:F_if_then_A}\ref{then_F_in_A} gives $\Fpq{p_2}{q_3}\in\A$.

	\item Let $q_1\nsim q_3$. Since $\Fpq{p_2}{q_2}\notin\mdg$, it follows that $q_1\sim p_2$ and $p_2\sim q_3$. Note that $1\le q_1<p_2<q_2<q_3<p_3\le 2n$ implies $2\le p_2\le 2n-3$ and $q_3\le 2n-1$. If $q_3\ge p_2+3$, then $p_2\nsim q_3$ by \Cref{corollary:x_sim_z_and_x_is_1_or_2}, a contradiction. Hence $q_3=p_2+2$ and $q_2=p_2+1$ (as $p_2<q_2<q_3$). Moreover, if $p_2\ge q_1+3$, then \Cref{corollary:x_sim_z_and_x_is_1_or_2} yields $q_1\nsim p_2$, again a contradiction. Thus $q_1\in\{p_2-2,p_2-1\}$.

	We have that $p_3\notin\{q_2,q_3\}$. By \Cref{proposition:subset_A_p1=q1_Fq_p2_q2_not_in_A_Fq_p3_q3_in_A}, $q_1\nsim q_2$. If $q_1=p_2-1$, then $q_1\le2n-4$ and $q_2=q_1+2$, which implies $q_1\sim q_2$, a contradiction. Therefore $q_1=p_2-2$. It follows that $q_2=q_1+3$ and $q_3=q_1+4$. Thus $F_q^c=(q_1,q_1+3,q_1+4)$. Since $q_3<p_3\le 2n$, we have $q_1=q_3-4\le 2n-5$. Further, if $t=1$ and $q_1=2n-5$,  then $p_2=2n-3$ and $q_3=2n-1$, which implies $p_2\nsim q_3$ (\Cref{remark:adjacency_of_vertices}), a contradiction. This gives $q_1\le2n-6$ when $t=1$. 

Suppose $q_1$ is odd. Then $q_1\le 2n-5-2t$. It follows that $F_q$ satisfies $(\B_5)$, a contradiction to $F_q\in\A$. Hence $q_1$ is even. This means that $p_2=q_1+2$ is even. Since $q_2=p_2+1$, $q_2\nsim p_2$ by \Cref{remark:adjacency_of_vertices}. Therefore, $q_1\nsim q_2$ implies $\Fpq{p_2}{q_3}\in\mdg$ (as $(\Fpq{p_2}{q_3})^c=(q_1,p_2,q_2)$). Using $p_2=q_1+2\ne q_1+3$ and $q_2=q_1+3\le 2n-2$, we get $\Fpq{p_2}{q_3}\in\A$ by \Cref{remark:F_if_then_A}\ref{then_F_in_A}.
\end{enumerate}
	In both cases, $\Fpq{p_2}{q_3}\in\A$.
\end{proof}

Using \Cref{proposition:subset_A_p1=q1_Fq_p2_q2_not_in_A_Fq_p3_q3_in_A,proposition:subset_A_p1=q1_q3<p3_Fq_p2_q3_in_A}, we now deal with the case $F_q\in\A$ and $p_1=q_1$.

\begin{lemma}\label{lemma:subset_A_p1=q1}
	Suppose $F_q\in\A$ and $p_1=q_1$. Then there exists a facet $F_r\in\mdg$ that satisfies \eqref{eqn:asterick} for the pair $F_p\so F_q$.
\end{lemma}

\begin{proof}
	We have $F_p^c=(q_1,p_2,p_3)$ (as $p_1=q_1$) and $F_q^c=(q_1,q_2,q_3)$. If $\{p_2,p_3\}\cap\{q_2,q_3\}\ne\emptyset$, then $|F_p^c\cap F_q^c|=2$, and hence $F_r=F_p$ satisfies \eqref{eqn:asterick} by \Cref{proposition:Fr_is_Fp}. We therefore assume that $\{p_2,p_3\}\cap\{q_2,q_3\}=\emptyset$. Since $q_1=p_1<p_2<p_3$, it follows that $p_2,p_3\in F_q\setminus F_p$. By \Cref{definition:shelling_order}, $F_q\in\A$ and $F_p\so F_q$ imply $F_p\in\A$ and $F_p\lo F_q$. Using $p_1=q_1$ and $p_2\ne q_2$, we get $p_2<q_2$ by \Cref{definition:lexicographic_order}.

	We consider two cases.
\begin{enumerate}[label=(\roman*)]
	\item Let $\Fpq{p_2}{q_2}\in\A$. Since $F_q\in\A$ and $p_2<q_2$, \Cref{remark:Fr_Fq_both_in_either_A_or_B} yields $\Fpq{p_2}{q_2}\so F_q$. Therefore $F_r=\Fpq{p_2}{q_2}$ satisfies \eqref{eqn:asterick} by \Cref{remark:asterisk}.

	\item Let $\Fpq{p_2}{q_2} \notin \A$. By \Cref{proposition:subset_A_p1=q1_Fq_p2_q2_not_in_A_Fq_p3_q3_in_A}, $\Fpq{p_3}{q_3} \in \A$. If $p_3 < q_3$, then $\Fpq{p_3}{q_3} \so F_q$ by \Cref{remark:Fr_Fq_both_in_either_A_or_B}, and hence $F_r = \Fpq{p_3}{q_3}$ satisfies \eqref{eqn:asterick} by \Cref{remark:asterisk}. Now, let $p_3 > q_3$. Then $\Fpq{p_2}{q_3} \in \A$ by \Cref{proposition:subset_A_p1=q1_q3<p3_Fq_p2_q3_in_A}. Since $p_2 <q_2< q_3$, $\Fpq{p_2}{q_3} \so F_q$ by \Cref{remark:Fr_Fq_both_in_either_A_or_B}. Hence $F_r = \Fpq{p_2}{q_3}$ satisfies \eqref{eqn:asterick} by \Cref{remark:asterisk}.
\end{enumerate}
	This completes the proof.
\end{proof}

{\bf  Subcase 1.2: $p_1\ne q_1$.  }

The following result will be useful for the case $F_q\in\A$ and $p_1\ne q_1$.

\begin{proposition}\label{proposition:subset_A_q1=p1+1_q2=p1+2}
	Let $F_p,F_q\in\A$. Suppose $p_1$ is odd, $1\le p_1\le 2n-7$, $q_1=p_1+1$ and $q_2=p_1+2$.
\begin{enumerate}[label=(\roman*)]
	\item \label{p3<q3} If $p_3<q_3$, then $F_r=\Fpq{p_3}{q_3}$ satisfies \eqref{eqn:asterick} for the pair $F_p\so F_q$.
	\item \label{p3>=q3} If $p_3\ge q_3\ge 2n-1$, then $F_r=\Fpq{p_2}{q_3}$ satisfies \eqref{eqn:asterick} for the pair $F_p\so F_q$.
\end{enumerate}
\end{proposition}

\begin{proof}
	Note that $q_1=p_1+1$ is even, $2\le q_1\le 2n-6$ and $q_2=q_1+1$. By \Cref{remark:adjacency_of_vertices}, $q_1\nsim q_2$.
\begin{enumerate}[label=(\roman*)]
	\item Since $p_1$ is odd, $p_3\ge p_1+4=q_1+3$ by \Cref{corollary:range_of_x_and_z} (for $F_p$).  It follows that $q_2<p_3<q_3$. This gives $p_3\in F_q\setminus F_p$ and $(\Fpq{p_3}{q_3})^c=(q_1,q_2,p_3)$. Moreover, $p_3<q_3\le 2n$ implies $p_3\le 2n-1$. By \Cref{corollary:x_sim_z_and_x_is_1_or_2}, $q_1\nsim p_3$ (as $q_1$ is even). Since $q_1\nsim q_2$, we get $\Fpq{p_3}{q_3}\in\mdg$.

	If $p_3\le 2n-2$, then $\Fpq{p_3}{q_3}\in\A$ by \Cref{remark:F_if_then_A}\ref{then_F_in_A}. Now, let $p_3=2n-1$. Then $(\Fpq{p_3}{q_3})^c=(q_1,q_1+1,2n-1)$. Since $q_1$ is even and $q_1\le 2n-6$, $\Fpq{p_3}{q_3}\notin\BC$ by \Cref{remark:if_F_in_B_C}\ref{shape_x+1}. Thus $\Fpq{p_3}{q_3}\in\A$ in either case. Using $F_q\in\A$ and $p_3<q_3$, we get $\Fpq{p_3}{q_3}\so F_q$ by \Cref{remark:Fr_Fq_both_in_either_A_or_B}. Hence $F_r=\Fpq{p_3}{q_3}$ satisfies \eqref{eqn:asterick} by \Cref{remark:asterisk}.

	\item Since $p_3\ge q_3\ge 2n-1$, we have $p_3\in\{2n-1,2n\}$. By \Cref{proposition:if_this_then_F_in_BC}, $F_p\in\A$ implies $p_2\notin\{p_1+1,p_1+2,p_1+3\}$. Moreover, $F_p\in\A$ and $p_1\le 2n-7$ imply $p_2\le 2n-2$ by \Cref{corollary:x_even_y_le_2n-2}. Therefore $p_1+4\le p_2\le 2n-2$.

	It follows that $q_1<q_2=p_1+2<p_2<q_3$ (as $q_3\ge 2n-1$). Hence $p_2\in F_q\setminus F_p$. We have $(\Fpq{p_2}{q_3})^c=(q_1,q_2,p_2)$ with $p_2\ge p_1+4=q_1+3$. Since $q_1\nsim q_2$, \Cref{corollary:x+3<=y<=2n-2}\ref{cor_y_x+3_in_M} implies $\Fpq{p_2}{q_3}\in\mdg$. By \Cref{remark:F_if_then_A}\ref{then_F_in_A}, $q_2=q_1+1$ and $p_2\le 2n-2$ imply $\Fpq{p_2}{q_3}\in\A$. Since $p_2<q_3$, $\Fpq{p_2}{q_3}\so F_q$ by \Cref{remark:Fr_Fq_both_in_either_A_or_B}. Hence $F_r=\Fpq{p_2}{q_3}$ satisfies \eqref{eqn:asterick} by \Cref{remark:asterisk}.
	\qedhere
\end{enumerate}
\end{proof}

\begin{lemma}\label{lemma:subset_A_p1_not=q1}
	Suppose $F_q\in\A$ and $p_1\ne q_1$. Then there exists a facet $F_r\in\mdg$ that satisfies \eqref{eqn:asterick} for the pair $F_p\so F_q$.
\end{lemma}

\begin{proof}
	Since $F_q\in\A$ and $F_p\so F_q$, \Cref{definition:shelling_order} implies $F_p\in\A$ and $F_p\lo F_q$. By \Cref{definition:lexicographic_order}, $p_1<q_1$ (as $p_1\ne q_1$). It follows that $p_1\in F_q\setminus F_p$ and $(\Fpq{p_1}{q_1})^c=(p_1,q_2,q_3)$. If $\Fpq{p_1}{q_1}\in\A$, then $p_1<q_1$ implies $\Fpq{p_1}{q_1}\so F_q$ by \Cref{remark:Fr_Fq_both_in_either_A_or_B}, and hence $F_r=\Fpq{p_1}{q_1}$ satisfies \eqref{eqn:asterick} by \Cref{remark:asterisk}.

	Now, assume that $\Fpq{p_1}{q_1}\notin\A$. We consider two cases: $\Fpq{p_1}{q_1}\in\mdg$ and $\Fpq{p_1}{q_1}\notin\mdg$.
\begin{enumerate}[label=(\arabic*)]
	\item Let $\Fpq{p_1}{q_1}\in\mdg$. Then $\Fpq{p_1}{q_1}\in\BC$. We consider the following cases.
\begin{enumerate}[label=(\alph*)]
	\item Suppose $\Fpq{p_1}{q_1}$ satisfies $(\B_1)$ or $(\B_2)$ or $(\B_9)$, or $\Fpq{p_1}{q_1}=\P_5$. Then $q_2=p_1+1$, a contradiction to $p_1<q_1<q_2$. Therefore, $\Fpq{p_1}{q_1}$ does not satisfy any of $(\B_1)$, $(\B_2)$ and $(\B_9)$, and $\Fpq{p_1}{q_1}\ne\P_5$.

	\item Suppose $\Fpq{p_1}{q_1}$ satisfies $(\B_3)$ or $(\B_4)$, or $\Fpq{p_1}{q_1}\in\{\P_1,\P_3\}$. Then $q_2=p_1+2$ and $q_3\in\{2n-1,2n\}$. Since $p_1<q_1<q_2$, we have $q_1=p_1+1$ and $q_2=q_1+1$. Hence $F_q^c=(q_1,q_1+1,q_3)$. By \Cref{corollary:range_of_x_and_z} (for $F_q$), $q_1\le 2n-4$. If $p_1$ is even, then $q_1$ is odd, which implies $F_q\in\BC$ by \Cref{proposition:if_this_then_F_in_BC}\ref{y=x+1}, a contradiction to $F_q\in\A$. Thus $p_1$ is odd. It follows that $\Fpq{p_1}{q_1}$ satisfies $(\B_3)$ or $(\B_4)$, and hence $p_1\ne 2n-5$. Using $p_1<q_1\le 2n-4$, we get $1\le p_1\le 2n-7$ (as $p_1$ is odd). If $p_3<q_3$, then $F_r=\Fpq{p_3}{q_3}$ satisfies \eqref{eqn:asterick} by \Cref{proposition:subset_A_q1=p1+1_q2=p1+2}\ref{p3<q3}. If $p_3\ge q_3$, then $F_r=\Fpq{p_2}{q_3}$ satisfies \eqref{eqn:asterick} by \Cref{proposition:subset_A_q1=p1+1_q2=p1+2}\ref{p3>=q3}.

	\item Suppose $\Fpq{p_1}{q_1}$ satisfies $(\B_5)$. Then $p_1$ is odd, $1\le p_1\le 2n-5-2t$, $q_2=p_1+3$ and $q_3=p_1+4$. This gives $q_3\le 2n-1-2t\le 2n-1$. By \Cref{proposition:adjacency_in_BC}\ref{z_isolated} (for $\Fpq{p_1}{q_1}$), $p_1\nsim q_3$. Moreover, $p_1<q_1<q_2$ implies $q_1\in\{p_1+1,p_1+2\}$. If $q_1=p_1+2$, then $q_1$ is odd and $q_3=q_1+2$, a contradiction to \Cref{corollary:range_of_x_and_z}. Hence $q_1=p_1+1$, and thus $q_2=q_1+2$. By \Cref{remark:adjacency_of_vertices}\ref{adj_1}, $q_1\sim q_2$ (as $q_1\le 2n-4-2t\le2n-4$). Since $\mathcal{L}_n^t[F_q^c]$ is disconnected, we get $q_1\nsim q_3$. Note that $(\Fpq{p_1}{q_2})^c=(p_1,q_1,q_3)$. Clearly, $\Fpq{p_1}{q_2}\in\mdg$.

	Suppose $q_3=2n-1$. Then $p_1=2n-5$. Using $q_1=p_1+1$ and $q_2=p_1+3$, we get $F_q^c=(2n-4,2n-2,2n-1)$. By \Cref{proposition:if_this_then_F_in_BC}\ref{y=x+2}, $F_q\in\BC$, a contradiction. Thus $q_3\le 2n-2$, and \Cref{remark:F_if_then_A}\ref{then_F_in_A} implies $\Fpq{p_1}{q_2}\in\A$ (as $q_1=p_1+1$). Since $p_1<q_2$, \Cref{remark:Fr_Fq_both_in_either_A_or_B}  yields $\Fpq{p_1}{q_2}\so F_q$. Therefore $F_r=\Fpq{p_1}{q_2}$ satisfies \eqref{eqn:asterick} by \Cref{remark:asterisk}.

	\item Suppose $\Fpq{p_1}{q_1}$ satisfies $(\B_6)$ or $(\B_7)$, or $\Fpq{p_1}{q_1}\in\{\P_2,\P_4\}$. Then $p_1$ is odd, $1\le p_1\le 2n-7$, $q_2=p_1+3$ and $q_3\in\{2n-1,2n\}$. Further, $p_1<q_1<q_2$ implies $q_1\in\{p_1+1,p_1+2\}$. If $q_1=p_1+1$, then $F_q^c=(q_1,q_1+2,q_3)$, and hence $F_q\in\BC$ by \Cref{proposition:if_this_then_F_in_BC}\ref{y=x+2} (as $2\le q_1\le 2n-6$). If $q_1=p_1+2$, then $q_1$ is odd and $F_q^c=(q_1,q_1+1,q_3)$, which gives $F_q\in\BC$ by \Cref{proposition:if_this_then_F_in_BC}\ref{y=x+1} (as $3\le q_1\le 2n-5$). Both contradict $F_q\in\A$. Hence $\Fpq{p_1}{q_1}$ satisfies neither $(\B_6)$ nor $(\B_7)$, and $\Fpq{p_1}{q_1}\notin\{\P_2,\P_4\}$.

	\item Suppose $\Fpq{p_1}{q_1}$ satisfies $(\B_8)$. Then $p_1\ge 3$, $q_2=2n-1$ and $q_3=2n$. By \Cref{remark:F_if_then_A}\ref{y_z_2n-1_2n}, $F_q\in\A$ implies $q_1=2n-5$ (as $F_q^c=(q_1,q_2,q_3)$). If $\{p_2,p_3\}\subset F_q^c$, then $F_r=F_p$ satisfies \eqref{eqn:asterick} by \Cref{proposition:Fr_is_Fp}. We therefore assume that $\{p_2,p_3\}\not\subset F_q^c$. 	
	
	Using the fact $p_1<q_1$, we have $(\Fpq{p_1}{q_2})^c=(p_1,q_1,q_3)=(p_1,2n-5,2n)$ and $3\le p_1<2n-5$. By \Cref{corollary:x_sim_z_and_x_is_1_or_2}, $p_1\nsim 2n$ and $2n-5\nsim 2n$. Hence $\Fpq{p_1}{q_2}\in\mdg$.	If $\Fpq{p_1}{q_2}\in\A$, then $p_1<q_2$ implies $\Fpq{p_1}{q_2}\so F_q$ by \Cref{remark:Fr_Fq_both_in_either_A_or_B}, and therefore $F_r=\Fpq{p_1}{q_2}$ satisfies \eqref{eqn:asterick} by \Cref{remark:asterisk} (as $p_1\in F_q\setminus F_p$).

	Now, let $\Fpq{p_1}{q_2}\notin\A$. Then $\Fpq{p_1}{q_2}\in\BC$. Since $2n-1\notin (\Fpq{p_1}{q_2})^c$ and $2n\in (\Fpq{p_1}{q_2})^c$, \Cref{remark:F_if_then_A}\ref{shape_z=2n} yields that $\Fpq{p_1}{q_2}$ does not satisfy any of $(\B_1)$, $(\B_3)$, $(\B_5)$, $(\B_6)$ and $(\B_8)$, and $\Fpq{p_1}{q_2}\notin\C$. Moreover, $p_1<2n-5$ implies that $\Fpq{p_1}{q_2}$ does not satisfy $(\B_9)$. If $\Fpq{p_1}{q_2}$ satisfies $(\B_2)$ or $(\B_7)$, then $p_1\in\{2n-6,2n-8\}$ (as $q_1=2n-5$) and $p_1$ is odd, a contradiction. Hence $\Fpq{p_1}{q_2}$ satisfies $(\B_4)$, and thus $p_1=2n-7$. 
	
	We need the following claim.
    
\begin{claim}\label{claim:Fq_al_q2}
	Let $\al\in\{2n-6,2n-2\}$, or $\al=2n-3$ and $t=0$. Then $\Fpq{\al}{q_2}\in\mdg$ and $\Fpq{\al}{q_2}\so F_q$.
\end{claim}

\begin{proof}[Proof of \Cref{claim:Fq_al_q2}]
	Since $q_1=2n-5$ and $q_3=2n$, we have $(\Fpq{\al}{q_2})^c=\{2n-5,\al,2n\}$. Moreover, $2n-5\nsim 2n$. First, let $\al \in \{2n-6, 2n-2\}$. By \Cref{remark:adjacency_of_vertices}, $N(2n-5) = \{2n-7, 2n-4, 2n-3\}$. This implies $\al \nsim 2n-5$. Now, let $\al = 2n-3$. Then $t = 0$ by assumption, and hence $\al \nsim 2n$ by \Cref{corollary:x_sim_z_and_x_is_1_or_2}. In either case, $\Fpq{\al}{q_2}\in\mdg$. We now show that $\Fpq{\al}{q_2}\in\A$.
\begin{itemize}
	\item Let $\al=2n-6$. Then $(\Fpq{\al}{q_2})^c=(\al,\al+1,2n)$. Since $\al$ is even and $\al\ne 2n-4$, 
	$\Fpq{\al}{q_2}\notin\BC$ by \Cref{remark:if_F_in_B_C}\ref{shape_x+1}.

	\item Let $\al=2n-2$, or $\al=2n-3$ and $t=0$. Then $(\Fpq{\al}{q_2})^c=(2n-5,\al,2n)$. Clearly, $2n-1\notin(\Fpq{\al}{q_2})^c$ and $2n\in(\Fpq{\al}{q_2})^c$. By \Cref{remark:F_if_then_A}\ref{shape_z=2n}, $\Fpq{\al}{q_2}$ does not satisfy any of $(\B_1)$, $(\B_3)$, $(\B_5)$, $(\B_6)$ and $(\B_8)$, and $\Fpq{\al}{q_2}\notin\C$. Note that $\Fpq{\al}{q_2}$ does not satisfy $(\B_4)$ (as $x\ne 2n-5$ in $(\B_4)$). Moreover, $\al\ge 2n-3$  and $2n-7<2n-5<2n-4$ imply that $\Fpq{\al}{q_2}$ does not satisfy any of $(\B_2)$, $(\B_7)$ and $(\B_9)$. Hence $\Fpq{\al}{q_2}\notin\BC$.
\end{itemize}
	Thus $\Fpq{\al}{q_2}\in\A$. Since $\al<2n-1=q_2$ and $F_q\in\A$, we have $\Fpq{\al}{q_2}\so F_q$ by \Cref{remark:Fr_Fq_both_in_either_A_or_B}. This completes the proof of \Cref{claim:Fq_al_q2}.
\end{proof}

Since $2n-7=p_1<p_2<p_3\le 2n$, $\{p_2,p_3\}\not\subset F_q^c$ and $F_q^c=(2n-5,2n-1,2n)$, we have $2n-6\le p_2\le 2n-2$. Based on the values of $p_2$, we consider the following cases.
\begin{enumerate}[label=(\roman*)]
	\item Let $p_2\in\{2n-6,2n-2\}$, or $p_2=2n-3$ and $t=0$. Then $p_2\in F_q\setminus F_p$. By \Cref{claim:Fq_al_q2}, $\Fpq{p_2}{q_2}\in\mdg$ and $\Fpq{p_2}{q_2}\so F_q$. Hence $F_r=\Fpq{p_2}{q_2}$ satisfies \eqref{eqn:asterick} by \Cref{remark:asterisk}.

	\item Let $p_2=2n-3$ and $t=1$. Then $p_2\in F_q\setminus F_p$ and $(\Fpq{p_2}{q_3})^c=(2n-5,2n-3,2n-1)$. By \Cref{remark:adjacency_of_vertices}, $2n-1\nsim 2n-3$ and $2n-1\nsim 2n-5$ (as $t=1$). This implies $\Fpq{p_2}{q_3}\in\mdg$. Note that $2n-5\ge 5$ (as $n\ge 5$). Hence $\Fpq{p_2}{q_3}\notin\C$ by \Cref{remark:if_F_in_B_C}\ref{If_F_in_C}.
Suppose $\Fpq{p_2}{q_3}\in\B$. Then $\Fpq{p_2}{q_3}$ satisfies $(\B_3)$. This contradicts $x\ne 2n-5$ in $(\B_3)$. Thus $\Fpq{p_2}{q_3}\in\A$. Since $p_2<q_3$, $\Fpq{p_2}{q_3}\so F_q$ by \Cref{remark:Fr_Fq_both_in_either_A_or_B}. Therefore $F_r=\Fpq{p_2}{q_3}$ satisfies \eqref{eqn:asterick} by \Cref{remark:asterisk}.

	\item Let $p_2\in\{2n-5,2n-4\}$. Since $p_1=2n-7$ is odd, $p_3\ge 2n-3$ by \Cref{corollary:range_of_x_and_z} (for $F_p$).
\begin{itemize}
	\item If $p_2=2n-5$, then $p_2\in F_q^c$. Since $\{p_2,p_3\}\not\subset F_q^c$, we have $p_3\notin\{2n-1,2n\}$. Moreover, $F_p\in\mdg$ implies $p_3\ne 2n-3$ (as $\mathcal{L}_n^t[\{2n-7, 2n-5, 2n-3\}]$ is connected).

	\item If $p_2=2n-4$, then $F_p^c=(2n-7,2n-4,p_3)$. Observe that $p_3\in\{2n-1,2n\}$ implies $F_p\in\BC$ by \Cref{proposition:if_this_then_F_in_BC}\ref{y=x+3}. For $p_3=2n-3$, $F_p$ satisfies $(\B_5)$. Both contradict $F_p\in\A$. So $p_3\notin\{2n-3,2n-1,2n\}$.
\end{itemize}
	Hence $p_3=2n-2$. This implies $p_3\in F_q\setminus F_p$. By \Cref{claim:Fq_al_q2}, $\Fpq{p_3}{q_2}\in\mdg$ and $\Fpq{p_3}{q_2}\so F_q$. Therefore $F_r=\Fpq{p_3}{q_2}$ satisfies \eqref{eqn:asterick} by \Cref{remark:asterisk}.
\end{enumerate}
\end{enumerate}

	\item Let $\Fpq{p_1}{q_1}\notin\mdg$. Since $(\Fpq{p_1}{q_1})^c=(p_1,q_2,q_3)$, it follows that $\mathcal{L}_n^t[\{p_1,q_2,q_3\}]$ is connected. Recall that $F_p,F_q\in\A$ and $p_1<q_1$.
	
\begin{claim}\label{claim:p1!=2n-3_and_p1_sim_q2_and_q3} 
\begin{enumerate}[label=(\roman*)]
    \item \label{p1!=2n-3} If $p_1\sim q_3$, then $(p_1,q_3)\in\{(1,2n-1),(2,2n)\}$.
    \item \label{p1_sim_q2_and_q3} If $p_1\sim q_2$ and $p_1\sim q_3$, then $p_1=1$, $q_1=2$, $q_2=3$ and $q_3=2n-1$.
\end{enumerate}
\end{claim}

\begin{proof}[Proof of \Cref{claim:p1!=2n-3_and_p1_sim_q2_and_q3}]
\begin{enumerate}[label=(\roman*)]
    \item By \Cref{corollary:range_of_x_and_z} for $F_q$, $q_1\le 2n-4$. Using $p_1<q_1<q_2<q_3$, we get $p_1\le2n-5$ and $q_3\ge p_1+3$. Therefore $p_1\sim q_3$ implies $(p_1,q_3)\in\{(1,2n-1),(2,2n)\}$ by \Cref{corollary:x_sim_z_and_x_is_1_or_2}. 
    
    \item Since $p_1\sim q_3$, $(p_1,q_3)\in\{(1,2n-1),(2,2n)\}$ from \ref{p1!=2n-3}. Suppose $(p_1,q_3)=(2,2n)$. By \Cref{remark:adjacency_of_vertices}, $N(2)=\{1,4,2n\}$. Using $p_1\sim q_2$ and $2=p_1<q_2<q_3=2n$, we have $q_2=4$. This gives $q_1=3$, and hence $F_q^c=(3,4,2n)$. Note that $F_q$ satisfies $(\B_2)$, a contradiction to $F_q\in\A$. Therefore $(p_1,q_3)=(1,2n-1)$. Since $p_1\sim q_2$, $1=p_1<q_1<q_2<q_3=2n-1$ and $N(1)=\{2,3,2n-1\}$, it follows that $q_1=2$ and $q_2=3$. 
\qedhere
\end{enumerate}
\end{proof}

	Since $\mathcal{L}_n^t[\{p_1,q_2,q_3\}]$ is connected, there are three possible cases.
\begin{enumerate}[label=(\alph*)]
	\item $p_1\sim q_2$ and $p_1\sim q_3$.

	From \Cref{claim:p1!=2n-3_and_p1_sim_q2_and_q3}\ref{p1_sim_q2_and_q3}, $p_1=1$, $q_1=2$, $q_2=3$ and $q_3=2n-1$. If $p_3<q_3$, then $F_r=\Fpq{p_3}{q_3}$ satisfies \eqref{eqn:asterick} by \Cref{proposition:subset_A_q1=p1+1_q2=p1+2}\ref{p3<q3}. If $p_3\ge q_3$, then $F_r=\Fpq{p_2}{q_3}$ satisfies \eqref{eqn:asterick} by \Cref{proposition:subset_A_q1=p1+1_q2=p1+2}\ref{p3>=q3}.

	\item $q_2\sim p_1$ and $q_2\sim q_3$.

	We have $(\Fpq{p_1}{q_2})^c=(p_1,q_1,q_3)$. If $p_1\sim q_3$, then $q_2=3$ and $q_3=2n-1$ by \Cref{claim:p1!=2n-3_and_p1_sim_q2_and_q3}\ref{p1_sim_q2_and_q3}, which contradicts $q_2\sim q_3$. Hence $p_1\nsim q_3$. Moreover, $q_2\sim q_3$ and $F_q\in\mdg$ imply $q_1\nsim q_3$. Clearly, $\Fpq{p_1}{q_2}\in\mdg$. 
	
    We now show that $\Fpq{p_1}{q_2}\in\A$.	Since $p_1<q_1<q_2$, it follows that $q_2\ge p_1+2$.
\begin{itemize}
	\item First, let $q_2=p_1+2$. Then $q_1=p_1+1$ and $3\le q_2=q_1+1$. Suppose $q_3\ge q_2+3$. Since $q_2\sim q_3$ and $q_2\ge 3$, \Cref{corollary:x_sim_z_and_x_is_1_or_2} yields $t=1$ and $(q_2,q_3)=(2n-3,2n)$. This gives $F_q^c=(2n-4,2n-3,2n)$, and hence $F_q$ satisfies $(\B_9)$ (as $\omega_1=2n$), a contradiction to $F_q\in\A$. Thus $q_3\in\{q_2+1,q_2+2\}$. If $q_3=q_2+1$, then $q_3=q_1+2$. Since $q_1\le 2n-4$ (by \Cref{corollary:range_of_x_and_z} for $F_q$), \Cref{remark:adjacency_of_vertices}\ref{adj_1} implies $q_1\sim q_3$, a contradiction. Hence $q_3=q_2+2$. 
	
	It follows that $(\Fpq{p_1}{q_2})^c=(p_1,p_1+1,q_3)$.
Suppose $q_2\ge 2n-3$. Since $q_2\sim q_3$ and $q_3=q_2+2$, \Cref{remark:adjacency_of_vertices} gives $(q_2,q_3)\in\{(2n-3,\omega_t),(2n-2,\omega_t')\}$. Using $\omega_t = 2n-1+t$ and $\omega_t' = 2n-t$, we get $t=0$. Therefore $(q_2,q_3)\in\{(2n-3,2n-1),(2n-2,2n)\}$, and thus $F_q^c\in\{(2n-4,2n-3,2n-1),(2n-3,2n-2,2n)\}$. In the first case, $F_q$ satisfies $(\B_9)$, a contradiction (as $F_q\in\A$). In the second case, $\mathcal{L}_n^t[F_q^c]$ is connected, again a contradiction. Hence $q_2\le 2n-4$. This implies $q_3\le 2n-2$. By \Cref{remark:F_if_then_A}\ref{then_F_in_A}, $\Fpq{p_1}{q_2}\in\A$.

	\item Now, let $q_2\ge p_1+3$. By \Cref{corollary:x_sim_z_and_x_is_1_or_2}, $q_2\sim p_1$ and $q_2<q_3\le 2n$ imply $(p_1,q_2)=(1,2n-1)$. Since $F_q\in\A$, $q_1=2n-5$ by \Cref{remark:F_if_then_A}\ref{y_z_2n-1_2n}. Therefore $(\Fpq{p_1}{q_2})^c=(1,2n-5,2n)$. Using $2n-5\ge 4+1$ (as $n\ge5$) and $2n-5\ne 2n-1$, we obtain $\Fpq{p_1}{q_2}\notin\BC$ by \Cref{remark:if_F_in_B_C}\ref{shape_y}. Thus $\Fpq{p_1}{q_2}\in\A$.
\end{itemize}
	In both cases, $\Fpq{p_1}{q_2}\in\A$. Since $F_q\in\A$ and $p_1<q_2$, \Cref{remark:Fr_Fq_both_in_either_A_or_B} implies $\Fpq{p_1}{q_2}\so F_q$. From \Cref{remark:asterisk}, \eqref{eqn:asterick} is satisfied by taking $F_r=\Fpq{p_1}{q_2}$ (as $p_1\in F_q\setminus F_p$).

	\item $q_3\sim p_1$ and $q_3\sim q_2$.

	Note that $(\Fpq{p_1}{q_3})^c=(p_1,q_1,q_2)$. If $p_1\sim q_2$, then $q_2=3$ and $q_3=2n-1$ by \Cref{claim:p1!=2n-3_and_p1_sim_q2_and_q3}\ref{p1_sim_q2_and_q3}, which contradicts  $q_2\sim q_3$. Hence $p_1\nsim q_2$. Moreover, $q_2\sim q_3$ implies $q_1\nsim q_2$ (as $\mathcal{L}_n^t[F_q^c]$ is disconnected). Thus $\Fpq{p_1}{q_3}\in\mdg$.
		We now prove that $\Fpq{p_1}{q_3}\in\A$. Since $p_1\sim q_3$,  \Cref{claim:p1!=2n-3_and_p1_sim_q2_and_q3}\ref{p1!=2n-3} yields $(p_1,q_3)\in\{(1,2n-1),(2,2n)\}$.	

	First, let $(p_1,q_3)=(1,2n-1)$. By \Cref{remark:adjacency_of_vertices}, $N(2n-1)=\{1,2n-3+t,2n\}$. Therefore, $q_3\sim q_2$ and $1=p_1<q_2<q_3=2n-1$ imply $q_2=2n-3+t\le 2n-2$. Since $n\ge5$, we have $q_2\ne p_1+4=5$. By \Cref{remark:F_if_then_A}\ref{then_F_in_A}, $\Fpq{p_1}{q_3}\in\A$.

	Now, let $(p_1,q_3)=(2,2n)$. We have $N(2n)=\{2,2n-2-t,2n-1\}$ by \Cref{remark:adjacency_of_vertices}. Since $q_3\sim q_2$ and $p_1<q_2$, it follows that $q_2\in\{2n-2-t,2n-1\}$.
\begin{itemize}
	\item Suppose $q_2=2n-2-t$. Then $q_2\le2n-2$. Since $n\ge5$, $q_2\ne p_1+4=6$. By \Cref{remark:F_if_then_A}\ref{then_F_in_A}, $\Fpq{p_1}{q_3}\in\A$.

	\item Suppose $q_2=2n-1$. Then $F_q\in\A$ implies $q_1=2n-5$ by \Cref{remark:F_if_then_A}\ref{y_z_2n-1_2n}. Therefore $(\Fpq{p_1}{q_3})^c=(2,2n-5,2n-1)$. Since $p_1=2$ is even and $5\le 2n-5<2n-2$, \Cref{corollary:x+3<=y<=2n-2}\ref{cor_y_x+3_not_A} implies $\Fpq{p_1}{q_3}\in\A$.
\end{itemize}

	Thus $\Fpq{p_1}{q_3}\in\A$. By \Cref{remark:Fr_Fq_both_in_either_A_or_B}, $\Fpq{p_1}{q_3}\so F_q$ (as $F_q\in\A$ and $p_1<q_3$). Hence $F_r=\Fpq{p_1}{q_3}$ satisfies \eqref{eqn:asterick} by \Cref{remark:asterisk} (as $p_1\in F_q\setminus F_p$).
	\qedhere
\end{enumerate}
\end{enumerate}
\end{proof}

{\bf Case 2:} $F_q\in\B$. 

We first establish a few  results.

\begin{proposition}\label{proposition:Fq_in_B_p1<q1}
	Let $F_q\in\B$, $\al\in F_q\setminus F_p$ and $\bt\in F_q^c$. Suppose $\Fpq{\al}{\bt}\in\mdg\setminus\C$. If $\Fpq{\al}{\bt}\in\A$ or $\al<\bt$, then $F_r=\Fpq{\al}{\bt}$ satisfies \eqref{eqn:asterick} for the pair $F_p\so F_q$.
\end{proposition}

\begin{proof}
	Since $\Fpq{\al}{\bt}\notin\C$, we have $\Fpq{\al}{\bt}\in\AB$. If $\Fpq{\al}{\bt}\in\A$, then $\Fpq{\al}{\bt}\so F_q$ by \Cref{definition:shelling_order}\ref{def_so_2} (as $F_q\in\B$). If $\Fpq{\al}{\bt}\in\B$, then $\al<\bt$ implies $\Fpq{\al}{\bt}\so F_q$ by \Cref{remark:Fr_Fq_both_in_either_A_or_B}. In either case, $F_r=\Fpq{\al}{\bt}$ satisfies \eqref{eqn:asterick} by \Cref{remark:asterisk}.
\end{proof}

\begin{proposition}\label{proposition:p1=q1_q3=2n-1}
	Let $F_q\in\B$. Suppose $p_1=q_1\ge 3$, $q_3=2n-1$ and $\{p_2,p_3\}\cap\{q_2,q_3\}=\emptyset$. Then $\Fpq{p_3}{q_2}\in\mdg$. Moreover, if $\Fpq{p_3}{q_2}\notin\A$, then $p_3=2n$, $q_1\ne 2n-5$ and $\Fpq{p_2}{q_2}\in\mdg$.
\end{proposition}

\begin{proof}
    We have $F_p^c=(q_1,p_2,p_3)$ and $p_2,p_3\in F_q\setminus F_p$. Moreover, $(\Fpq{p_3}{q_2})^c=\{q_1,p_3,2n-1\}$. By \Cref{corollary:range_of_x_and_z} for $F_p$, $p_3\ge q_1+3$ and $q_1\le 2n-4$.  This gives $2n-1\ge q_1+3$. Since $3\le q_1\le 2n-4$, \Cref{corollary:x_sim_z_and_x_is_1_or_2} implies $q_1\nsim p_3$ and $q_1\nsim2n-1$. Thus $\Fpq{p_3}{q_2}\in\mdg$.

    Now, let $\Fpq{p_3}{q_2}\notin\A$. This means that $\Fpq{p_3}{q_2}\in\BC$. Suppose $p_3\le 2n-2$. Then $p_3<q_3$. Since $p_1=q_1$, \Cref{proposition:Fq_p3_beta} (for $\bt=q_2$ and $\gm=q_3$) implies $p_3=2n-1$, a contradiction. Hence $p_3\ge 2n-1$. It follows that $p_3=2n$ (as $p_3\ne q_3=2n-1$).
    Thus $(\Fpq{p_3}{q_2})^c=(q_1,2n-1,2n)$. By \Cref{remark:F_if_then_A}\ref{y_z_2n-1_2n} for $\Fpq{p_3}{q_2}$, $q_1\ne 2n-5$.
    
    We now show that $\Fpq{p_2}{q_2}\in\mdg$. Note that $(\Fpq{p_2}{q_2})^c=\{q_1,p_2,2n-1\}$. Since $3\le q_1=p_1<p_2<p_3=2n$, it follows that $q_1,p_2\notin\{1,2n\}$. Using $q_1\le 2n-4$, we get $\{q_1,p_2\}\ne\{2n-3,2n-2\}$. 
\begin{itemize}
    \item Let $t=0$. Then $q_1\le 2n-4$ and $q_1\ne 2n-5$ imply $\{q_1,p_2\}\ne\{2n-5+t,2n-3+t\}=\{2n-5,2n-3\}$.    
    \item Let $t=1$. Since $F_q\in\B$ and $q_3=2n-1$, $F_q$ satisfies one of the conditions $(\B_1)$, $(\B_3)$ and $(\B_6)$. This gives $q_1\le 2n-5$, and hence $\{q_1,p_2\}\ne\{2n-5+t,2n-3+t\}=\{2n-4,2n-2\}$. 
\end{itemize}
    Therefore $\Fpq{p_2}{q_2}\in\mdg$ by \Cref{proposition:disconnected_2n-1_2n}\ref{disc_2n-1}.
\end{proof}

\begin{proposition}\label{proposition:B1_to_B7_p1<q1}
	Let $F_q\in\B$ and $p_1<q_1$.
\begin{enumerate}[label=(\roman*)]
    \item\label{B1_B2} If $F_q$ satisfies $(\B_1)$ or $(\B_2)$, then $F_r=\Fpq{p_1}{q_2}$ satisfies \eqref{eqn:asterick} for the pair $F_p\so F_q$.
    \item\label{B3_to_B7} If $F_q$ satisfies one of the conditions from $(\B_3)$ to $(\B_7)$, then $F_r=\Fpq{p_1}{q_1}$ satisfies \eqref{eqn:asterick} for the pair $F_p\so F_q$.
\end{enumerate}
\end{proposition}

\begin{proof} Using $p_1<q_1$, we get $p_1\in F_q\setminus F_p$.
\begin{enumerate}[label=(\roman*)]
    \item Let $F_q$ satisfy $(\B_1)$ or $(\B_2)$. Then $q_1$ is odd, $3\le q_1\le 2n-5$ and $q_3\in\{2n-1,2n\}$. We have $(\Fpq{p_1}{q_2})^c=(p_1,q_1,q_3)$. By \Cref{proposition:adjacency_in_BC}\ref{z_isolated}, $q_1\nsim q_3$.

	Suppose $p_1\sim q_1$ and $p_1\sim q_3$. Since $p_1<q_1\le 2n-5$, $q_3>p_1+3$. By \Cref{corollary:x_sim_z_and_x_is_1_or_2}, $(p_1,q_3)\in\{(1,2n-1),(2,2n)\}$. If $F_q$ satisfies $(\B_1)$, then $q_1\ge 5$ and $q_3=2n-1$. This gives $p_1=1$, a contradiction to $p_1\sim q_1$ (as $N(1)=\{2,3,2n-1\}$). If $F_q$ satisfies $(\B_2)$, then $q_3=2n$, and thus $p_1=2$. Since $q_1\ge 3$ is odd, it follows that $p_1\nsim q_1$ (as $N(2)=\{1,4,2n\}$), again a contradiction. Therefore $p_1\nsim q_1$ or $p_1\nsim q_3$. Using $q_1\nsim q_3$, we get $\Fpq{p_1}{q_2}\in\mdg$.

	Moreover, $\Fpq{p_1}{q_2}\notin\C$ by \Cref{remark:if_F_in_B_C}\ref{If_F_in_C} (as $q_1$ is odd). Since $p_1<q_2$, the result follows from \Cref{proposition:Fq_in_B_p1<q1}.

	\item Let $F_q$ satisfy one of the conditions from $(\B_3)$ to $(\B_7)$. This gives $q_2\in\{q_1+2,q_1+3\}$ and $q_2\le 2n-2$. Note that $(\Fpq{p_1}{q_1})^c=(p_1,q_2,q_3)$ with $p_1+3\le q_2\le 2n-2$. Since $q_2\nsim q_3$ by \Cref{proposition:adjacency_in_BC}\ref{z_isolated}, $\Fpq{p_1}{q_1}\in\mdg$ by \Cref{corollary:x+3<=y<=2n-2}\ref{cor_y_x+3_in_M}.

	We now show that $\Fpq{p_1}{q_1}\notin\C$. On the contrary, suppose that $\Fpq{p_1}{q_1}\in\C$. Then $q_2\in\{4,6\}$ and $q_3=2n-1$ by \Cref{remark:if_F_in_B_C}\ref{If_F_in_C}. It follows that $F_q$ satisfies $(\B_3)$, $(\B_5)$ or $(\B_6)$. If $F_q$ satisfies $(\B_3)$, then $q_2=q_1+2$ with $q_1\ge 3$ and $q_1\ne 4$, which gives $q_2\notin\{4,6\}$. If $F_q$ satisfies $(\B_5)$, then $q_2=q_3-1=2n-2\ge 8$ (as $n\ge 5$). If $F_q$ satisfies $(\B_6)$, then $q_2=q_1+3\ge 8$. In each case, $q_2\notin\{4,6\}$, a contradiction. Therefore $\Fpq{p_1}{q_1}\notin\C$.

	Since $p_1<q_1$, the result follows from \Cref{proposition:Fq_in_B_p1<q1}.
    \qedhere
\end{enumerate}
\end{proof}

\begin{proposition}\label{proposition:B1_B2_alpha_q1}
	Suppose $F_q$ satisfies $(\B_1)$ or $(\B_2)$. Let $q_2<\al\le 2n-2$, and let $(q_2,q_3)\ne(2n-4,\omega'_t)$. Then $\Fpq{\al}{q_1}\in\mdg\setminus\C$. Moreover, if $\Fpq{\al}{q_1}\notin\A$, then $\al=q_2+2$ or $(q_2,\al,q_3)=(2n-4,2n-3,\omega_t)$.
\end{proposition}

\begin{proof}
	Since $F_q$ satisfies $(\B_1)$ or $(\B_2)$, it follows that $q_1$ is odd, $3\le q_1\le 2n-5$, $q_2=q_1+1$ and $q_3\in\{2n-1,2n\}$. This means that $q_2$ is even and $4\le q_2\le 2n-4$.  Note that $(\Fpq{\al}{q_1})^c=(q_2,\al,q_3)$. Clearly, $q_2,\al\notin\{1,2,2n-1,2n\}$ and $\{q_2,\al\}\ne\{2n-3,2n-2\}$.

	First, let $F_q$ satisfy $(\B_1)$. Then $q_1\ge 5$ and $q_3=2n-1$. If $t=0$, then $\{q_2,\al\}\ne\{2n-5+t,2n-3+t\}=\{2n-5,2n-3\}$ (as $q_2$ is even); if $t=1$, then $\{q_2,\al\}\ne\{2n-5+t,2n-3+t\}=\{2n-4,2n-2\}$ (as $(q_2,q_3)\ne(2n-4,\omega'_1)=(2n-4,2n-1)$). By \Cref{proposition:disconnected_2n-1_2n}\ref{disc_2n-1}, $\Fpq{\al}{q_1}\in\mdg$. Moreover, $\Fpq{\al}{q_1}\notin\C$ by \Cref{remark:if_F_in_B_C}\ref{If_F_in_C} (as $q_2>q_1\ge 5$).

	Now, let $F_q$ satisfy $(\B_2)$. Then $q_3=2n$. If $t=0$, then $\{q_2,\al\}\ne\{2n-4-t,2n-2-t\}=\{2n-4,2n-2\}$ (as $(q_2,q_3)\ne(2n-4,\omega'_0)=(2n-4,2n)$); if $t=1$, then $\{q_2,\al\}\ne\{2n-4-t,2n-2-t\}=\{2n-5,2n-3\}$ (as $q_2$ is even). Hence $\Fpq{\al}{q_1}\in\mdg$ by \Cref{proposition:disconnected_2n-1_2n}\ref{disc_2n}. Since $q_3=2n$, \Cref{remark:if_F_in_B_C}\ref{If_F_in_C} implies $\Fpq{\al}{q_1}\notin\C$.

	In either case, $\Fpq{\al}{q_1}\in\mdg\setminus\C$. Suppose $\Fpq{\al}{q_1}\notin\A$. Then $\Fpq{\al}{q_1}\in\B$. If $\al\ge q_2+3$, then $\Fpq{\al}{q_1}\in\A$ by \Cref{corollary:x+3<=y<=2n-2}\ref{cor_y_x+3_not_A} (as $q_2$ is even and $\al\le 2n-2$), a contradiction. Thus $\al\in\{q_2+1,q_2+2\}$. If $\al=q_2+1$, then $(q_2,\al,q_3)=(2n-4,2n-3,\omega_t)$ by \Cref{remark:if_F_in_B_C}\ref{shape_x+1} (as $q_2$ is even). Therefore $\al=q_2+2$ or $(q_2,\al,q_3)=(2n-4,2n-3,\omega_t)$.
\end{proof}

\begin{proposition}\label{proposition:B6_B7_alpha_q2}
	Suppose $F_q$ satisfies $(\B_6)$ or $(\B_7)$, $\al\in F_q\setminus F_p$ with $q_1<\al\le 2n-2$ and $\al\ne 2$. Then $F_r=\Fpq{\al}{q_2}$ satisfies \eqref{eqn:asterick} for the pair $F_p\so F_q$.
\end{proposition}

\begin{proof}
	Since $F_q$ satisfies $(\B_6)$ or $(\B_7)$, it follows that $q_1\le 2n-7$, $q_2=q_1+3$ and $q_3\in\{2n-1,2n\}$. Using $q_1<\al\le 2n-2$, we get $(\Fpq{\al}{q_2})^c=(q_1,\al,q_3)$. Note that $q_1,\al\notin\{2n-1,2n\}$ and $\{q_1,\al\}\notin\{\{2n-5+t,2n-3+t\},\{2n-4-t,2n-2-t\},\{2n-3,2n-2\}\}$ (as $q_1\le 2n-7$). 	
	
    First, let $F_q$ satisfy $(\B_6)$. This gives $q_1\ge 5$ and $q_3=2n-1$. Since $q_1<\al$, $1\notin\{q_1,\al\}$. By \Cref{proposition:disconnected_2n-1_2n}\ref{disc_2n-1}, $\Fpq{\al}{q_2}\in\mdg$. Moreover, \Cref{remark:if_F_in_B_C}\ref{If_F_in_C}  implies $\Fpq{\al}{q_2}\notin\C$ (as $q_1\ge 5$). 
	 
	Now, let $F_q$ satisfy $(\B_7)$. Then $q_1$ is odd and $q_3=2n$. This implies $q_1\ne2$. Since  $\al\ne 2$, \Cref{proposition:disconnected_2n-1_2n}\ref{disc_2n} yields $\Fpq{\al}{q_2}\in\mdg$. Using $q_3=2n$, we get $\Fpq{\al}{q_2}\notin\C$ by \Cref{remark:if_F_in_B_C}\ref{If_F_in_C}.

    In either case, $\Fpq{\al}{q_2}\in\mdg\setminus\C$. Since $\al\in F_q\setminus F_p$, $\al\ne q_2$. If $\al>q_2= q_1+3$, then \Cref{remark:if_F_in_B_C}\ref{shape_y} implies $\Fpq{\al}{q_2}\in\A$ (as $\al\le 2n-2$). This means that $\al<q_2$ or $\Fpq{\al}{q_2}\in\A$. Hence the result follows from \Cref{proposition:Fq_in_B_p1<q1}.
\end{proof}

\begin{lemma}\label{lemma:Fq_in_B}
	Suppose $F_q\in\B$. Then there exists a facet $F_r\in\mdg$ that satisfies \eqref{eqn:asterick} for the pair $F_p\so F_q$.
\end{lemma}

\begin{proof}
	Recall that $F_p^c=(p_1,p_2,p_3)$ and $F_q^c=(q_1,q_2,q_3)$. Since $F_q\in\B$ and $F_p\so F_q$, we have $F_p\in\AB$ by \Cref{definition:shelling_order}. Moreover, $F_p\in\A$ whenever $F_q\lo F_p$. By \Cref{definition:lexicographic_order}, it follows that if $p_1>q_1$, or $p_1=q_1$ and $p_2>q_2$, then $F_p\in\A$. 
	
	Further, if $|F_p^c\cap F_q^c|=2$, then \Cref{proposition:Fr_is_Fp} implies that $F_r=F_p$ satisfies \eqref{eqn:asterick}. Therefore, we assume that $|F_p^c\cap F_q^c|\le 1$.
	Since $F_q\in\B$, $F_q$ satisfies one of the conditions from $(\B_1)$ to $(\B_9)$.
\begin{enumerate}
	\item Suppose $F_q$ satisfies $(\B_1)$. Then $F_q^c=(q_1,q_1+1,2n-1)$, where $q_1$ is odd and $5\le q_1\le2n-5$. Thus $q_2=q_1+1$ is even, $6\le q_2\le 2n-4$ and $q_3=2n-1$.

		If $p_1<q_1$, then $F_r=\Fpq{p_1}{q_2}$ satisfies \eqref{eqn:asterick} by \Cref{proposition:B1_to_B7_p1<q1}\ref{B1_B2}. So, let $p_1\ge q_1$. We consider two cases: (a) $p_1=q_1$ and (b) $p_1>q_1$.
\begin{enumerate}

	\item Let $p_1=q_1$. Since $|F_p^c\cap F_q^c|\le 1$, we have $\{p_2,p_3\}\cap\{q_2,q_3\}=\emptyset$. Thus $p_2,p_3\in F_q\setminus F_p$. Further, $p_2>p_1$ and $p_2\ne q_2=q_1+1$ imply $p_2>q_2$. This means that $F_p\in\A$. 
	
	Since $q_1\ge 5$ and $q_3=2n-1$, \Cref{proposition:p1=q1_q3=2n-1} yields $\Fpq{p_3}{q_2}\in\mdg$. If $\Fpq{p_3}{q_2}\in\A$, then $F_r=\Fpq{p_3}{q_2}$ satisfies \eqref{eqn:asterick} by \Cref{proposition:Fq_in_B_p1<q1}. Now, let $\Fpq{p_3}{q_2}\notin\A$. Then $p_3=2n$ and $q_1\ne 2n-5$ by \Cref{proposition:p1=q1_q3=2n-1}. This gives $q_1\le 2n-7$ (as $q_1$ is odd) and $q_2\ne 2n-4$.  Since $p_2<p_3=2n$ and $p_2\ne q_3$, we have $p_2\le 2n-2$. By \Cref{proposition:B1_B2_alpha_q1} (for $\al=p_2$), $\Fpq{p_2}{q_1}\in\mdg\setminus\C$ (as $p_2>q_2$).
	Suppose $\Fpq{p_2}{q_1}\notin\A$. Since $q_2\ne 2n-4$, \Cref{proposition:B1_B2_alpha_q1} implies $p_2=q_2+2=q_1+3$. Thus $F_p^c=(q_1,q_1+3,2n)$. By \Cref{proposition:if_this_then_F_in_BC}\ref{y=x+3}, $F_p\in\BC$ (as $q_1$ is odd and $q_1\le 2n-7$), a contradiction to $F_p\in\A$. Therefore $\Fpq{p_2}{q_1}\in\A$, and $F_r=\Fpq{p_2}{q_1}$ satisfies \eqref{eqn:asterick} by \Cref{proposition:Fq_in_B_p1<q1}.

	\item Let $p_1>q_1$. Then $F_p\in\A$. Moreover, $q_2=q_1+1$ implies $p_1\ge q_2$.
\begin{itemize}
	\item 	Let $p_1=q_2$. This gives $q_3\notin\{p_2,p_3\}$ (as $|F_p^c\cap F_q^c|\le 1$). Note that $p_2,p_3\in F_q\setminus F_p$. Since $p_1<p_2<p_3$ and $p_2\ne q_3=2n-1$, we have $q_2<p_2\le 2n-2$. 
	
	Suppose $t=1$ and $q_2=2n-4$. By \Cref{corollary:range_of_x_and_z} for $F_p$, $p_3\ge p_1+3=2n-1$. Using $p_3\ne q_3$, we get $p_3=2n$. Moreover, $2n-4=p_1<p_2\le 2n-2$ implies $p_2\in\{2n-3,2n-2\}$. Thus $F_p^c=(2n-4,2n-3,2n)$ or $F_p^c=(2n-4,2n-2,2n)$. It follows that $F_p$ satisfies $(\B_9)$ or $(\B_4)$, a contradiction to $F_p\in\A$. Hence $q_2\ne 2n-4$ if $t=1$. Since $q_3=2n-1\ne \omega_0'$, we get $(q_2,q_3)\ne(2n-4,\omega_t')$.
	
	 By \Cref{proposition:B1_B2_alpha_q1} (for $\al=p_2$), $\Fpq{p_2}{q_1}\in\mdg\setminus\C$. If $\Fpq{p_2}{q_1}\in\A$, then $F_r=\Fpq{p_2}{q_1}$ satisfies \eqref{eqn:asterick} by \Cref{proposition:Fq_in_B_p1<q1}.
		So, assume $\Fpq{p_2}{q_1}\notin\A$. By \Cref{proposition:B1_B2_alpha_q1}, $p_2=q_2+2$ or $(q_2,p_2,q_3)=(2n-4,2n-3,\omega_t)$.

	First, let $p_2=q_2+2$. Then $F_p^c=(p_1,p_1+2,p_3)$. Suppose $p_3=2n$. Since $p_1=q_2$, it follows that $p_1$ is even and $6\le p_1\le 2n-4$. By \Cref{proposition:if_this_then_F_in_BC}\ref{y=x+2}, $F_p\in\BC$, a contradiction to $F_p\in\A$. Hence $p_3\le 2n-2$ (as $p_3\ne q_3$). We have $(\Fpq{p_3}{q_2})^c=(q_1,p_3,q_3)$. Since $q_1\nsim q_3$ by \Cref{proposition:adjacency_in_BC}\ref{z_isolated} and $p_3\ge p_2+1=q_2+3=q_1+4$,  \Cref{corollary:x+3<=y<=2n-2}\ref{cor_y_x+3_in_M} implies $\Fpq{p_3}{q_2}\in\mdg$. Moreover, $\Fpq{p_3}{q_2}\in\A$ by \Cref{remark:if_F_in_B_C}\ref{shape_y} (as $q_1+4\le p_3\le 2n-2$). Therefore $F_r=\Fpq{p_3}{q_2}$ satisfies \eqref{eqn:asterick} by \Cref{proposition:Fq_in_B_p1<q1}.

	Now, let $(q_2,p_2,q_3)=(2n-4,2n-3,\omega_t)$. Then $q_2=q_1+1$ gives $q_1=2n-5$. Since $p_1=q_2$, \Cref{corollary:range_of_x_and_z} (for $F_p$) implies $p_3\ge p_1+3=2n-1$, and hence $p_3=2n$ (as $p_3\ne q_3$). This means that $(\Fpq{p_3}{q_2})^c=(2n-5,2n-1,2n)$. By \Cref{corollary:x_sim_z_and_x_is_1_or_2}, $2n-5\nsim 2n-1$ and $2n-5\nsim 2n$ (as $2n-5\ge 3$). Thus $\Fpq{p_3}{q_2}\in\mdg$. By \Cref{remark:F_if_then_A}\ref{y_z_2n-1_2n}, $\Fpq{p_3}{q_2}\in\A$. Hence $F_r=\Fpq{p_3}{q_2}$ satisfies \eqref{eqn:asterick} by \Cref{proposition:Fq_in_B_p1<q1}.
	
	\item Let $p_1>q_2$. Since $p_1\le 2n-4$ by \Cref{corollary:range_of_x_and_z} (for $F_p$), we have $q_2\le 2n-6$ (as $q_2$ is even) and $p_1<q_3$. Thus $p_1\in F_q\setminus F_p$. By \Cref{proposition:B1_B2_alpha_q1} (for $\al=p_1$), $\Fpq{p_1}{q_1}\in\mdg\setminus\C$. If $\Fpq{p_1}{q_1}\in\A$, then $F_r=\Fpq{p_1}{q_1}$ satisfies \eqref{eqn:asterick} by \Cref{proposition:Fq_in_B_p1<q1}. Now, let $\Fpq{p_1}{q_1}\notin\A$. By \Cref{proposition:B1_B2_alpha_q1}, $p_1=q_2+2$ (as $q_2\le 2n-6$). Since $q_2$ is even,  $p_1\ne 2n-5$.  Therefore,  $F_p\in\A$ implies $p_2\le 2n-2<q_3$ by \Cref{corollary:x_even_y_le_2n-2}. Moreover, $p_2>q_2+2$ (as $p_2>p_1$). This gives $p_2\in F_q\setminus F_p$. Since $q_2+2<p_2\le 2n-2$ and $q_2\le 2n-6$, it follows that $\Fpq{p_2}{q_1}\in\A$ by  \Cref{proposition:B1_B2_alpha_q1} (for $\al=p_2$). Hence $F_r=\Fpq{p_2}{q_1}$ satisfies \eqref{eqn:asterick} by \Cref{proposition:Fq_in_B_p1<q1}.
\end{itemize}
\end{enumerate}

	\item Suppose $F_q$ satisfies $(\B_2)$. We get $F_q^c=(q_1,q_1+1,2n)$, where $q_1$ is odd and $3\le q_1\le 2n-5$. It follows that $q_2=q_1+1$ is even, $4\le q_2\le 2n-4$ and $q_3=2n$. 

\begin{claim}\label{claim:B2_v_q3} 
    Let $\al\in F_q\setminus F_p$ with $q_2+3\le\al\le 2n-1$. Then $\Fpq{\al}{q_3}\in\mdg$. Moreover, if $\Fpq{\al}{q_3}\in\C$, then $(q_1,\al)=(3,2n-1)$.
\end{claim}

\begin{proof}[Proof of \Cref{claim:B2_v_q3}]
	We have $(\Fpq{\al}{q_3})^c=(q_1,q_2,\al)$. Since $3\le q_1<q_2$ and $q_2+3\le\al\le 2n-1$, we get $q_1\nsim\al$ and $q_2\nsim\al$ by \Cref{corollary:x_sim_z_and_x_is_1_or_2}. Hence $\Fpq{\al}{q_3}\in\mdg$. If $\Fpq{\al}{q_3}\in\C$, then $q_1\le 4$ and $\al=2n-1$ by \Cref{remark:if_F_in_B_C}\ref{If_F_in_C}. Thus $(q_1,\al)=(3,2n-1)$ (as $q_1$ is odd).
\end{proof}

	By \Cref{proposition:B1_to_B7_p1<q1}\ref{B1_B2}, if $p_1<q_1$, then $F_r=\Fpq{p_1}{q_2}$ satisfies \eqref{eqn:asterick}. Therefore, we consider two cases: (a) $p_1=q_1$ and (b) $p_1>q_1$.
\begin{enumerate}

	\item Let $p_1=q_1$.  This gives $\{p_2,p_3\}\cap\{q_2,q_3\}=\emptyset$ (as $|F_p^c\cap F_q^c|\le 1$). It follows that $p_2,p_3\in F_q\setminus F_p$. By \Cref{corollary:range_of_x_and_z} for $F_p$, $p_3\ge p_1+4=q_2+3$ (as $p_1=q_1$ is odd). Since $p_3\ne q_3$, we have $p_3\le 2n-1$. By \Cref{claim:B2_v_q3} (for $\al=p_3$), $\Fpq{p_3}{q_3}\in\mdg$. If $\Fpq{p_3}{q_3}\notin\C$, then $F_r=\Fpq{p_3}{q_3}$ satisfies \eqref{eqn:asterick} by \Cref{proposition:Fq_in_B_p1<q1} (as $p_3<q_3$).
	
	Now, let $\Fpq{p_3}{q_3}\in\C$. Then $(q_1,p_3)=(3,2n-1)$ by  \Cref{claim:B2_v_q3}. This gives $p_1=3$ and $q_2=4$. Using $p_2\ne q_2=q_1+1$ and $p_1<p_2<p_3=2n-1$, we get $q_2<p_2\le 2n-2$. Since $q_2=4\ne 2n-4$ (as $n\ge 5$), \Cref{proposition:B1_B2_alpha_q1} (for $\al=p_2$) gives $\Fpq{p_2}{q_1}\in\mdg\setminus\C$. Suppose $\Fpq{p_2}{q_1}\notin\A$. Then $p_2=q_2+2=6$ by \Cref{proposition:B1_B2_alpha_q1}. This means that $F_p^c=(3,6,2n-1)=\P_2^c$, a contradiction to $F_p\in\AB$. Therefore $\Fpq{p_2}{q_1}\in\A$, and thus $F_r=\Fpq{p_2}{q_1}$ satisfies \eqref{eqn:asterick} by \Cref{proposition:Fq_in_B_p1<q1}.
	
	\item Let $p_1>q_1$. Then $F_p\in\A$ and $p_1\ge q_2$ (as $q_2=q_1+1$).
\begin{itemize}
	\item Let $p_1=q_2$. Since $|F_p^c\cap F_q^c|\le 1$, $q_3\notin\{p_2,p_3\}$. This implies $p_2,p_3\in F_q\setminus F_p$. Moreover, $p_3\le 2n-1$ (as $p_3\ne q_3=2n$) and $q_2<p_2\le 2n-2$. By \Cref{corollary:range_of_x_and_z} for $F_p$, $p_3\ge p_1+3=q_2+3$.

	Suppose $t=0$ and $q_2=2n-4$. Then $p_3\ge 2n-1$, which implies $p_3=2n-1$. Further, $2n-4=p_1<p_2\le 2n-2$ gives $p_2\in\{2n-3,2n-2\}$. Thus $F_p^c=(2n-4,2n-3,2n-1)$ or $F_p^c=(2n-4,2n-2,2n-1)$. It follows that $F_p$ satisfies $(\B_9)$ or $(\B_3)$, a contradiction. Hence $q_2\ne 2n-4$ if $t=0$. This means that $(q_2,q_3)\ne(2n-4,\omega_t')$ (as $q_3=2n\ne\omega_1'$).
	
	 By \Cref{proposition:B1_B2_alpha_q1} (for $\al=p_2$), $\Fpq{p_2}{q_1}\in\mdg\setminus\C$. If $\Fpq{p_2}{q_1}\in\A$, then \Cref{proposition:Fq_in_B_p1<q1} implies that $F_r=\Fpq{p_2}{q_1}$ satisfies \eqref{eqn:asterick}.	Now, let $\Fpq{p_2}{q_1}\notin\A$. Using \Cref{proposition:B1_B2_alpha_q1}, we get $p_2=q_2+2$ or $(q_2,p_2,q_3)=(2n-4,2n-3,\omega_t)$. 
	
	Since $q_2+3\le p_3\le 2n-1$, \Cref{claim:B2_v_q3} (for $\al=p_3$) gives $\Fpq{p_3}{q_3}\in\mdg$. Suppose $\Fpq{p_3}{q_3}\in\C$. Then $(q_1,p_3)=(3,2n-1)$ by \Cref{claim:B2_v_q3}. This gives $p_1=q_2=4$. Since $4\ne 2n-4$, it follows that $(q_2,p_2,q_3)\ne (2n-4,2n-3,\omega_t)$. Hence  $p_2=q_2+2=6$. We get $F_p^c=(4,6,2n-1)=\P_3^c$, a contradiction (as $F_p\in\A$). Therefore $\Fpq{p_3}{q_3}\notin\C$. Since $p_3<q_3$, $F_r=\Fpq{p_3}{q_3}$ satisfies \eqref{eqn:asterick} by \Cref{proposition:Fq_in_B_p1<q1}.

	\item Let $p_1>q_2$. By \Cref{corollary:range_of_x_and_z} for $F_p$, $p_1\le 2n-4$. This gives $p_1<q_3$ and $q_2<2n-4$. Thus $p_1\in F_q\setminus F_p$. By \Cref{proposition:B1_B2_alpha_q1} (for $\al=p_1$), $\Fpq{p_1}{q_1}\in\mdg\setminus\C$. If $\Fpq{p_1}{q_1}\in\A$, then $F_r=\Fpq{p_1}{q_1}$ satisfies \eqref{eqn:asterick} by \Cref{proposition:Fq_in_B_p1<q1}. Now, let $\Fpq{p_1}{q_1}\notin\A$. Since $q_2\ne 2n-4$, \Cref{proposition:B1_B2_alpha_q1} gives $p_1=q_2+2=q_1+3$. It follows that $p_1$ is even, and hence $p_1\ne 2n-5$. Since $F_p\in\A$, $p_2\le 2n-2$ by \Cref{corollary:x_even_y_le_2n-2}. Note that $p_2\in F_q\setminus F_p$  and $p_2>p_1=q_2+2$. By \Cref{proposition:B1_B2_alpha_q1} (for $\al=p_2$), $\Fpq{p_2}{q_1}\in\A$ (as $q_2\ne 2n-4$). Therefore $F_r=\Fpq{p_2}{q_1}$ satisfies \eqref{eqn:asterick} by \Cref{proposition:Fq_in_B_p1<q1}.
\end{itemize}
\end{enumerate}

	\item Suppose $F_q$ satisfies $(\B_3)$. Then $F_q^c=(q_1,q_1+2,2n-1)$, where $3\le q_1\le 2n-4-2t$ and $q_1\notin\{4,2n-5\}$. It follows that $q_2=q_1+2\ge 5$, $q_2\ne 2n-3$ and $q_3=2n-1$. By \Cref{proposition:adjacency_in_BC}\ref{z_isolated}, $q_1\nsim q_3$ and $q_2\nsim q_3$.

	If $p_1<q_1$, then $F_r=\Fpq{p_1}{q_1}$ satisfies \eqref{eqn:asterick} by \Cref{proposition:B1_to_B7_p1<q1}\ref{B3_to_B7}. We consider two cases: (a) $p_1=q_1$ and (b) $p_1>q_1$.
\begin{enumerate}
	\item Let $p_1=q_1$. Then $\{p_2,p_3\}\cap\{q_2,q_3\}=\emptyset$ (as $|F_p^c\cap F_q^c|\le 1$), and hence $p_2,p_3\in F_q\setminus F_p$. By \Cref{proposition:p1=q1_q3=2n-1}, $\Fpq{p_3}{q_2}\in\mdg$ (as $q_1\ge 3$ and $q_3=2n-1$). If $\Fpq{p_3}{q_2}\in\A$, then \Cref{proposition:Fq_in_B_p1<q1} implies that \eqref{eqn:asterick} is satisfied by $F_r=\Fpq{p_3}{q_2}$. Now, let $\Fpq{p_3}{q_2}\notin\A$. Using \Cref{proposition:p1=q1_q3=2n-1}, we get $p_3=2n$ and $\Fpq{p_2}{q_2}\in\mdg$. Note that $(\Fpq{p_2}{q_2})^c=(q_1,p_2,2n-1)$ and $p_2\le2n-2$ (as $p_2<p_3=2n$ and $p_2\ne q_3$). Moreover, $p_2\ne q_2$.
		
	First, let $p_2<q_2$. Then $p_2=q_1+1$. If $\Fpq{p_2}{q_2}\notin\C$, then $F_r=\Fpq{p_2}{q_2}$ satisfies \eqref{eqn:asterick} by \Cref{proposition:Fq_in_B_p1<q1}. So, assume $\Fpq{p_2}{q_2}\in\C$. By \Cref{remark:if_F_in_B_C}\ref{If_F_in_C}, $(q_1,p_2)=(3,4)$. This gives $q_2=5$ and $(\Fpq{p_2}{q_1})^c=(4,5,2n-1)$. Clearly, $\Fpq{p_2}{q_1}\in\mdg$ (as $n\ge 5$). Since $4$ is even and $4\ne 2n-4$, $\Fpq{p_2}{q_1}\in\A$ by \Cref{remark:if_F_in_B_C}\ref{shape_x+1}. Hence $F_r=\Fpq{p_2}{q_1}$ satisfies \eqref{eqn:asterick} by \Cref{proposition:Fq_in_B_p1<q1}.

	Now, let $p_2>q_2$. Then $p_2\ge q_1+3$. Suppose $\Fpq{p_2}{q_2}\notin\A$. Since $(\Fpq{p_2}{q_2})^c=(q_1,p_2,2n-1)$ with $p_2\le2n-2$,  \Cref{remark:if_F_in_B_C}\ref{shape_y} and \ref{shape_x+3} imply that $p_2=q_1+3$ and $q_1$ is odd. This gives $F_p^c=(q_1,q_1+3,2n)$. Using $q_1\le 2n-4-2t$ and $q_1\ne 2n-5$, we get $q_1\le 2n-7$. Thus  $F_p\in\BC$ by \Cref{proposition:if_this_then_F_in_BC}\ref{y=x+3}. Recall that $p_1=q_1$ and $p_2>q_2$ imply $F_p\in\A$, a contradiction. Therefore $\Fpq{p_2}{q_2}\in\A$, and hence $F_r=\Fpq{p_2}{q_2}$ satisfies \eqref{eqn:asterick} by \Cref{proposition:Fq_in_B_p1<q1}.

	\item Let $p_1>q_1$. This gives $F_p\in\A$. We now consider the following subcases.
\begin{itemize}
	\item Let $p_1<q_2$. Note that $p_1\in F_q\setminus F_p$ and $(\Fpq{p_1}{q_1})^c=(p_1,q_2,2n-1)$. Using $q_2=q_1+2$, we get $p_1=q_1+1$, and thus $q_2=p_1+1$. By \Cref{corollary:range_of_x_and_z} for $F_p$, $p_1\le 2n-4$. Since $q_1\ge3$ and $q_1\ne 2n-5$, it follows that $4\le p_1\le 2n-5$, and hence $5\le q_2\le 2n-4$. Observe that $p_1,q_2\notin\{1,2n\}$ and $\{p_1,q_2\}\notin\big\{\{2n-5+t,2n-3+t\},\{2n-3,2n-2\}\big\}$. Therefore $\Fpq{p_1}{q_1}\in\mdg$ by \Cref{proposition:disconnected_2n-1_2n}\ref{disc_2n-1}. If $\Fpq{p_1}{q_1}\in\A$, then $F_r=\Fpq{p_1}{q_1}$ satisfies \eqref{eqn:asterick} by \Cref{proposition:Fq_in_B_p1<q1}.

	Now, let $\Fpq{p_1}{q_1}\notin\A$. This gives $\Fpq{p_1}{q_1}\in\BC$. Suppose $p_1$ is even. Then \Cref{remark:if_F_in_B_C}\ref{shape_x+1} implies $p_1=2n-4$, a contradiction to $p_1\le 2n-5$. Hence $p_1$ is odd. By \Cref{remark:adjacency_of_vertices}, $q_1\nsim p_1$ (as $q_1=p_1-1$ is even). 
    We have $(\Fpq{p_1}{q_2})^c=(q_1,p_1,q_3)$. Since $q_1\nsim q_3$,  $\Fpq{p_1}{q_2}\in\mdg$. Moreover, $\Fpq{p_1}{q_2}\notin\C$ by \Cref{remark:if_F_in_B_C}\ref{If_F_in_C} (as $p_1$ is odd). Using $p_1<q_2$, we get that $F_r=\Fpq{p_1}{q_2}$ satisfies \eqref{eqn:asterick} by \Cref{proposition:Fq_in_B_p1<q1}.

	\item Let $p_1=q_2$. Then $|F_p^c\cap F_q^c|\le 1$ implies $q_3\notin\{p_2,p_3\}$. We get $p_2,p_3\in F_q\setminus F_p$. Note that $(\Fpq{p_3}{q_1})^c=\{q_2,q_3,p_3\}$. By \Cref{corollary:range_of_x_and_z} for $F_p$, $p_3\ge p_1+3=q_2+3$. Since $q_2\ge 5$ and $q_2\ne 2n-3$, \Cref{corollary:x_sim_z_and_x_is_1_or_2} implies $q_2\nsim p_3$. Using $q_2\nsim q_3$, we have $\Fpq{p_3}{q_1}\in\mdg$. 
	If $\Fpq{p_3}{q_1}\in\A$, then $F_r=\Fpq{p_3}{q_1}$ satisfies \eqref{eqn:asterick} by \Cref{proposition:Fq_in_B_p1<q1}.

	Now, let $\Fpq{p_3}{q_1}\notin\A$. It follows that $\Fpq{p_3}{q_1}\in\BC$. Suppose $p_3<q_3$. Since $p_1=q_2$,  $F_q^c=\{p_1,q_1,q_3\}$. By \Cref{proposition:Fq_p3_beta} (for $\bt=q_1$ and $\gamma=q_3$), $p_3=2n-1=q_3$, a contradiction. Hence $p_3\ge q_3$. Since $q_3\notin\{p_2,p_3\}$, we obtain $p_3=2n$ and $p_2\le 2n-2$.
	
    Using $p_2>p_1=q_2=q_1+2$, we get $p_2\ge q_1+3$. Observe that $(\Fpq{p_2}{q_2})^c=(q_1,p_2,q_3)$. Since $q_1\nsim q_3$, $\Fpq{p_2}{q_2}\in\mdg$ by \Cref{corollary:x+3<=y<=2n-2}\ref{cor_y_x+3_in_M}. Suppose $\Fpq{p_2}{q_2}\notin\A$. Then \Cref{remark:if_F_in_B_C}\ref{shape_y} and \ref{shape_x+3} imply that $p_2=q_1+3$ and $q_1$ is odd (as $p_2\le2n-2$). Consequently, $F_p^c=(p_1,p_1+1,2n)$, where $p_1=q_1+2$ is odd. Since $p_1<p_2\le 2n-2$, $F_p\in\BC$ by \Cref{proposition:if_this_then_F_in_BC}\ref{y=x+1}, a contradiction to $F_p\in\A$. Therefore $\Fpq{p_2}{q_2}\in\A$. By \Cref{proposition:Fq_in_B_p1<q1}, $F_r=\Fpq{p_2}{q_2}$ satisfies \eqref{eqn:asterick}.

	\item Let $p_1>q_2$. By \Cref{corollary:range_of_x_and_z} for $F_p$, $p_1\le 2n-4$. Thus $p_1<q_3$, which gives $p_1\in F_q\setminus F_p$. We have $(\Fpq{p_1}{q_2})^c=(q_1,p_1,q_3)$ with $p_1\ge q_1+3$ (as $q_2=q_1+2$). Since $q_1\nsim q_3$, \Cref{corollary:x+3<=y<=2n-2}\ref{cor_y_x+3_in_M} implies $\Fpq{p_1}{q_2}\in\mdg$. If $\Fpq{p_1}{q_2}\in\A$, then \Cref{proposition:Fq_in_B_p1<q1} implies that $F_r=\Fpq{p_1}{q_2}$ satisfies \eqref{eqn:asterick}.

	Now, let $\Fpq{p_1}{q_2}\notin\A$. Then $p_1=q_1+3$ and $q_1$ is odd by \Cref{remark:if_F_in_B_C}\ref{shape_y} and \ref{shape_x+3} (as $p_1\le2n-4$). This means that $p_1$ is even, and hence $p_1\ne 2n-5$. Since $F_p\in\A$, \Cref{corollary:x_even_y_le_2n-2} implies $p_2\le 2n-2$. Thus $p_2\in F_q\setminus F_p$. Note that $(\Fpq{p_2}{q_2})^c=(q_1,p_2,q_3)$ with $p_2\ge p_1+1=q_1+4$. By \Cref{corollary:x+3<=y<=2n-2}\ref{cor_y_x+3_in_M}, $q_1\nsim q_3$ implies $\Fpq{p_2}{q_2}\in\mdg$. Moreover, $\Fpq{p_2}{q_2}\in\A$ by \Cref{remark:if_F_in_B_C}\ref{shape_y}. Hence $F_r=\Fpq{p_2}{q_2}$ satisfies \eqref{eqn:asterick} by \Cref{proposition:Fq_in_B_p1<q1}.
\end{itemize}
\end{enumerate}

		\item Suppose $F_q$ satisfies $(\B_4)$. It follows that $F_q^c=(q_1,q_1+2,2n)$, where $1\le q_1\le 2n-6+2t$ and $q_1\notin\{2,2n-5\}$. This gives $q_2=q_1+2\ge 3$, $q_2\ne 2n-3$ and $q_3=2n$. Moreover, $q_1\nsim q_3$ and $q_2\nsim q_3$ by \Cref{proposition:adjacency_in_BC}\ref{z_isolated}.

	If $p_1<q_1$, then \Cref{proposition:B1_to_B7_p1<q1}\ref{B3_to_B7} implies that \eqref{eqn:asterick} is satisfied by taking $F_r=\Fpq{p_1}{q_1}$. Therefore, we consider two cases: (a) $p_1=q_1$ and (b) $p_1>q_1$.
\begin{enumerate}
	\item Let $p_1=q_1$. Since $|F_p^c\cap F_q^c|\le 1$, $\{p_2,p_3\}\cap\{q_2,q_3\}=\emptyset$. Note that $p_2,p_3\in F_q\setminus F_p$. Further, $p_3\ne q_3=2n$ implies $p_3\le 2n-1<q_3$, and hence $p_2\le 2n-2$. We have $(\Fpq{p_3}{q_2})^c=(q_1,p_3,q_3)$. If $\Fpq{p_3}{q_2}\in\A$, then $F_r=\Fpq{p_3}{q_2}$ satisfies \eqref{eqn:asterick} by \Cref{proposition:Fq_in_B_p1<q1}.

	Now, assume $\Fpq{p_3}{q_2}\notin\A$. We consider two cases.
\begin{itemize}
	\item Let $\Fpq{p_3}{q_2}\in\mdg$. Then $\Fpq{p_3}{q_2}\in\BC$. Since $p_1=q_1$ and $p_3<q_3$, \Cref{proposition:Fq_p3_beta} (for $\bt=q_2$ and $\gamma=q_3$) gives $p_3=2n-1$. If $p_2=2$, then $p_1=1$ (as $p_1<p_2$), which implies that $\mathcal{L}_n^t[F_p^c]=\mathcal{L}_n^t[\{1,2,2n-1\}]$ is connected, a contradiction to $F_p\in\mdg$. Hence $p_2\ne 2$. It follows that $q_1,p_2\notin\{2,2n-1\}$ (as $q_1<p_2\le 2n-2$ and $q_1\ne 2$). 
	
	Observe that $(\Fpq{p_2}{q_2})^c=(q_1,p_2,2n)$. Since $q_1\le 2n-6+2t$ and $q_1\ne 2n-5$, we get $q_1\notin\{2n-4-t,2n-3\}$. Using $q_1<p_2$, we have $\{q_1,p_2\}\notin\big\{\{2n-4-t,2n-2-t\},\{2n-3,2n-2\}\big\}$. Hence \Cref{proposition:disconnected_2n-1_2n}\ref{disc_2n} implies $\Fpq{p_2}{q_2}\in\mdg$. Moreover, $\Fpq{p_2}{q_2}\notin\C$ by \Cref{remark:if_F_in_B_C}\ref{If_F_in_C}. If $p_2<q_2$, then $F_r=\Fpq{p_2}{q_2}$ satisfies \eqref{eqn:asterick} by \Cref{proposition:Fq_in_B_p1<q1}. 
	
	Now, let $p_2>q_2$. Then $F_p\in\A$ and $p_2\ge q_1+3$. Suppose $\Fpq{p_2}{q_2}\notin\A$. Since $p_2\le 2n-2$, \Cref{remark:if_F_in_B_C}\ref{shape_y} and \ref{shape_x+3} imply that $p_2=q_1+3$ and $q_1$ is odd. This means that $F_p^c=(q_1,q_1+3,2n-1)$ (as $p_3=2n-1$). Since $q_1\le 2n-4$ and $q_1\ne 2n-5$, we get $q_1\le 2n-7$. By \Cref{proposition:if_this_then_F_in_BC}\ref{y=x+3}, $F_p\in\BC$, a contradiction to $F_p\in\A$. Therefore $\Fpq{p_2}{q_2}\in\A$, and hence $F_r=\Fpq{p_2}{q_2}$ satisfies \eqref{eqn:asterick} by \Cref{proposition:Fq_in_B_p1<q1}.

	\item Let $\Fpq{p_3}{q_2}\notin\mdg$. This means that $\mathcal{L}_n^t[\{q_1,p_3,q_3\}]$ is connected. Using $q_1\nsim q_3$, we get $p_3\sim q_1$ and $p_3\sim q_3$. By \Cref{corollary:range_of_x_and_z} for $F_p$, $p_3\ge p_1+3=q_1+3$. Since $p_3\le 2n-1$, $p_3\sim q_1$ implies $(q_1,p_3)=(1,2n-1)$ by \Cref{corollary:x_sim_z_and_x_is_1_or_2}. This gives $q_2=3$ and $F_p^c=(1,p_2,2n-1)$. Note that $\mathcal{L}_n^t[\{1,2,2n-1\}]$ is connected, and thus $p_2\ne 2$. Since $p_2\ne q_2=3$,   $p_2\ge 4$.

	We have $(\Fpq{p_2}{q_2})^c=(1,p_2,2n)$. By \Cref{proposition:disconnected_2n-1_2n}\ref{disc_2n}, $\Fpq{p_2}{q_2}\in\mdg$ (as $4\le p_2\le 2n-2$). Suppose $\Fpq{p_2}{q_2}\notin\A$. Then $p_2=4$ by \Cref{remark:if_F_in_B_C}\ref{shape_y}. It follows that $F_p^c=(1,4,2n-1)=\P_4^c$, a contradiction to $F_p\in\AB$. Therefore $\Fpq{p_2}{q_2}\in\A$. By \Cref{proposition:Fq_in_B_p1<q1}, $F_r=\Fpq{p_2}{q_2}$ satisfies \eqref{eqn:asterick}.
\end{itemize}

	\item Let $p_1>q_1$. Then $F_p\in\A$. We now consider the following subcases.
\begin{itemize}
	\item Let $p_1<q_2$. Since $q_2=q_1+2$, we get $p_1=q_1+1$ and $q_2=p_1+1$. Note that $p_1\in F_q\setminus F_p$ and $(\Fpq{p_1}{q_1})^c=(p_1,q_2,q_3)$. Suppose $p_1\sim q_2$ and $p_1\sim q_3$. By \Cref{corollary:range_of_x_and_z} for $F_p$, $p_1\le 2n-4$. This gives $q_3=2n>p_1+3$. By \Cref{corollary:x_sim_z_and_x_is_1_or_2}, $p_1\sim q_3$ implies $p_1=2$. This means that $q_2=3$, and therefore $p_1\nsim q_2$ (as $N(2)=\{1,4,2n\}$), a contradiction. Thus $p_1\nsim q_2$ or $p_1\nsim q_3$. Since $q_2\nsim q_3$, $\Fpq{p_1}{q_1}\in\mdg$. If $\Fpq{p_1}{q_1}\in\A$, then $F_r=\Fpq{p_1}{q_1}$ satisfies \eqref{eqn:asterick} by \Cref{proposition:Fq_in_B_p1<q1}.

	Now, let $\Fpq{p_1}{q_1}\notin\A$. Then $\Fpq{p_1}{q_1}\in\BC$. Suppose $p_1$ is even. By \Cref{remark:if_F_in_B_C}\ref{shape_x+1}, $(p_1,q_2)=(2n-4,2n-3)$, a contradiction to $q_2\ne 2n-3$. Hence $p_1$ is odd. Since $q_1=p_1-1$ is even, $q_1\nsim p_1$ by \Cref{remark:adjacency_of_vertices}. We have $(\Fpq{p_1}{q_2})^c=(q_1,p_1,q_3)$. Using $q_1\nsim q_3$, we get $\Fpq{p_1}{q_2}\in\mdg$. Moreover, \Cref{remark:if_F_in_B_C}\ref{If_F_in_C} and $q_3=2n$ yield $\Fpq{p_1}{q_2}\notin\C$. By \Cref{proposition:Fq_in_B_p1<q1}, $F_r=\Fpq{p_1}{q_2}$ satisfies \eqref{eqn:asterick} (as $p_1<q_2$).
	
	\item Let $p_1=q_2$. Then $q_3\notin\{p_2,p_3\}$ (as $|F_p^c\cap F_q^c|\le 1$). It follows that $p_2,p_3\in F_q\setminus F_p$. Since $p_3\ne q_3=2n$, we have $p_3\le 2n-1<q_3$ and $p_2\le 2n-2$. 
	
	First, let $p_3\le 2n-2$. Using \Cref{corollary:range_of_x_and_z} for $F_p$, we get $p_3\ge p_1+3=q_2+3=q_1+5$.
 Observe that $(\Fpq{p_3}{q_2})^c=(q_1,p_3,q_3)$. By \Cref{corollary:x+3<=y<=2n-2}\ref{cor_y_x+3_in_M}, $q_1\nsim q_3$ implies $\Fpq{p_3}{q_2}\in\mdg$. Moreover,  $\Fpq{p_3}{q_2}\in\A$ by \Cref{remark:if_F_in_B_C}\ref{shape_y}. Therefore $F_r=\Fpq{p_3}{q_2}$ satisfies \eqref{eqn:asterick} by \Cref{proposition:Fq_in_B_p1<q1}.

	Now, let $p_3=2n-1$. Then $F_p^c=(q_2,p_2,2n-1)$. We have $(\Fpq{p_2}{q_2})^c=(q_1,p_2,q_3)$ with $q_1+3\le p_2\le 2n-2$ (as $p_2>p_1=q_2=q_1+2$). By \Cref{corollary:x+3<=y<=2n-2}\ref{cor_y_x+3_in_M}, $q_1\nsim q_3$ implies $\Fpq{p_2}{q_2}\in\mdg$. Suppose $\Fpq{p_2}{q_2}\notin\A$. Then \Cref{remark:if_F_in_B_C}\ref{shape_y} and \ref{shape_x+3} imply that $p_2=q_1+3$ and $q_1$ is odd. This means that $q_2=q_1+2$ is odd and $F_p^c=(q_2,q_2+1,2n-1)$. Since $3\le q_2<p_2\le 2n-2$,  $F_p\in\BC$ by \Cref{proposition:if_this_then_F_in_BC}\ref{y=x+1},  a contradiction to $F_p\in\A$. Thus $\Fpq{p_2}{q_2}\in\A$. By \Cref{proposition:Fq_in_B_p1<q1}, $F_r=\Fpq{p_2}{q_2}$ satisfies \eqref{eqn:asterick}.

	\item Let $p_1>q_2$. This gives $p_1\ge q_1+3$ (as $q_2=q_1+2$). By \Cref{corollary:range_of_x_and_z} for $F_p$, $p_1\le 2n-4<q_3$. Moreover, $p_1\in F_q\setminus F_p$. We have $(\Fpq{p_1}{q_2})^c=(q_1,p_1,q_3)$. Since $q_1\nsim q_3$, $\Fpq{p_1}{q_2}\in\mdg$ by \Cref{corollary:x+3<=y<=2n-2}\ref{cor_y_x+3_in_M} (as $q_1+3\le p_1\le 2n-4$). If $\Fpq{p_1}{q_2}\in\A$, then \Cref{proposition:Fq_in_B_p1<q1} implies that $F_r=\Fpq{p_1}{q_2}$ satisfies \eqref{eqn:asterick}.

	Now, let $\Fpq{p_1}{q_2}\notin\A$. By \Cref{remark:if_F_in_B_C}\ref{shape_y} and \ref{shape_x+3}, $p_1=q_1+3$ and $q_1$ is odd. This means that $p_1$ is even, and hence $p_1\ne 2n-5$. Since $F_p\in\A$, \Cref{corollary:x_even_y_le_2n-2} implies $p_2\le 2n-2$. Thus $p_2\in F_q\setminus F_p$. We have $(\Fpq{p_2}{q_2})^c=(q_1,p_2,q_3)$ with $p_2\ge q_1+4$ (as $p_2>p_1=q_1+3$). By \Cref{corollary:x+3<=y<=2n-2}\ref{cor_y_x+3_in_M}, $q_1\nsim q_3$ implies $\Fpq{p_2}{q_2}\in\mdg$. Moreover, $\Fpq{p_2}{q_2}\in\A$ by \Cref{remark:if_F_in_B_C}\ref{shape_y}. Hence $F_r=\Fpq{p_2}{q_2}$ satisfies \eqref{eqn:asterick} by \Cref{proposition:Fq_in_B_p1<q1}.
\end{itemize}
\end{enumerate}

    \item Suppose $F_q$ satisfies $(\B_5)$. Then $F_q^c=(q_1,q_1+3,q_1+4)$, where $q_1$ is odd and $1\le q_1\le 2n-5-2t$. This means that $q_2=q_1+3$ and $q_3=q_1+4\le 2n-1$. By \Cref{proposition:adjacency_in_BC}\ref{z_isolated}, $q_1\nsim q_3$ and $q_2\nsim q_3$.

\begin{claim}\label{claim:B5_Fq_v_q2}
	Let $\al\in F_q\setminus F_p$ with $\al>q_3$. Then $\Fpq{\al}{q_2}\in\A$.
\end{claim}

\begin{proof}[Proof of \Cref{claim:B5_Fq_v_q2}]
	We have $(\Fpq{\al}{q_2})^c=(q_1,q_3,\al)$. Suppose $q_1\sim\al$ and $q_3\sim\al$. By \Cref{corollary:x_sim_z_and_x_is_1_or_2}, $q_1\sim\al$ implies $(q_1,\al)=(1,2n-1)$ (as $\al>q_3=q_1+4$ and $q_1\le 2n-5$ is odd). Thus $q_3=5$. Since $N(2n-1)=\{1,2n-3+t,2n\}$ by \Cref{remark:adjacency_of_vertices} and $5<2n-3+t$ (as $n\ge5$), it follows that $q_3\nsim\al$, a contradiction. Hence $q_1\nsim\al$ or $q_3\nsim\al$. Using $q_1\nsim q_3$, we get $\Fpq{\al}{q_2}\in\mdg$. Suppose $\Fpq{\al}{q_2}\in\BC$. By \Cref{remark:if_F_in_B_C}\ref{shape_y}, $q_3=q_1+4$ implies $(q_3,\al)=(2n-1,2n)$. This means that $q_1=2n-5$, and hence $\Fpq{\al}{q_2}\in\A$ by \Cref{remark:F_if_then_A}\ref{y_z_2n-1_2n}, a contradiction. Therefore $\Fpq{\al}{q_2}\in\A$. This completes the proof of \Cref{claim:B5_Fq_v_q2}.
\end{proof}

    If $p_1<q_1$, then $F_r=\Fpq{p_1}{q_1}$ satisfies \eqref{eqn:asterick} by \Cref{proposition:B1_to_B7_p1<q1}\ref{B3_to_B7}. We now consider two cases: (a) $p_1=q_1$ and (b) $p_1>q_1$.
\begin{enumerate}
	\item Let $p_1=q_1$. It follows that $p_3\notin\{q_2,q_3\}$ (as $|F_p^c\cap F_q^c|\le 1$), and thus $p_3\in F_q\setminus F_p$. Since $p_1$ is odd, \Cref{corollary:range_of_x_and_z} for $F_p$ implies $p_3\ge p_1+4=q_3$. Using $p_3\ne q_3$, we get $p_3>q_3$. By \Cref{claim:B5_Fq_v_q2} (for $\al=p_3$), $\Fpq{p_3}{q_2}\in\A$. Thus $F_r=\Fpq{p_3}{q_2}$ satisfies \eqref{eqn:asterick} by \Cref{proposition:Fq_in_B_p1<q1}.

	\item Let $p_1>q_1$. This gives $F_p\in\A$. By \Cref{corollary:range_of_x_and_z} for $F_p$, $p_3\ge p_1+3\ge q_1+4=q_3$. We now consider the following subcases.
\begin{itemize}
	\item Let $p_3=q_3$. Then $q_2\notin\{p_1,p_2\}$ (as $|F_p^c\cap F_q^c|\le 1$) and $p_1\in F_q\setminus F_p$. Using $q_1<p_1<p_2<p_3=q_3=q_1+4$ and $q_2=q_1+3$, we get $p_1=q_1+1$ and $p_2=q_1+2$. Moreover, $(\Fpq{p_1}{q_1})^c=(p_1,q_2,q_3)$ with $q_2=p_1+2$ and $q_3=p_1+3\le 2n-1$. Since $q_1$ is odd, $p_1$ is even. By \Cref{corollary:x_sim_z_and_x_is_1_or_2}, $p_1\nsim q_3$. Using $q_2\nsim q_3$, we get $\Fpq{p_1}{q_1}\in\mdg$. Suppose $\Fpq{p_1}{q_1}\notin\A$. By \Cref{remark:F_if_then_A}\ref{then_F_in_A}, $q_3\ge 2n-1$. This gives $q_3=2n-1$, and hence $p_1=2n-4$ and $q_1=2n-5$. Since $q_1\le 2n-5-2t$, we get $t=0$. It follows that $F_p^c=(2n-4,2n-3,2n-1)=(2n-4,2n-3,\omega_t)$, and $F_p$ satisfies $(\B_9)$, a contradiction to $F_p\in\A$. Therefore $\Fpq{p_1}{q_1}\in\A$, and $F_r=\Fpq{p_1}{q_1}$ satisfies \eqref{eqn:asterick} by \Cref{proposition:Fq_in_B_p1<q1}.

	\item Let $p_3>q_3$. Then $p_3\in F_q\setminus F_p$. Using \Cref{claim:B5_Fq_v_q2} (for $\al=p_3$), we get $\Fpq{p_3}{q_2}\in\A$. Hence $F_r=\Fpq{p_3}{q_2}$ satisfies \eqref{eqn:asterick} by \Cref{proposition:Fq_in_B_p1<q1}.
\end{itemize}
\end{enumerate}

	\item Suppose $F_q$ satisfies $(\B_6)$. We get $F_q^c=(q_1,q_1+3,2n-1)$, where $q_1$ is odd and $5\le q_1\le 2n-7$. Thus $q_2=q_1+3$ and $q_3=2n-1$.

	By \Cref{proposition:B1_to_B7_p1<q1}\ref{B3_to_B7}, if $p_1<q_1$, then $F_r=\Fpq{p_1}{q_1}$ satisfies \eqref{eqn:asterick}. So, we consider two cases: (a) $p_1=q_1$ and (b) $p_1>q_1$.
\begin{enumerate}
    \item Let $p_1=q_1$. Then $p_2\notin\{q_2,q_3\}$ (as $|F_p^c\cap F_q^c|\le 1$) and $p_2\in F_q\setminus F_p$. Since $q_1=p_1<p_2<p_3\le2n$ and $p_2\ne q_3=2n-1$, we have $5\le q_1<p_2\le 2n-2$. Therefore $F_r=\Fpq{p_2}{q_2}$ satisfies \eqref{eqn:asterick} by \Cref{proposition:B6_B7_alpha_q2} (for $\al=p_2$).

	\item Let $p_1>q_1$. First, assume $p_1=q_2$. Then $p_2\ne q_3=2n-1$ (as $|F_p^c\cap F_q^c|\le 1$). We get $p_2\in F_q\setminus F_p$ and $5\le q_1<p_2\le 2n-2$ (as $p_2<p_3$). By \Cref{proposition:B6_B7_alpha_q2} (for $\al=p_2$), $F_r=\Fpq{p_2}{q_2}$ satisfies \eqref{eqn:asterick}. Now, assume $p_1\ne q_2$. Using \Cref{corollary:range_of_x_and_z} for $F_p$, we have $p_1\le 2n-4<q_3$. Hence $p_1\in F_q\setminus F_p$. Since $p_1>q_1\ge5$,  \Cref{proposition:B6_B7_alpha_q2} (for $\al=p_1$) implies that $F_r=\Fpq{p_1}{q_2}$ satisfies \eqref{eqn:asterick}.
\end{enumerate}

	\item Suppose $F_q$ satisfies $(\B_7)$. Then $F_q^c=(q_1,q_1+3,2n)$, where $q_1$ is odd and $1\le q_1\le 2n-7$. It follows that $q_2=q_1+3\ge 4$ and $q_3=2n$.

	If $p_1<q_1$, then $F_r=\Fpq{p_1}{q_1}$ satisfies \eqref{eqn:asterick} by \Cref{proposition:B1_to_B7_p1<q1}\ref{B3_to_B7}. Now, we consider two cases: (a) $p_1=q_1$ and (b) $p_1>q_1$.
\begin{enumerate}
    \item Let $p_1=q_1$. This gives $\{p_2,p_3\}\cap\{q_2,q_3\}=\emptyset$ (as $|F_p^c\cap F_q^c|\le 1$), and thus $p_2,p_3\in F_q\setminus F_p$. Note that $q_1=p_1<p_2<p_3\le 2n-1$ (as $p_3\ne q_3=2n$). If $p_2\ne 2$, then $F_r=\Fpq{p_2}{q_2}$ satisfies \eqref{eqn:asterick} by \Cref{proposition:B6_B7_alpha_q2} (for $\al=p_2$). Now, let $p_2=2$. Then $p_1=q_1=1$ (as $p_1<p_2$). By \Cref{corollary:range_of_x_and_z} for $F_p$, $p_3\ge p_1+4=5$. Since $\mathcal{L}_n^t[\{1,2,2n-1\}]$ is connected, $p_3\ne 2n-1$. Hence $q_1<5\le p_3\le 2n-2$. By \Cref{proposition:B6_B7_alpha_q2} (for $\al=p_3$),  $F_r=\Fpq{p_3}{q_2}$ satisfies \eqref{eqn:asterick}.
	
			\item Let $p_1>q_1$. This implies $F_p\in\A$. First, assume $p_1=2n-5$. Then $p_1\ne q_2$ (as $q_2=q_1+3$ is even) and $p_1<q_3$. We get $p_1\in F_q\setminus F_p$. Since $n\ge 5$, $p_1\ne2$. By \Cref{proposition:B6_B7_alpha_q2} (for $\al=p_1$), $F_r=\Fpq{p_1}{q_2}$ satisfies \eqref{eqn:asterick}.

	Now, assume $p_1\ne 2n-5$. Since $F_p\in\A$, \Cref{corollary:x_even_y_le_2n-2} implies $p_2\le 2n-2<q_3$. Moreover, $q_1<p_1<p_2$ implies $p_2\ge 3$. If $p_2\ne q_2$, then $p_2\in F_q\setminus F_p$, and $F_r=\Fpq{p_2}{q_2}$ satisfies \eqref{eqn:asterick} by \Cref{proposition:B6_B7_alpha_q2} (for $\al=p_2$).

	So, let $p_2=q_2$. Then $p_3\ne q_3$ (as $|F_p^c\cap F_q^c|\le 1$), which gives $p_3\in F_q\setminus F_p$ and $p_3\le 2n-1$. Since $q_1<p_1<p_2=q_2=q_1+3$, we have $p_1\in\{q_1+1,q_1+2\}$. Suppose $p_3=2n-1$. If $p_1=q_1+1$, then $F_p^c=(p_1,p_1+2,2n-1)$ with $p_1$ even. If $p_1=q_1+2$, then $F_p^c=(p_1,p_1+1,2n-1)$ with $p_1$ odd. Note that $p_1\le q_1+2\le 2n-5$. By \Cref{proposition:if_this_then_F_in_BC}\ref{y=x+2} and \ref{y=x+1}, respectively, $F_p\in\BC$, a contradiction to $F_p\in\A$. Therefore $p_3\le 2n-2$. Since $q_1<p_1<p_3$ and $p_3>p_2=q_2\ge 4$, $F_r=\Fpq{p_3}{q_2}$ satisfies \eqref{eqn:asterick} by \Cref{proposition:B6_B7_alpha_q2} (for $\al=p_3$).
\end{enumerate}

	\item Suppose $F_q$ satisfies $(\B_8)$. This gives $F_q^c=(q_1,2n-1,2n)$, where $3\le q_1\le 2n-4$ and $q_1\ne 2n-5$. Thus $q_2=2n-1$ and $q_3=2n$.

\begin{claim}\label{claim:B8_Fq_v_q2}
	Let $\al\in F_q\setminus F_p$ with $\al\le 2n-2$ and $\al\ne 2$. Suppose $\{q_1,\al\}\ne\{2n-4,2n-2\}$ if $t=0$. Then $F_r=\Fpq{\al}{q_2}$ satisfies \eqref{eqn:asterick}.
\end{claim}

\begin{proof}[Proof of \Cref{claim:B8_Fq_v_q2}]
	Note that $(\Fpq{\al}{q_2})^c=\{q_1,\al,2n\}$, where $q_1,\al\notin\{2,2n-1\}$ and $\{q_1,\al\}\ne\{2n-3,2n-2\}$ (as $3\le q_1\le 2n-4$). If $t=0$, then $\{q_1,\al\}\ne\{2n-4-t,2n-2-t\}=\{2n-4,2n-2\}$ (by hypothesis); if $t=1$, then $\{q_1,\al\}\ne\{2n-4-t,2n-2-t\}=\{2n-5,2n-3\}$ (as $q_1\le 2n-4$ and $q_1\ne2n-5$).  Therefore $\Fpq{\al}{q_2}\in\mdg$ by \Cref{proposition:disconnected_2n-1_2n}\ref{disc_2n}. Since $2n\in(\Fpq{\al}{q_2})^c$, \Cref{remark:if_F_in_B_C}\ref{If_F_in_C} implies $\Fpq{\al}{q_2}\notin\C$. Moreover, $\al\le 2n-2<2n-1=q_2$. Hence the result follows from \Cref{proposition:Fq_in_B_p1<q1}.
\end{proof}

	We consider three cases: (a) $p_1<q_1$, (b) $p_1=q_1$ and (c) $p_1>q_1$.
\begin{enumerate}
	\item Let $p_1<q_1$. Then $p_1\in F_q\setminus F_p$ and $p_1< q_1\le 2n-4$. Note that $\{q_1,p_1\}\ne\{2n-4,2n-2\}$. If $p_1\ne 2$, then $F_r=\Fpq{p_1}{q_2}$ satisfies \eqref{eqn:asterick} by \Cref{claim:B8_Fq_v_q2} (for $\al=p_1$). Now, let $p_1=2$. We have $(\Fpq{p_1}{q_2})^c=(2,q_1,2n)$. By \Cref{remark:adjacency_of_vertices}, $N(2)=\{1,4,2n\}$ and $N(2n)=\{2,2n-2-t,2n-1\}$.
\begin{itemize}
	\item Suppose $q_1\ne 4$. Then $3\le q_1\le 2n-4$ implies $q_1\nsim 2$ and  $q_1\nsim 2n$. Clearly, $\Fpq{p_1}{q_2}\in\mdg$. Moreover, $\Fpq{p_1}{q_2}\notin\C$ by \Cref{remark:if_F_in_B_C}\ref{If_F_in_C} (as $2n\in(\Fpq{p_1}{q_2})^c$). Since $p_1<q_2$, $F_r=\Fpq{p_1}{q_2}$ satisfies \eqref{eqn:asterick} by \Cref{proposition:Fq_in_B_p1<q1}.

	\item Suppose $q_1=4$. Since $n\ge 5$, $q_1=4\notin\{2n-4,2n-2\}$. Suppose $p_2=2n-1$. Then $p_3=2n$ and $\mathcal{L}_n^t[F_p^c]=\mathcal{L}_n^t[\{2,2n-1,2n\}]$ is connected (as $p_1=2$), a contradiction. Hence $p_2\ne 2n-1$. This gives $3\le p_2\le 2n-2$. If $p_2\ne 4$, then $p_2\in F_q\setminus F_p$, and $F_r=\Fpq{p_2}{q_2}$ satisfies \eqref{eqn:asterick} by \Cref{claim:B8_Fq_v_q2} (for $\al=p_2$). If $p_2=4=q_1$, then $p_3\notin\{q_2,q_3\}$ (as $|F_p^c\cap F_q^c|\le 1$). We get $p_3\in F_q\setminus F_p$ and $5\le p_3\le 2n-2$. By \Cref{claim:B8_Fq_v_q2} (for $\al=p_3$), $F_r=\Fpq{p_3}{q_2}$ satisfies \eqref{eqn:asterick}.
\end{itemize}

	\item Let $p_1=q_1$. Then $\{p_2,p_3\}\cap\{q_2,q_3\}=\emptyset$ (as $|F_p^c\cap F_q^c|\le 1$). This means that $p_2\in F_q\setminus F_p$ and $p_2<p_3\le 2n-2$. We have $3\le q_1=p_1< p_2\le 2n-3$. It follows that $\{q_1,p_2\}\ne\{2n-4,2n-2\}$. By \Cref{claim:B8_Fq_v_q2} (for $\al=p_2$), $F_r=\Fpq{p_2}{q_2}$ satisfies \eqref{eqn:asterick}.

	\item Let $p_1>q_1$. Since $p_1\le 2n-4$ by \Cref{corollary:range_of_x_and_z} for $F_p$, we have  $p_1\in F_q\setminus F_p$ and $3\le q_1<p_1\le 2n-4$. This gives $\{q_1,p_1\}\ne\{2n-4,2n-2\}$. By \Cref{claim:B8_Fq_v_q2} (for $\al=p_1$), $F_r=\Fpq{p_1}{q_2}$ satisfies \eqref{eqn:asterick}.\end{enumerate}
	
	\item Suppose $F_q$ satisfies $(\B_9)$. Then $F_q^c=(q_1,q_2,q_3)=(2n-4,2n-3,\omega_t)$. By \Cref{remark:adjacency_of_vertices}, $N(2n-4)=\{2n-6,2n-5,2n-2\}$ and $N(2n-3)=\{2n-5,2n-2,\omega_t\}$. This gives $q_1\nsim q_2$. Using \Cref{corollary:range_of_x_and_z} for $F_p$, we have $p_1\le 2n-4=q_1$.

	We consider two cases: (a) $p_1<q_1$ and (b) $p_1=q_1$.
\begin{enumerate}
	\item Let $p_1<q_1$. We have $p_1\in F_q\setminus F_p$ and $(\Fpq{p_1}{q_3})^c=(p_1,q_1,q_2)$. Since $2n-1\notin(\Fpq{p_1}{q_3})^c$, \Cref{remark:if_F_in_B_C}\ref{If_F_in_C} implies $\Fpq{p_1}{q_3}\notin\C$. If $\Fpq{p_1}{q_3}\in\mdg$, then $F_r=\Fpq{p_1}{q_3}$ satisfies \eqref{eqn:asterick} by \Cref{proposition:Fq_in_B_p1<q1} (as $p_1<q_3$).

	Now, let $\Fpq{p_1}{q_3}\notin\mdg$. Then $\mathcal{L}_n^t[\{p_1,q_1,q_2\}]$ is connected. Using $q_1\nsim q_2$, we get $p_1\sim q_1$ and $p_1\sim q_2$. Since $N(q_1)\cap N(q_2)=\{2n-5,2n-2\}$ and $p_1<q_1=2n-4$, it follows that $p_1=2n-5$. Note that $(\Fpq{p_1}{q_2})^c=(2n-5,2n-4,\omega_t)$. By \Cref{remark:adjacency_of_vertices}, $\omega_t\nsim 2n-5$ and $\omega_t\nsim 2n-4$. Hence $\Fpq{p_1}{q_2}\in\mdg$. Moreover, $2n-5\ge 5$ gives $\Fpq{p_1}{q_2}\notin\C$ by \Cref{remark:if_F_in_B_C}\ref{If_F_in_C}. Thus $F_r=\Fpq{p_1}{q_2}$ satisfies \eqref{eqn:asterick} by \Cref{proposition:Fq_in_B_p1<q1} (as $p_1<q_2$).

	\item Let $p_1=q_1$. It follows that $\{p_2,p_3\}\cap\{q_2,q_3\}=\emptyset$ (as $|F_p^c\cap F_q^c|\le 1$). Since $2n-4=q_1=p_1<p_2<p_3\le 2n$, we get $p_2=2n-2$ and $p_3=\omega_t'$. This gives $F_p^c=(2n-4,2n-2,\omega_t')$. Note that $2n-4\sim2n-2$ and  $2n-2\sim\omega_t'$. Thus $\mathcal{L}_n^t[F_p^c]$ is connected, a contradiction to $F_p\in\mdg$. This case is not possible.
\end{enumerate}
	\end{enumerate}
	This completes the proof for $F_q\in\B$.
\end{proof}

{\bf Case 3:} $F_q\in\C$.  

\begin{lemma}\label{lemma:Fq_in_C}
	Suppose $F_q\in\C$. Then there exists a facet $F_r\in\mdg$ that satisfies \eqref{eqn:asterick} for the pair $F_p\so F_q$.
\end{lemma}

\begin{proof}
	By \Cref{proposition:Fr_is_Fp}, if $|F_p^c\cap F_q^c|=2$, then $F_r=F_p$ satisfies \eqref{eqn:asterick}. So, we assume $|F_p^c\cap F_q^c|\le 1$. Since $F_q\in\C$, we have $F_q\in\{\P_1,\P_2,\P_3,\P_4,\P_5\}$.
\begin{enumerate}
	\item Let $F_q=\P_1$. Then $F_q^c=(2,4,2n-1)$.

\begin{claim}\label{claim:Psi1_Fq_v_q2}
	Let $\al\in F_q\setminus F_p$ with $3\le\al\le 2n-2$. Then $F_r=\Fpq{\al}{4}$ satisfies \eqref{eqn:asterick}.
\end{claim}

\begin{proof}[Proof of \Cref{claim:Psi1_Fq_v_q2}]
	Note that $(\Fpq{\al}{4})^c=(2,\al,2n-1)$ with $\al\ne 4$ (as $4\in F_q^c$). By \Cref{remark:adjacency_of_vertices}, $N(2)=\{1,4,2n\}$. This gives $2\nsim\al$ and $2\nsim 2n-1$. Thus $\Fpq{\al}{4}\in\mdg$. Since $\al\ne 4$, \Cref{remark:if_F_in_B_C}\ref{If_F_in_C} implies $\Fpq{\al}{4}\notin\C$. By \Cref{definition:shelling_order}\ref{def_so_2}, $\Fpq{\al}{4}\so F_q$. Hence $F_r=\Fpq{\al}{4}$ satisfies \eqref{eqn:asterick} by \Cref{remark:asterisk}.
\end{proof}

	Depending on the values of $p_3$, we consider three cases.
\begin{enumerate}
	\item Let $p_3\le 2n-2$. By \Cref{corollary:range_of_x_and_z} for $F_p$, $p_3\ge 5$. Hence $p_3\in F_q\setminus F_p$. Using \Cref{claim:Psi1_Fq_v_q2} (for $\al=p_3$), we get that $F_r=\Fpq{p_3}{4}$ satisfies \eqref{eqn:asterick}.

	\item Let $p_3=2n-1$. Then $p_3\in F_q^c$. Since $|F_p^c\cap F_q^c|\le 1$, we have $p_2\in F_q\setminus F_p$ and $p_2\notin\{2,4\}$. This  implies $3\le p_2\le 2n-2$ (as $p_2<p_3$). By \Cref{claim:Psi1_Fq_v_q2} (for $\al=p_2$), $F_r=\Fpq{p_2}{4}$ satisfies \eqref{eqn:asterick}.

	\item Let $p_3=2n$. Clearly, $p_3\in F_q\setminus F_p$ and $(\Fpq{p_3}{2})^c=(4,2n-1,2n)$. Since $N(4)=\{2,3,6\}$, $4\nsim 2n-1$ and $4\nsim 2n$. Thus $\Fpq{p_3}{2}\in\mdg$. By \Cref{remark:if_F_in_B_C}\ref{If_F_in_C}, $2n\in(\Fpq{p_3}{2})^c$ implies $\Fpq{p_3}{2}\notin\C$. Therefore $\Fpq{p_3}{2}\so F_q$ by \Cref{definition:shelling_order}\ref{def_so_2}. Hence $F_r=\Fpq{p_3}{2}$ satisfies \eqref{eqn:asterick} by \Cref{remark:asterisk}.
\end{enumerate}

	\item Let $F_q\in\{\P_2,\P_3\}$. This gives $F_q^c=(q_1,6,2n-1)$, where $q_1\in\{3,4\}$.

\begin{claim}\label{claim:Psi2_Psi3_Fq_v_q2}
	Let $\al\in F_q\setminus F_p$ with $\al\ge 5$. Then $F_r=\Fpq{\al}{6}$ satisfies \eqref{eqn:asterick}.
\end{claim}

\begin{proof}[Proof of \Cref{claim:Psi2_Psi3_Fq_v_q2}]	
	We have $(\Fpq{\al}{6})^c=\{q_1,\al,2n-1\}$ with $\al\ne 6$ (as $6\in F_q^c$). By \Cref{remark:adjacency_of_vertices}, $N(3)=\{1,4,5\}$ and $N(4)=\{2,3,6\}$. Since $n\ge5$, $q_1\nsim 2n-1$. Suppose $\al\sim q_1$ and $\al\sim 2n-1$. Using $\al\ge 5$ and $\al\ne 6$, we get $q_1=3$ and $\al=5$. Since $N(2n-1)=\{1,2n-3+t,2n\}$ and $2n-3+t\ge 7$, it follows that  $\al\nsim 2n-1$, a contradiction. Thus $\al\nsim q_1$ or $\al\nsim 2n-1$, and hence $\Fpq{\al}{6}\in\mdg$. Note that $q_1<\al,2n-1$.  By \Cref{remark:if_F_in_B_C}\ref{If_F_in_C}, $\al\notin\{4,6\}$ and $2n-1\ge 9$ imply $\Fpq{\al}{6}\notin\C$. Therefore \Cref{definition:shelling_order}\ref{def_so_2} yields $\Fpq{\al}{6}\so F_q$. Hence   $F_r=\Fpq{\al}{6}$ satisfies \eqref{eqn:asterick} by \Cref{remark:asterisk}.
\end{proof}

We consider two cases.
\begin{enumerate}
	\item Let $p_1<q_1$. Then $p_1\in F_q\setminus F_p$ and $p_1\le 3$. Observe that $(\Fpq{p_1}{q_1})^c=(p_1,6,2n-1)$. Since $N(6)=\{4,5,8\}$, we have $6\nsim p_1$ and $6\nsim 2n-1$. Thus $\Fpq{p_1}{q_1}\in\mdg$. If $p_1\le 2$, then $\Fpq{p_1}{q_1}\notin\C$ by \Cref{remark:if_F_in_B_C}\ref{If_F_in_C} (as $6\ne 4$), and hence $\Fpq{p_1}{q_1}\so F_q$ by \Cref{definition:shelling_order}\ref{def_so_2}. If $p_1=3$, then $q_1=4$. This means that $F_q=\P_3$ and $\Fpq{p_1}{q_1}=\P_2$. By \Cref{definition:shelling_order}\ref{def_so_3}, $\Fpq{p_1}{q_1}\so F_q$. Therefore, in either case, $F_r=\Fpq{p_1}{q_1}$ satisfies \eqref{eqn:asterick} by \Cref{remark:asterisk}.

	\item Let $p_1\ge q_1$. We get $p_1\ge 3$. By \Cref{corollary:range_of_x_and_z} for $F_p$, if $p_1=3$, then $p_3\ge p_1+4=7$ (as $p_1$ is odd); if $p_1\ge 4$, then $p_3\ge p_1+3\ge 7$. Thus $p_3\ge 7$. Now, if $p_3\ne 2n-1$, then $p_3\in F_q\setminus F_p$, and $F_r=\Fpq{p_3}{6}$ satisfies \eqref{eqn:asterick} by \Cref{claim:Psi2_Psi3_Fq_v_q2} (for $\al=p_3$).

	So, let $p_3=2n-1$. Then $p_1,p_2\in F_q\setminus F_p$ (as $|F_p^c\cap F_q^c|\le 1$). It follows that $p_1>q_1$, and hence $p_2\ge 5$ (as $p_2>p_1$). Therefore $F_r=\Fpq{p_2}{6}$ satisfies \eqref{eqn:asterick} by \Cref{claim:Psi2_Psi3_Fq_v_q2} (for $\al=p_2$).
\end{enumerate}

	\item Let $F_q\in\{\P_4,\P_5\}$. Then $F_q^c=(q_1,4,2n-1)$, where $q_1\in\{1,3\}$.

\begin{claim}\label{claim:Psi3_Psi4_Fq_v_q2}
	Suppose $\al\in F_q\setminus F_p$ with $\al\ge 5$. Then $F_r=\Fpq{\al}{q_1}$ satisfies \eqref{eqn:asterick}.
\end{claim}

\begin{proof}[Proof of \Cref{claim:Psi3_Psi4_Fq_v_q2}]
	We have $(\Fpq{\al}{q_1})^c=\{4,\al,2n-1\}$. By \Cref{remark:adjacency_of_vertices}, $N(4)=\{2,3,6\}$ and $N(2n-1)=\{1,2n-3+t,2n\}$. Since $n\ge 5$, it follows that  $4\nsim 2n-1$ and $N(4)\cap N(2n-1)=\emptyset$. Therefore $\al\nsim 4$ or $\al\nsim 2n-1$. This means that $\Fpq{\al}{q_1}\in\mdg$.

	If $\Fpq{\al}{q_1}\in\AB$, then $\Fpq{\al}{q_1}\so F_q$ by \Cref{definition:shelling_order}\ref{def_so_2}. Now, let $\Fpq{\al}{q_1}\in\C$. Since $\al\ge 5$, \Cref{remark:if_F_in_B_C}\ref{If_F_in_C} implies $\al=6$. We get $(\Fpq{\al}{q_1})^c=(4,6,2n-1)$, and hence $\Fpq{\al}{q_1}=\P_3$. By \Cref{definition:shelling_order}\ref{def_so_3}, $\Fpq{\al}{q_1}\so F_q$. In either case, $F_r=\Fpq{\al}{q_1}$ satisfies \eqref{eqn:asterick} by \Cref{remark:asterisk}.
\end{proof}

	First, assume $p_3\ne 2n-1$. By \Cref{corollary:range_of_x_and_z} for $F_p$, $p_3\ge 5$. Clearly, $p_3\in F_q\setminus F_p$. Hence $F_r=\Fpq{p_3}{q_1}$ satisfies \eqref{eqn:asterick} by \Cref{claim:Psi3_Psi4_Fq_v_q2} (for $\al=p_3$).

		Now, assume $p_3=2n-1$. Since $|F_p^c\cap F_q^c|\le 1$, we have $p_1,p_2\in F_q\setminus F_p$. If $p_2\ge 5$, then $F_r=\Fpq{p_2}{q_1}$ satisfies \eqref{eqn:asterick} by \Cref{claim:Psi3_Psi4_Fq_v_q2} (for $\al=p_2$). So, let $p_2\le 4$. Using $p_1<p_2$ and $4\in F_q^c$, we get $p_2\in\{2,3\}$. Suppose $p_2=2$. Then $p_1=1$, which implies that $\mathcal{L}_n^t[F_p^c]=\mathcal{L}_n^t[\{1,2,2n-1\}]$ is connected, a contradiction to $F_p\in\mdg$. Hence $p_2=3$. This gives $q_1=1$ and $p_1=2$ (as $p_1,p_2\in F_q$).  It follows that $F_q=\P_4$ and $(\Fpq{p_1}{q_1})^c=(2,4,2n-1)$. Note that $\Fpq{p_1}{q_1}=\P_1$. By \Cref{definition:shelling_order}\ref{def_so_3}, $\Fpq{p_1}{q_1}\so F_q$. Therefore $F_r=\Fpq{p_1}{q_1}$ satisfies \eqref{eqn:asterick} by \Cref{remark:asterisk}.
\end{enumerate}
	This completes the proof for $F_q\in \C$.
\end{proof}

From \Cref{lemma:subset_A_p1=q1,lemma:subset_A_p1_not=q1,lemma:Fq_in_B,lemma:Fq_in_C}, it follows that $\so$ is a shelling order for the facets of $\Delta_3(\mathcal{L}_n^t)$.

\subsection{Spanning facets}\label{subsection:spanning_ladders}

In this section, we determine the spanning facets of $\Delta_3(\mathcal{L}_n^t)$ with respect to the shelling order $\so$.

To proceed, we first define a subset $\Sp\subseteq\mdg$ as follows: a facet $F\in\Sp$ if and only if $F$ satisfies one of the following conditions:
\begin{enumerate}[label=($\Sp_{\arabic*}$)]
	\item\label{S1} $F^c=(1,y,2n)$, where $6\le y\le 2n-2$ and $y\ne 2n-3+t$.
	\item\label{S2} $F^c=(2,y,2n)$, where $5\le y\le 2n-2$ and $y\notin \{6,2n-2-t\}$.
	\item\label{S3} $F^c=(x,y,2n)$, where $x$ is odd, $3\le x\le 2n-7$ and $x+5\le y\le 2n-2$.
	\item\label{S4} $F^c=(x,y,2n)$, where $x$ is even, $4\le x\le 2n-6$, $x+3\le y\le 2n-2$ and $y\ne x+4$.
	\item\label{S5} $F^c=(x,x+2,2n)$, where $x$ is even and $6\le x\le 2n-6$.
	\item\label{S6} $F^c=(x,x+3,2n)$, where $x$ is odd and $5\le x\le 2n-7$.
	\item\label{S7} $F^c=(x,2n-1,2n)$, where $3\le x\le 2n-4$ and $x\notin\{4,2n-5\}$.
	\item\label{S8} $F^c=(2n-5,2n-4,\omega_t')$.
	\item\label{S9} $F^c=(4,6,2n-1)$.
	\item\label{S10} $F^c=(3,4,2n-1)$.
\end{enumerate}

Recall that $\mcl{T}=\{\tau \subseteq V(\mathcal{L}_n^t)\ |\ |\tau|=2n-3\}$. Using \Cref{remark:adjacency_of_vertices}, \Cref{proposition:disconnected_2n-1_2n}\ref{disc_2n} and \Cref{corollary:x+3<=y<=2n-2}\ref{cor_y_x+3_in_M}, one can verify that if $F\in\mcl{T}$ satisfies one of the conditions from $(\Sp_1)$ to $(\Sp_{10})$, then $F\in\mdg$.

We now prove that a facet $F$ is a spanning facet if and only if $F\in\Sp$. 
By the definition of spanning facets, a facet $F$ is spanning if and only if for each $\al\in F$, there exists $\bt\in F^c$ such that
\begin{equation}\label{eqn:spanning}
	\Falbt{\al}{\bt}\in\mdg \text{ and } \Falbt{\al}{\bt}\so F. \hfill \tag{{$\#$}}
\end{equation}
	Thus, to show that $F$ is spanning, for each $\al\in F$ it suffices to find  $\bt\in F^c$  such that $\Falbt{\al}{\bt}$ satisfies \eqref{eqn:spanning}. Further, $F$ is not spanning if there exists $\al\in F$ such that $\Falbt{\al}{\bt}$ does not satisfy \eqref{eqn:spanning} for any $\bt\in F^c$. 
	
The following proposition gives a sufficient condition for a facet to be spanning.

\begin{proposition}\label{proposition:spanning_x_y_2n}
	Let $F\in M(\Delta_3(\mathcal{L}_n^t))$ with $F^c=(x,y,z)$, where $x+3\le y\le 2n-2$. Suppose $y\ge x+5$ whenever $x$ is odd. Then the following hold.
\begin{enumerate}[label=(\roman*)]
	\item\label{prop_x+3_in_A} $F\in\A$.
	\item\label{prop_x+3_spanning} If $N(x)\cap N(y)=\emptyset$ and $z=2n$, then $F$ is a spanning facet.
\end{enumerate}
\end{proposition}

\begin{proof}
\begin{enumerate}[label=(\roman*)]
	\item First, assume that $x$ is even. Then $F\in\A$ by \Cref{corollary:x+3<=y<=2n-2}\ref{cor_y_x+3_not_A}. Now, assume that $x$ is odd. In this case, $y\ge x+5$ by hypothesis. Since $y\le 2n-2$, \Cref{remark:if_F_in_B_C}\ref{shape_y} implies $F\in\A$.

	\item Suppose $N(x)\cap N(y)=\emptyset$ and $z=2n$. Let $\al\in F$. We show that $\Falbt{\al}{2n}$ satisfies \eqref{eqn:spanning}. Note that $(\Falbt{\al}{2n})^c=\{x,y,\al\}$. Since $N(x)\cap N(y)=\emptyset$, $\al\nsim x$ or $\al\nsim y$. Thus $\Falbt{\al}{2n}\in\mdg$ by \Cref{corollary:x+3<=y<=2n-2}\ref{cor_y_x+3_in_M}.

	We now prove that $\Falbt{\al}{2n}\in\A$. If $\al>y$, then $(\Falbt{\al}{2n})^c=(x,y,\al)$, and $\Falbt{\al}{2n}\in\A$ by \ref{prop_x+3_in_A}. So, let $\al<y$. Suppose $\Falbt{\al}{2n}\notin\A$. Since $\al,x<y\le 2n-2$, \Cref{remark:F_if_then_A}\ref{then_F_in_A} implies $(\Falbt{\al}{2n})^c=(v,v+3,v+4)$ for some $v\in V(\mathcal{L}_n^t)$, where $\{x,\al\}=\{v,v+3\}$ and $y=v+4$. Using $y\ge x+3$, we get $(\Falbt{\al}{2n})^c=(x,\al,y)$ with $x=v$ and $y=x+4$. By \Cref{corollary:x+3<=y<=2n-2}\ref{cor_y_x+3_not_A}, $x$ is odd. This implies $y\ge x+5$, a contradiction to $y=x+4$. Therefore $\Falbt{\al}{2n}\in\A$.

	Since $F\in\A$ (by \ref{prop_x+3_in_A}) and $\al<2n$, \Cref{remark:Fr_Fq_both_in_either_A_or_B} implies $\Falbt{\al}{2n}\so F$. Hence $\Falbt{\al}{2n}$ satisfies \eqref{eqn:spanning}, and thus $F$ is a spanning facet.
    \qedhere
\end{enumerate}
\end{proof}

We first prove that every facet in $\Sp$ is a spanning facet.

\begin{lemma}\label{lemma:S_is_spanning}
	Suppose $F\in\Sp$. Then $F$ is a spanning facet.
\end{lemma}

\begin{proof}
	Since $F\in\Sp$, $F$ satisfies one of the conditions from $(\Sp_1)$ to $(\Sp_{10})$.
\begin{enumerate}
	\item Suppose $F$ satisfies $(\Sp_1)$. Then $F^c=(1,y,2n)$, where $6\le y\le 2n-2$ and $y\ne 2n-3+t$. By \Cref{remark:adjacency_of_vertices}, $N(1)=\{2,3,2n-1\}$, $N(2)=\{1,4,2n\}$, $N(3)=\{1,4,5\}$ and $N(2n-1)=\{1,2n-3+t,2n\}$. Note that $y\notin N(2)\cup N(3)\cup N(2n-1)$. This means that $N(1)\cap N(y)=\emptyset$. By \Cref{proposition:spanning_x_y_2n}\ref{prop_x+3_spanning}, $F$ is a spanning facet.

	\item Suppose $F$ satisfies $(\Sp_2)$. Then $F^c=(2,y,2n)$, where $5\le y\le 2n-2$ and $y\notin \{6,2n-2-t\}$. We have $N(2)=\{1,4,2n\}$, $N(1)=\{2,3,2n-1\}$, $N(4)=\{2,3,6\}$ and $N(2n)=\{2,2n-2-t,2n-1\}$. Here, $y\notin N(1)\cup N(4)\cup N(2n)$. It follows that $N(2)\cap N(y)=\emptyset$. Hence $F$ is a spanning facet by \Cref{proposition:spanning_x_y_2n}\ref{prop_x+3_spanning}.

	\item Suppose $F$ satisfies $(\Sp_3)$. Then $F^c=(x,y,2n)$, where $x$ is odd, $3\le x\le 2n-7$ and $x+5\le y\le 2n-2$. By \Cref{remark:adjacency_of_vertices}, $N(x)=\{x-2,x+1,x+2\}$. Let $u\in N(x)$. Then $y\ge u+3$. Since $y\le 2n-2$, \Cref{corollary:x_sim_z_and_x_is_1_or_2} implies $u\nsim y$. Thus $N(x)\cap N(y)=\emptyset$. By \Cref{proposition:spanning_x_y_2n}\ref{prop_x+3_spanning}, $F$ is a spanning facet.

	\item Suppose $F$ satisfies $(\Sp_4)$. Then $F^c=(x,y,2n)$, where $x$ is even, $4\le x\le 2n-6$, $x+3\le y\le 2n-2$ and $y\ne x+4$. By \Cref{remark:adjacency_of_vertices}, $N(x)=\{x-2,x-1,x+2\}$ and $N(x+2)=\{x,x+1,x+4\}$. For each $u\in\{x-2,x-1\}$, we have $y\ge u+4$, and hence $u\nsim y$ by \Cref{corollary:x_sim_z_and_x_is_1_or_2} (as $y\le 2n-2$). Since $y\ge x+3$ and $y\ne x+4$, we get $y\nsim x+2$. Thus $N(x)\cap N(y)=\emptyset$. Therefore  \Cref{proposition:spanning_x_y_2n}\ref{prop_x+3_spanning} implies that $F$ is a spanning facet.

\item Suppose $F$ satisfies $(\Sp_5)$ or $(\Sp_6)$. Then $F^c=(x,y,2n)$. If $F$ satisfies $(\Sp_5)$, then $x$ is even, $6\le x\le 2n-6$ and $y=x+2$. If $F$ satisfies $(\Sp_6)$, then $x$ is odd, $5\le x\le 2n-7$ and $y=x+3$. Note that $F$ satisfies $(\B_4)$ or $(\B_7)$, respectively. Thus $F\in\B$. Let $\al\in F$.
\begin{itemize}
	\item First, assume $\al=2n-1$. We have $(\Falbt{\al}{2n})^c=(x,y,2n-1)$. Since $N(2n-1)=\{1,2n-3+t,2n\}$ and $5\le x<y\le 2n-4$, it follows that $2n-1\nsim x$ and $2n-1\nsim y$. Therefore $\Falbt{\al}{2n}\in\mdg$. Observe that $\Falbt{\al}{2n}$ satisfies $(\B_3)$ or $(\B_6)$, and hence $\Falbt{\al}{2n}\in\B$. Since $\al<2n$, \Cref{remark:Fr_Fq_both_in_either_A_or_B} implies $\Falbt{\al}{2n}\so F$. This means that $\Falbt{\al}{2n}$ satisfies \eqref{eqn:spanning}.

	\item Now, assume $\al\ne 2n-1$. Then $\al\le 2n-2$ and $(\Falbt{\al}{y})^c=\{x,\al,2n\}$. By \Cref{remark:adjacency_of_vertices}, $N(x)\subseteq\{x-2,x-1,x+1,x+2\}$ and $N(2n)=\{2,2n-2-t,2n-1\}$. Using $3\le x-2<x<x+2\le 2n-4$, we get $x\nsim 2n$. Moreover, $N(x)\cap N(2n)=\emptyset$. This implies $\al\nsim x$ or $\al\nsim 2n$. Thus $\Falbt{\al}{y}\in\mdg$. Clearly, $\Falbt{\al}{y}\notin\C$ by \Cref{remark:if_F_in_B_C}\ref{If_F_in_C} (as $2n\in(\Falbt{\al}{y})^c$). If $\Falbt{\al}{y}\in\A$, then $\Falbt{\al}{y}\so F$ by \Cref{definition:shelling_order}\ref{def_so_2}. So, let $\Falbt{\al}{y}\in\B$. Suppose $\al>y$. Then $(\Falbt{\al}{y})^c=(x,\al,2n)$ with $y+1\le \al\le 2n-2$. Since $y\ge x+2$, \Cref{remark:if_F_in_B_C}\ref{shape_y} gives $\al=x+3$. It follows that $y=x+2$, and hence $x$ is even. By \Cref{corollary:x+3<=y<=2n-2}\ref{cor_y_x+3_not_A}, $\Falbt{\al}{y}\in\A$, a contradiction. Therefore $\al<y$. By \Cref{remark:Fr_Fq_both_in_either_A_or_B}, $\Falbt{\al}{y}\so F$. This means that $\Falbt{\al}{y}$ satisfies \eqref{eqn:spanning}.
\end{itemize}
Hence $F$ is a spanning facet.

	\item Suppose $F$ satisfies $(\Sp_7)$. Then $F^c=(x,2n-1,2n)$, where $3\le x\le 2n-4$ and $x\notin\{4,2n-5\}$. In this case, $F$ satisfies $(\B_8)$, and hence $F\in\B$. Let $\al\in F$.
\begin{itemize}
	\item First, assume $t=0$ and $\al=2n-2$. We have $(\Falbt{\al}{2n})^c=(x,2n-2,2n-1)$. Further, $N(2n-1)=\{1,2n-3,2n\}$ and $3\le x\le 2n-4$ imply $2n-1\nsim x$ and $2n-1\nsim 2n-2$. Thus $\Falbt{\al}{2n}\in\mdg$. Since $2n-2\ge 8$, $\Falbt{\al}{2n}\notin\C$ by \Cref{remark:if_F_in_B_C}\ref{If_F_in_C}. This means that $\Falbt{\al}{2n}\in\AB$. Using $\al<2n$, we get $\Falbt{\al}{2n}\so F$ by \Cref{definition:shelling_order}\ref{def_so_2} and \Cref{remark:Fr_Fq_both_in_either_A_or_B}. Therefore $\Falbt{\al}{2n}$ satisfies \eqref{eqn:spanning}.

	\item Now, assume $t=1$ or $\al\ne 2n-2$. Note that $\al\le 2n-2$ and $(\Falbt{\al}{2n-1})^c=\{x,\al,2n\}$. Since $N(2n)=\{2,2n-2-t,2n-1\}$, $x\nsim 2n$. Suppose $\al\sim 2n$. Then $\al\in \{2,2n-2-t\}$. If $t=0$, then $\al\ne 2n-2$, which implies $\al=2$; if  $t=1$, then $\al\in\{2,2n-3\}$. We have $N(2)=\{1,4,2n\}$ and $N(2n-3)=\{2n-5,2n-2,2n-1+t\}$. Using $3\le x\le 2n-4$ and $x\notin\{4,2n-5\}$, we get $\al\nsim x$. Hence $\Falbt{\al}{2n-1}\in\mdg$. Moreover, $2n\in(\Falbt{\al}{2n-1})^c$ implies $\Falbt{\al}{2n-1}\notin\C$  by \Cref{remark:if_F_in_B_C}\ref{If_F_in_C}. Since $\al<2n-1$, \Cref{definition:shelling_order}\ref{def_so_2} and \Cref{remark:Fr_Fq_both_in_either_A_or_B} yield $\Falbt{\al}{2n-1}\so F$. It follows that $\Falbt{\al}{2n-1}$ satisfies \eqref{eqn:spanning}.
\end{itemize}
	Consequently, $F$ is a spanning facet.

	\item Suppose $F$ satisfies $(\Sp_8)$. Then $F^c=(2n-5,2n-4,\omega_t')$. This means that $F$ satisfies $(\B_1)$ or $(\B_2)$, and hence $F\in\B$. Let $\al\in F$. We have $(\Falbt{\al}{2n-4})^c=\{2n-5,\al,\omega_t'\}$. By \Cref{remark:adjacency_of_vertices}, $N(2n-5)=\{2n-7,2n-4,2n-3\}$ and $N(\omega_t')=\{2-t,2n-2,2n-1+t\}$. Since $2n-7\ge 3$, we get $2n-5\nsim\omega_t'$ and $N(2n-5)\cap N(\omega_t')=\emptyset$. This implies $\al\nsim 2n-5$ or $\al\nsim\omega_t'$. Hence $\Falbt{\al}{2n-4}\in\mdg$. Clearly, $\Falbt{\al}{2n-4}\notin\C$ (as $2n-5\ge 5$ is odd).

	If $\Falbt{\al}{2n-4}\in\A$, then $\Falbt{\al}{2n-4}\so F$ by \Cref{definition:shelling_order}\ref{def_so_2}. Now, let $\Falbt{\al}{2n-4}\in\B$. Suppose $\al>2n-4$. Then $\al\in\{2n-3,2n-2,\omega_t\}$ (as $\al\ne\omega_t'$). If $\al=\omega_t$, then $(\Falbt{\al}{2n-4})^c=(2n-5,2n-1,2n)$, and $\Falbt{\al}{2n-4}\in\A$ by \Cref{remark:F_if_then_A}\ref{y_z_2n-1_2n}, a contradiction. So $\al\in\{2n-3,2n-2\}$. This gives $(\Falbt{\al}{2n-4})^c=(2n-5,\al,\omega_t')$. Since $\al\ge(2n-5)+2$, $\Falbt{\al}{2n-4}$ satisfies neither $(\B_1)$ nor $(\B_2)$. Further, $2n-5<\al,\omega_t'$ implies that $\Falbt{\al}{2n-4}$ does not satisfy any of $(\B_3)$, $(\B_4)$, $(\B_6)$, $(\B_7)$, $(\B_8)$ and $(\B_9)$. If $\Falbt{\al}{2n-4}$ satisfies $(\B_5)$, then $2n-5\le 2n-5-2t$ and $\omega_t'=(2n-5)+4=2n-1$. This gives $t=0$ and $t=1$, which is not possible. Thus $\Falbt{\al}{2n-4}\notin\B$, a contradiction. Hence $\al<2n-4$. By \Cref{remark:Fr_Fq_both_in_either_A_or_B},  $\Falbt{\al}{2n-4}\so F$. 
	
	Therefore $\Falbt{\al}{2n-4}$ satisfies \eqref{eqn:spanning} for each $\al\in F$, and hence $F$ is a spanning facet.

	\item Suppose $F$ satisfies $(\Sp_9)$. Then $F^c=(4,6,2n-1)$. Note that $F=\P_3$. Let $\al\in F$. 	
\begin{itemize}
	\item First, assume $t=1$, $n=5$ and $\al=8$. Then $(\Falbt{\al}{6})^c=(4,8,9)$. Since $N(4)=\{2,3,6\}$, $4\nsim 8$ and $4\nsim 9$. Thus $\Falbt{\al}{6}\in\mdg$. Clearly, $\Falbt{\al}{6}\notin\C$ by \Cref{remark:if_F_in_B_C}\ref{If_F_in_C}. Therefore \Cref{definition:shelling_order}\ref{def_so_2} implies $\Falbt{\al}{6}\so F$. Hence $\Falbt{\al}{6}$ satisfies \eqref{eqn:spanning}.

	\item Now, assume $t=0$ or $n\ne 5$ or $\al\ne 8$. We have $(\Falbt{\al}{4})^c=\{6,2n-1,\al\}$. By \Cref{remark:adjacency_of_vertices}, $N(6)=\{4,5,8\}$ and $N(2n-1)=\{1,2n-3+t,2n\}$. Since $n\ge 5$, we get $6\nsim 2n-1$ and $N(6)\cap N(2n-1)\subseteq\{8\}$. Moreover, if $N(6)\cap N(2n-1)=\{8\}$, then $t = 1$ and $n = 5$, which implies $\al \ne 8$ by assumption. This gives $\al\nsim 6$ or $\al\nsim 2n-1$. Thus $\Falbt{\al}{4}\in\mdg$. If $\Falbt{\al}{4}\in\AB$, then $\Falbt{\al}{4}\so F$ by \Cref{definition:shelling_order}\ref{def_so_2}. Suppose $\Falbt{\al}{4}\in\C$. Since $4\notin(\Falbt{\al}{4})^c$, we get $\Falbt{\al}{4}=\P_2$ (as $4\in\P_i^c$ for $i\ne 2$). This implies $\Falbt{\al}{4}\so F$ by \Cref{definition:shelling_order}\ref{def_so_3}. Therefore $\Falbt{\al}{4}$ satisfies \eqref{eqn:spanning}.
\end{itemize}

	Hence $F$ is a spanning facet.

	\item Suppose $F$ satisfies $(\Sp_{10})$. Then $F^c=(3,4,2n-1)$. It follows that $F=\P_5$. Let $\al\in F$. We have $(\Falbt{\al}{3})^c=\{4,2n-1,\al\}$. By \Cref{remark:adjacency_of_vertices}, $N(4)=\{2,3,6\}$ and $N(2n-1)=\{1,2n-3+t,2n\}$. This gives $4\nsim 2n-1$ and $N(4)\cap N(2n-1)=\emptyset$ (as $n\ge 5$). Thus $\al\nsim 4$ or $\al\nsim 2n-1$, and hence $\Falbt{\al}{3}\in\mdg$. By \Cref{definition:shelling_order}, $\P_5$ is the last facet in the order $\so$, which implies $\Falbt{\al}{3}\so F$. Therefore $\Falbt{\al}{3}$ satisfies \eqref{eqn:spanning} for each $\al\in F$. Hence $F$ is a spanning facet.
\end{enumerate}
	This completes the proof.
\end{proof}

    Now, we prove the converse of \Cref{lemma:S_is_spanning}.

\begin{lemma}\label{lemma:spanning_in_S}
	Suppose $F\in\mdg$ is a spanning facet. Then $F\in\Sp$.
\end{lemma}

\begin{proof}
	Note that if there exists $\al\in F$ such that $\Falbt{\al}{\bt}$ does not satisfy \eqref{eqn:spanning} for each $\bt\in F^c$, then $F$ is not a spanning facet. Let $F^c=(x,y,z)$. Since $\mdg=\ABC$, we consider three cases.
\begin{enumerate}[label=(\Roman*)]
	\item $F\in\A$.

\begin{claim}\label{claim:not_spanning_A}
	Let $\al\in F$ be such that each $\bt\in F^c$ satisfies one of the following conditions:
		\begin{enumerate*}[label=(\roman*), itemjoin={;\ }, itemjoin*={;\ or\ }]
		\item\nolinebreak $\Falbt{\al}{\bt}\notin\mdg$\label{A_albt_notin_mdg}
		\item\nolinebreak $\Falbt{\al}{\bt}\in\BC$\label{A_albt_in_BC}
		\item\nolinebreak $\bt<\al$.\label{A_bt<al}
	\end{enumerate*}
	Then $F$ is not a spanning facet.
\end{claim}

\begin{proof}[Proof of \Cref{claim:not_spanning_A}]
	On the contrary, suppose that $F$ is a spanning facet. Then there exists $\bt\in F^c$ such that $\Falbt{\al}{\bt}$ satisfies \eqref{eqn:spanning}. This implies $\Falbt{\al}{\bt}\in\mdg$ and $\Falbt{\al}{\bt}\so F$. It follows that $\bt$ does not satisfy \ref{A_albt_notin_mdg}. Since $F\in\A$, \Cref{definition:shelling_order} yields $\Falbt{\al}{\bt}\in\A$. This means that $\bt$ does not satisfy \ref{A_albt_in_BC}. By \Cref{remark:Fr_Fq_both_in_either_A_or_B}, $\Falbt{\al}{\bt}\so F$ implies $\al<\bt$. Therefore $\bt$ does not satisfy \ref{A_bt<al}. This contradicts our assumption. Hence $F$ is not a spanning facet.
\end{proof}

	We first show that $z=2n$ and $y\le 2n-2$. Suppose $z\ne 2n$. Then $2n\in F$ and $\bt<2n$ for each $\bt\in F^c$. By \Cref{claim:not_spanning_A} (for $\al=2n$), $F$ is not a spanning facet, a contradiction. Hence $z=2n$.

	Now, suppose $y=2n-1$. Since $F\in\A$, \Cref{remark:F_if_then_A}\ref{y_z_2n-1_2n} implies $x=2n-5$. Thus $F^c=(2n-5,2n-1,2n)$ and $2n-4\in F$. We have $(\Falbt{2n-4}{2n-1})^c=(2n-5,2n-4,2n)$ and $(\Falbt{2n-4}{2n})^c=(2n-5,2n-4,2n-1)$. Observe that $\Falbt{2n-4}{2n-1}$, $\Falbt{2n-4}{2n}\in\mdg$. By \Cref{proposition:if_this_then_F_in_BC}\ref{y=x+1}, $\Falbt{2n-4}{2n-1}$, $\Falbt{2n-4}{2n}\in\BC$. Moreover, $2n-5<2n-4$. This means that for each $\bt\in F^c$, $\Falbt{2n-4}{\bt}\in\B\sqcup\C$ or $\bt<2n-4$. Using \Cref{claim:not_spanning_A} (for $\al=2n-4$), we get that $F$ is not a spanning facet, a contradiction. Hence $y\le 2n-2$.
	
\begin{claim}\label{claim:y_ne_x+4}
	Let $1\le x\le 2n-6$. Then $y\ne x+4$.
\end{claim}
    
\begin{proof}[Proof of \Cref{claim:y_ne_x+4}]
    Suppose $y=x+4$. Then $F^c=(x,x+4,2n)$ and $x+2\in F$. We have $(\Falbt{x+2}{2n})^c=(x,x+2,x+4)$. Since $x+2\le 2n-4$, \Cref{remark:adjacency_of_vertices} implies $x\sim x+2$ and $x+2\sim x+4$. This gives $\Falbt{x+2}{2n}\notin\mdg$.

	Observe that $(\Falbt{x+2}{x+4})^c=(x,x+2,2n)$. If $x=2$, then $\Falbt{x+2}{x+4}\notin\mdg$ (as $2\sim 4$ and $2\sim 2n$). Now, let $x\ne 2$. By \Cref{remark:adjacency_of_vertices}, $N(2n)=\{2,2n-2-t,2n-1\}$. Using $x<x+2\le 2n-4$, we get $2n\nsim x$ and $2n\nsim x+2$. Thus $\Falbt{x+2}{x+4}\in\mdg$. By \Cref{proposition:if_this_then_F_in_BC}\ref{y=x+2}, $\Falbt{x+2}{x+4}\in\BC$.

	Clearly, $x<x+2$. Therefore $F$ is not a spanning facet by \Cref{claim:not_spanning_A} (for $\al=x+2$), a contradiction. Hence $y\ne x+4$.
\end{proof}

	By \Cref{corollary:range_of_x_and_z}, $x\le 2n-4$. Depending on the values of $x$, we consider the following cases.
\begin{enumerate}[label=(\arabic*)]
	\item Let $x=1$. Then $F^c=(1,y,2n)$ with $2\le y\le 2n-2$. Since $\mathcal{L}_n^t[\{1, 2,2n\}]$ is connected, we have $y\ne 2$. Moreover, if $y\in\{3,4\}$, then $F\in\BC$ by \Cref{proposition:if_this_then_F_in_BC}\ref{y=x+2} and \ref{y=x+3}, a contradiction to $F\in\A$.  By \Cref{claim:y_ne_x+4}, $y\ne 5$. Thus $y\ge 6$.

	Suppose $y= 2n - 3 + t$. Here, $F^c=(1,2n - 3 + t,2n)$ and $2n-1\in F$. Note that $\mathcal{L}_n^t[(\Falbt{2n-1}{2n})^c]=\mathcal{L}_n^t[\{1,2n - 3 + t,2n-1\}]$ is connected (as $N(2n-1)=\{1,2n-3+t,2n\}$). This implies $\Falbt{2n-1}{2n}\notin\mdg$. We have $1,2n - 3 + t<2n-1$. By \Cref{claim:not_spanning_A} (for $\al=2n-1$), $F$ is not a spanning facet, a contradiction. Therefore $y\ne2n - 3 + t$.

	Hence $6\le y\le 2n-2$ and $y\ne2n - 3 + t$. It follows that $F$ satisfies $(\Sp_1)$.
	
	\item Let $x=2$. Then $F^c=(2,y,2n)$ with $3\le y\le 2n-2$. We have $N(2)=\{1,4,2n\}$ and $N(2n)=\{2,2n-2-t,2n-1\}$. Since  $F\in\mdg$,  $y\notin \{4,2n-2-t\}$. 
	
	Suppose $y=3$. This gives $F^c=(2,3,2n)$ and $1\in F$. Note that $(\Falbt{1}{2})^c=(1,3,2n)$. Clearly,  $\Falbt{1}{2}\in\mdg$. Using \Cref{proposition:if_this_then_F_in_BC}\ref{y=x+2}, we have $\Falbt{1}{2}\in\BC$. Since $\mathcal{L}_n^t[(\Falbt{1}{3})^c]=\mathcal{L}_n^t[\{1,2,2n\}]$ and $\mathcal{L}_n^t[(\Falbt{1}{2n})^c]=\mathcal{L}_n^t[\{1,2,3\}]$ are connected, it follows that $\Falbt{1}{3}$, $\Falbt{1}{2n}\notin\mdg$. By \Cref{claim:not_spanning_A} (for $\al=1$), $F$ is not a spanning facet, a contradiction. Thus $y\ne 3$.

	Moreover, $y\ne6$ by \Cref{claim:y_ne_x+4}. Therefore $5\le y\le 2n-2$ and $y\notin \{6,2n-2-t\}$. This means that $F$ satisfies $(\Sp_2)$.

	\item Let $x$ be odd with $3\le x\le 2n-7$. If $y\in\{x+1,x+2,x+3\}$, then $F\in\BC$ by \Cref{proposition:if_this_then_F_in_BC}, a contradiction. Moreover, $y\ne x+4$ by \Cref{claim:y_ne_x+4}. It follows that $x+5\le y\le 2n-2$. Hence $F$ satisfies $(\Sp_3)$.

	\item Let $x$ be even with $4\le x\le 2n-6$. If $y=x+2$, then $F\in\BC$ by \Cref{proposition:if_this_then_F_in_BC}\ref{y=x+2}, a contradiction. This gives $y\ne x+2$.

	Suppose $y=x+1$. Then $F^c=(x,x+1,2n)$ and $x-1\in F$. We have $(\Falbt{x-1}{x})^c=(x-1,x+1,2n)$ and $(\Falbt{x-1}{x+1})^c=(x-1,x,2n)$ with $3\le x-1<x<x+1\le 2n-5$. Using $N(2n)=\{2,2n-2-t,2n-1\}$, we get $\Falbt{x-1}{x}$, $\Falbt{x-1}{x+1}\in\mdg$. Note that $x-1$ is odd and $3\le x-1\le 2n-7$. By \Cref{proposition:if_this_then_F_in_BC}\ref{y=x+2} and \ref{y=x+1}, respectively, $\Falbt{x-1}{x},\Falbt{x-1}{x+1}\in\BC$. Since $(\Falbt{x-1}{2n})^c=(x-1,x,x+1)$, \Cref{proposition:not_a_facet_x+3_x+4}\ref{z<=x+2} implies $\Falbt{x-1}{2n}\notin\mdg$. Therefore $F$ is not a spanning facet by \Cref{claim:not_spanning_A} (for $\al=x-1$), a contradiction. Thus $y\ne x+1$.

	Hence $x+3\le y\le 2n-2$. By \Cref{claim:y_ne_x+4}, $y\ne x+4$.  This means that $F$ satisfies $(\Sp_4)$.

\item Let $x=2n-5$. Then $F^c=(2n-5,y,2n)$ with $y\in\{2n-4,2n-3,2n-2\}$. If $y=2n-4$, then $F\in\BC$ by \Cref{proposition:if_this_then_F_in_BC}\ref{y=x+1}, a contradiction. 

	Suppose $y=2n-3$. We get $F^c=(2n-5,2n-3,2n)$. Since  $N(2n-3)=\{2n-5,2n-2,\omega_t\}$ and $F\in\mdg$, it follows that $t=0$ (as $\omega_1=2n$). We have $2n-1\in F$. Note that $\mathcal{L}_n^t[(\Falbt{2n-1}{2n})^c]=\mathcal{L}_n^t[\{2n-5,2n-3,2n-1\}]$ is connected, which implies $\Falbt{2n-1}{2n}\notin\mdg$. Moreover, $2n-5,2n-3<2n-1$. Using \Cref{claim:not_spanning_A} (for $\al=2n-1$), we get that $F$ is not a spanning facet, a contradiction.
	
	Suppose $y=2n-2$. This gives $F^c=(2n-5,2n-2,2n)$ and $2n-4\in F$. We have $(\Falbt{2n-4}{2n-2})^c=(2n-5,2n-4,2n)$. Since $2n\nsim 2n-5$ and $2n\nsim 2n-4$, we get $\Falbt{2n-4}{2n-2}\in\mdg$. By \Cref{proposition:if_this_then_F_in_BC}\ref{y=x+1}, $\Falbt{2n-4}{2n-2}\in\BC$. Further, $(\Falbt{2n-4}{2n})^c=(2n-5,2n-4,2n-2)$, and thus $\Falbt{2n-4}{2n}\notin\mdg$ by \Cref{proposition:not_a_facet_x+3_x+4}\ref{z<=x+3} (as $2n-5$ is odd). Clearly, $2n-5<2n-4$. By \Cref{claim:not_spanning_A} (for $\al=2n-4$), $F$ is not a spanning facet, a contradiction.

	Therefore this case is not possible. 

	\item Let $x=2n-4$. Then $F^c=(2n-4,y,2n)$ with $y\in\{2n-3,2n-2\}$.
	Suppose $y=2n-2$. Then $F^c=(2n-4,2n-2,2n)$. By \Cref{proposition:if_this_then_F_in_BC}\ref{y=x+2}, $F\in\BC$, a contradiction to $F\in\A$.
	Now, let $y=2n-3$. In this case, $F^c=(2n-4,2n-3,2n)$. If $t=1$, then $F$ satisfies $(\B_9)$, a contradiction. So, assume that $t=0$. We have $2n-2\in F$. Using $(\Falbt{2n-2}{2n})^c=(2n-4,2n-3,2n-2)$, we get $\Falbt{2n-2}{2n}\notin\mdg$ by \Cref{proposition:not_a_facet_x+3_x+4}\ref{z<=x+2}. Since $2n-4,2n-3<2n-2$, \Cref{claim:not_spanning_A} (for $\al=2n-2$) implies that $F$ is not a spanning facet, again a contradiction.
	Thus, this case is not possible.
	
\end{enumerate}
	Therefore, if $F\in\A$, then $F$ satisfies one of the conditions from $(\Sp_1)$ to $(\Sp_4)$.

	\item $F\in\B$.
	
\begin{claim}\label{claim:not_spanning_B}
	Let $\al\in F$ be such that each $\bt\in F^c$ satisfies one of the following conditions:
		\begin{enumerate*}[label=(\roman*), itemjoin={;\ }, itemjoin*={;\ or\ }]
		\item\nolinebreak $\Falbt{\al}{\bt}\notin\mdg$\label{B_albt_notin_mdg}
		\item\nolinebreak $\Falbt{\al}{\bt}\in\BC$ and $\bt<\al$\label{B_bt<al}
		\item\nolinebreak $\Falbt{\al}{\bt}\in\C$.\label{B_albt_in_C}
	\end{enumerate*}
	Then $F$ is not a spanning facet.
\end{claim}

\begin{proof}[Proof of \Cref{claim:not_spanning_B}]
	Suppose $F$ is a spanning facet. Then there exists $\bt\in F^c$ such that $\Falbt{\al}{\bt}$ satisfies \eqref{eqn:spanning}, {\it i.e.}, $\Falbt{\al}{\bt}\in\mdg$ and $\Falbt{\al}{\bt}\so F$. Thus $\bt$ does not satisfy \ref{B_albt_notin_mdg}. Since $F\in\B$, \Cref{definition:shelling_order} yields $\Falbt{\al}{\bt}\in\AB$. Therefore $\bt$ does not satisfy \ref{B_albt_in_C}. Hence $\bt$ satisfies \ref{B_bt<al}. It follows that $\Falbt{\al}{\bt}\in\BC$ and $\bt<\al$. This gives $\Falbt{\al}{\bt}\in\B$. By \Cref{remark:Fr_Fq_both_in_either_A_or_B}, $\Falbt{\al}{\bt}\so F$ implies $\al<\bt$, a contradiction. This means that $F$ is not a spanning facet.
\end{proof}

\begin{claim}\label{claim:B_x_odd}
	Let $x$ be odd with $x\le 2n-7$. Suppose $y\in\{x+1,x+2\}$ and $z\in\{2n-1,2n\}$. Then $F$ is not a spanning facet.
\end{claim}
\begin{proof}[Proof of \Cref{claim:B_x_odd}]
	By \Cref{remark:adjacency_of_vertices}, $x\sim y$. Since $F\in\mdg$, it follows that $z\nsim x$ and $z\nsim y$. Note that $4\le x+3\le 2n-4$, and hence  $x+3\in F$ (as $y < x + 3 < z$). Using $N(2n-1)=\{1,2n-3+t,2n\}$ and $N(2n)=\{2,2n-2-t,2n-1\}$, we get $z\nsim x+3$.

	We have $(\Falbt{x+3}{x})^c=(y,x+3,z)$. Clearly, $\Falbt{x+3}{x}\in\mdg$. First, let $y=x+1$. Then $(\Falbt{x+3}{x})^c=(y,y+2,z)$ with $2\le y\le 2n-6$. This implies $\Falbt{x+3}{x}\in\BC$ by \Cref{proposition:if_this_then_F_in_BC}\ref{y=x+2}. Now, let $y=x+2$. Then $(\Falbt{x+3}{x})^c=(y,y+1,z)$, where $y$ is odd and $3\le y\le 2n-5$. By \Cref{proposition:if_this_then_F_in_BC}\ref{y=x+1}, $\Falbt{x+3}{x}\in\BC$.
	
	Further, $(\Falbt{x+3}{y})^c=(x,x+3,z)$. Thus $\Falbt{x+3}{y}\in\mdg$. By \Cref{proposition:if_this_then_F_in_BC}\ref{y=x+3}, $\Falbt{x+3}{y}\in\BC$.

	Therefore $\Falbt{x+3}{x},\Falbt{x+3}{y}\in\BC$ with $x,y<x+3$. Since $(\Falbt{x+3}{z})^c=(x,y,x+3)$, \Cref{proposition:not_a_facet_x+3_x+4}\ref{z<=x+3} implies $\Falbt{x+3}{z}\notin\mdg$.	Hence $F$ is not a spanning facet by \Cref{claim:not_spanning_B} (for $\al=x+3$).
\end{proof}

\begin{claim}\label{claim:B_z_2n-1_2n}
	Suppose $3\le x<y\le 2n-4$ and $x,y\ne 2n-5$.
\begin{enumerate}[label=(\roman*)]
	\item\label{claim_z_2n-1} If $z=2n-1$ and $\Falbt{2n}{2n-1}\in\BC$, then $F$ is not a spanning facet.
	\item\label{claim_z_2n} If $z=2n$ and $\Falbt{2n-1}{2n}\in\C$, then $F$ is not a spanning facet.
\end{enumerate}
\end{claim}

\begin{proof}[Proof of \Cref{claim:B_z_2n-1_2n}]
	Let $z'\in\{2n-1,2n\}$ with $z'\ne z$. Since $y\le 2n-4$, $z'\in F$. We have $(\Falbt{z'}{x})^c=(y,2n-1,2n)$ and $(\Falbt{z'}{y})^c=(x,2n-1,2n)$. By \Cref{remark:adjacency_of_vertices}, $N(2n-1)=\{1,2n-3+t,2n\}$ and $N(2n)=\{2,2n-2-t,2n-1\}$. Using $3\le x<y\le 2n-4$, we get $\Falbt{z'}{x},\Falbt{z'}{y}\in\mdg$. Moreover, $x,y\ne 2n-5$ implies $\Falbt{z'}{x},\Falbt{z'}{y}\notin\A$ by \Cref{remark:F_if_then_A}\ref{y_z_2n-1_2n}. This means that $\Falbt{z'}{x},\Falbt{z'}{y}\in\BC$ with $x,y<z'$. If $z=2n-1$, then $z<z'$ and $\Falbt{z'}{z}\in\BC$; if $z=2n$, then $\Falbt{z'}{z}\in\C$. By \Cref{claim:not_spanning_B} (for $\al=z'$), $F$ is not a spanning facet in both cases.
\end{proof}

	Since $F\in\B$, $F$ satisfies one of the conditions from $(\B_1)$ to $(\B_9)$.
\begin{enumerate}[label=(\arabic*)]

    \item Let $F$ satisfy $(\B_1)$ or $(\B_2)$. Then $F^c=(x,x+1,z)$, where $x$ is odd, $x\le 2n-5$ and $z\in\{2n-1,2n\}$. If $x\le 2n-7$, then $F$ is not a spanning facet by \Cref{claim:B_x_odd}, a contradiction. Thus $x=2n-5$. Note that $z\in\{\omega_t,\omega_t'\}$.

	Suppose $z=\omega_t$. Then $F^c=(2n-5,2n-4,\omega_t)$ and $2n-3\in F$. Since $\mathcal{L}_n^t[(\Falbt{2n-3}{2n-4})^c]=\mathcal{L}_n^t[\{2n-5,2n-3,\omega_t\}]$ is connected, it follows that $\Falbt{2n-3}{2n-4}\notin\mdg$. Further, $(\Falbt{2n-3}{\omega_t})^c=(2n-5,2n-4,2n-3)$ implies $\Falbt{2n-3}{\omega_t}\notin\mdg$ by \Cref{proposition:not_a_facet_x+3_x+4}\ref{z<=x+2}. We have $(\Falbt{2n-3}{2n-5})^c=(2n-4,2n-3,\omega_t)$. Using $2n-4\nsim 2n-3$ and $2n-4\nsim\omega_t$, we get $\Falbt{2n-3}{2n-5}\in\mdg$. Clearly, $\Falbt{2n-3}{2n-5}$ satisfies $(\B_9)$ and $2n-5<2n-3$. By \Cref{claim:not_spanning_B} (for $\al=2n-3$), $F$ is not a spanning facet, a contradiction. 
    Hence $z=\omega_t'$. This gives  $F^c=(2n-5,2n-4,\omega_t')$, and therefore $F$ satisfies $(\Sp_8)$.
    
    \item Let $F$ satisfy $(\B_3)$ or $(\B_4)$. Then $F^c=(x,x+2,z)$, where $1\le x\le 2n-4$, $x\notin\{2,2n-5\}$ and $z\in\{2n-1,2n\}$. If $x$ is odd, then $x\le 2n-7$, and thus $F$ is not a spanning facet by \Cref{claim:B_x_odd}, a contradiction. This means that $x$ is even and $4\le x\le 2n-4$.

	Suppose $x=2n-4$. If $F$ satisfies $(\B_3)$, then $z=2n-1$ and $x\le 2n-4-2t$, which implies $t=0$; if $F$ satisfies $(\B_4)$, then $z=2n$ and $x\le 2n-6+2t$, which implies $t=1$. In either case, $z=\omega_t$. Therefore $F^c=(2n-4,2n-2,\omega_t)$ and $\omega_t'\in F$. Note that $\mathcal{L}_n^t[(\Falbt{\omega_t'}{\omega_t})^c]=\mathcal{L}_n^t[\{2n-4,2n-2,\omega_t'\}]$ and $\mathcal{L}_n^t[(\Falbt{\omega_t'}{2n-4})^c]=\mathcal{L}_n^t[\{2n-2,2n-1,2n\}]$ are connected. It follows that $\Falbt{\omega_t'}{\omega_t},\Falbt{\omega_t'}{2n-4}\notin\mdg$. Moreover, $(\Falbt{\omega_t'}{2n-2})^c=(2n-4,2n-1,2n)$. Since $2n-4\nsim 2n-1$ and $2n-4\nsim2n$ by \Cref{corollary:x_sim_z_and_x_is_1_or_2}, we get $\Falbt{\omega_t'}{2n-2}\in\mdg$. By \Cref{remark:F_if_then_A}\ref{y_z_2n-1_2n}, $\Falbt{\omega_t'}{2n-2}\in\BC$. Clearly, $2n-2<\omega_t'$. From \Cref{claim:not_spanning_B} (for $\al=\omega_t'$), $F$ is not a spanning facet, a contradiction. Thus $x\ne 2n-4$, and hence $4\le x\le 2n-6$.

	Suppose $z=2n-1$. We have $4\le x<x+2\le 2n-4$ and $x,x+2\ne 2n-5$ (as $x$ is even). Using $N(2n)=\{2,2n-2-t,2n-1\}$, we get $2n\nsim x$ and $2n\nsim x+2$. Since $(\Falbt{2n}{2n-1})^c=(x,x+2,2n)$, it follows that $\Falbt{2n}{2n-1}\in\mdg$. By \Cref{proposition:if_this_then_F_in_BC}\ref{y=x+2}, $\Falbt{2n}{2n-1}\in\BC$. Therefore $F$ is not a spanning facet by \Cref{claim:B_z_2n-1_2n}\ref{claim_z_2n-1}, a contradiction. Hence $z=2n$.

	If $x=4$, then $F^c=(4,6,2n)$ and $(\Falbt{2n-1}{2n})^c=(4,6,2n-1)$. This implies $\Falbt{2n-1}{2n}=\P_3\in\C$. By \Cref{claim:B_z_2n-1_2n}\ref{claim_z_2n}, $F$ is not a spanning facet, a contradiction. Thus $x\ne 4$. 
	
	Therefore  $F^c=(x,x+2,2n)$, where $x$ is even and $6\le x\le 2n-6$. Hence $F$ satisfies $(\Sp_5)$.

    \item Let $F$ satisfy $(\B_5)$. It follows that  $F^c=(x,x+3,x+4)$, where $x$ is odd and $1\le x\le 2n-5-2t$. Here, $x+2\in F$. Since $(\Falbt{x+2}{x})^c=(x+2,x+3,x+4)$ and $(\Falbt{x+2}{x+4})^c=(x,x+2,x+3)$, \Cref{proposition:not_a_facet_x+3_x+4} implies $\Falbt{x+2}{x}$, $\Falbt{x+2}{x+4}\notin\mdg$. 
    Moreover, $\mathcal{L}_n^t[(\Falbt{x+2}{x+3})^c]=\mathcal{L}_n^t[\{x,x+2,x+4\}]$ is connected by \Cref{remark:adjacency_of_vertices}\ref{adj_1} and \ref{adj_3}. Hence $\Falbt{x+2}{x+3}\notin\mdg$. By \Cref{claim:not_spanning_B} (for $\al=x+2$), $F$ is not a spanning facet, a contradiction. This case is not possible.

    \item Let $F$ satisfy $(\B_6)$. Then $F^c=(x,x+3,2n-1)$, where $x$ is odd and $5\le x\le 2n-7$. We have $(\Falbt{2n}{2n-1})^c=(x,x+3,2n)$ with $5\le x<x+3\le 2n-4$. This gives $\Falbt{2n}{2n-1}\in\mdg$ (as $2n\nsim x$ and $2n\nsim x+3$), and $\Falbt{2n}{2n-1}\in\BC$ by \Cref{proposition:if_this_then_F_in_BC}\ref{y=x+3}. Note that $x,x+3\ne 2n-5$ (as $x+3$ is even). Hence $F$ is not a spanning facet by \Cref{claim:B_z_2n-1_2n}\ref{claim_z_2n-1}, a contradiction. This case is not possible.

	\item Let $F$ satisfy $(\B_7)$. This gives $F^c=(x,x+3,2n)$, where $x$ is odd and $1\le x\le 2n-7$.

	Suppose $x=1$. Then $F^c=(1,4,2n)$ and $2\in F$. We have $(\Falbt{2}{1})^c=(2,4,2n)$, $(\Falbt{2}{4})^c=(1,2,2n)$ and $(\Falbt{2}{2n})^c=(1,2,4)$. Observe that $\Falbt{2}{1}$, $\Falbt{2}{4}$, $\Falbt{2}{2n}\notin\mdg$. By \Cref{claim:not_spanning_B} (for $\al=2$),  $F$ is not a spanning facet, a contradiction. Thus $x\ne 1$.

	Suppose $x=3$. We get $F^c=(3,6,2n)$. Since $(\Falbt{2n-1}{2n})^c=(3,6,2n-1)$, it follows that $\Falbt{2n-1}{2n}=\P_2\in\C$. Using \Cref{claim:B_z_2n-1_2n}\ref{claim_z_2n}, we get that $F$ is not a spanning facet, a contradiction. Hence $x\ne 3$.

	Therefore $5\le x\le 2n-7$. This means that $F$ satisfies $(\Sp_6)$.

	\item Let $F$ satisfy $(\B_8)$. Then $F^c=(x,2n-1,2n)$, where $3\le x\le 2n-4$ and $x\ne 2n-5$. Suppose $x=4$. We have $F^c=(4,2n-1,2n)$ and $2\in F$. Since $\mathcal{L}_n^t[(\Falbt{2}{4})^c]=\mathcal{L}_n^t[\{2,2n-1,2n\}]$ and $\mathcal{L}_n^t[(\Falbt{2}{2n-1})^c]=\mathcal{L}_n^t[\{2,4,2n\}]$ are connected, $\Falbt{2}{4}$, $\Falbt{2}{2n-1}\notin\mdg$. Moreover, $(\Falbt{2}{2n})^c=(2,4,2n-1)$, which implies $\Falbt{2}{2n}=\P_1\in\C$. By \Cref{claim:not_spanning_B} (for $\al=2$), $F$ is not a spanning facet, a contradiction. Hence $x\ne 4$. Therefore $F$ satisfies $(\Sp_7)$.

	\item Let $F$ satisfy $(\B_9)$. It follows that $F^c=(2n-4,2n-3,\omega_t)$ and $2n-2\in F$. We have $(\Falbt{2n-2}{2n-4})^c=(2n-3,2n-2,\omega_t)$ and $(\Falbt{2n-2}{\omega_t})^c=(2n-4,2n-3,2n-2)$. Note that $\Falbt{2n-2}{2n-4}$, $\Falbt{2n-2}{\omega_t}\notin\mdg$. Further, $(\Falbt{2n-2}{2n-3})^c=(2n-4,2n-2,\omega_t)$. Using $\omega_t\nsim 2n-4$ and $\omega_t\nsim 2n-2$, we get $\Falbt{2n-2}{2n-3}\in\mdg$. By \Cref{proposition:if_this_then_F_in_BC}\ref{y=x+2}, $\Falbt{2n-2}{2n-3}\in\BC$. Since $2n-3<2n-2$, $F$ is not a spanning facet by \Cref{claim:not_spanning_B} (for $\al=2n-2$), a contradiction. This case is not possible.
\end{enumerate}

	Therefore, if $F\in\B$, then $F$ satisfies one of the conditions from $(\Sp_5)$ to $(\Sp_8)$.

	\item $F\in\C$.
	In this case, $F=\P_i$ for some $1\le i\le 5$.
\begin{claim}\label{claim:not_spanning_C}
	Let $\al\in F$ be such that each $\bt\in F^c$ satisfies one of the following conditions:
		\begin{enumerate*}[label=(\roman*), itemjoin*={;\ or\ }]
		\item\nolinebreak $\Falbt{\al}{\bt}\notin\mdg$\label{C_albt_notin_mdg}
		\item\nolinebreak $\Falbt{\al}{\bt}=\P_j$ for some $j>i$.
	\end{enumerate*}
	Then $F$ is not a spanning facet.
\end{claim}

\begin{proof}[Proof of \Cref{claim:not_spanning_C}]
	Suppose $F$ is a spanning facet. Then there exists $\bt\in F^c$ such that $\Falbt{\al}{\bt}\in\mdg$ and $\Falbt{\al}{\bt}\so F$. Thus $\bt$ does not satisfy \ref{C_albt_notin_mdg}. Hence $\Falbt{\al}{\bt}=\P_j$ for some $j>i$. By \Cref{definition:shelling_order}\ref{def_so_3}, $F\so\Falbt{\al}{\bt}$, a contradiction. This completes the proof of \Cref{claim:not_spanning_C}.
\end{proof}

	We consider the following cases.
\begin{enumerate}[label=(\arabic*)]
	\item Let $F=\P_1$. Then $F^c=(2,4,2n-1)$ and $1\in F$. Since $(\Falbt{1}{2})^c=(1,4,2n-1)$, we have $\Falbt{1}{2}=\P_4$. Observe that $\mathcal{L}_n^t[(\Falbt{1}{4})^c]=\mathcal{L}_n^t[\{1,2,2n-1\}]$ and $\mathcal{L}_n^t[(\Falbt{1}{2n-1})^c]=\mathcal{L}_n^t[\{1,2,4\}]$ are connected. It follows that $\Falbt{1}{4}$, $\Falbt{1}{2n-1}\notin\mdg$. Therefore $F$ is not a spanning facet by \Cref{claim:not_spanning_C} (for $\al=1$), a contradiction. Hence $F\ne\P_1$.

	\item Let $F=\P_2$. Then $F^c=(3,6,2n-1)$ and $4\in F$. Note that $(\Falbt{4}{3})^c=(4,6,2n-1)$ and $(\Falbt{4}{6})^c=(3,4,2n-1)$. This implies $\Falbt{4}{3}=\P_3$ and $\Falbt{4}{6}=\P_5$. Moreover, $\mathcal{L}_n^t[(\Falbt{4}{2n-1})^c]=\mathcal{L}_n^t[\{3,4,6\}]$ is connected, and hence $\Falbt{4}{2n-1}\notin\mdg$. Using \Cref{claim:not_spanning_C} (for $\al=4$), we get that $F$ is not a spanning facet, a contradiction. Thus $F\ne\P_2$.

	\item Let $F=\P_4$. Then $F^c=(1,4,2n-1)$ and $3\in F$. We have $(\Falbt{3}{1})^c=(3,4,2n-1)$, which gives $\Falbt{3}{1}=\P_5$. Further, $\mathcal{L}_n^t[(\Falbt{3}{4})^c]=\mathcal{L}_n^t[\{1,3,2n-1\}]$ and $\mathcal{L}_n^t[(\Falbt{3}{2n-1})^c]=\mathcal{L}_n^t[\{1,3,4\}]$ are connected. This implies $\Falbt{3}{4}$, $\Falbt{3}{2n-1}\notin\mdg$. By \Cref{claim:not_spanning_C} (for $\al=3$), $F$ is not a spanning facet, a contradiction. Therefore $F\ne\P_4$.
\end{enumerate}
	This means that $F\in\{\P_3,\P_5\}$, and hence $F$ satisfies $(\Sp_9)$ or $(\Sp_{10})$.
\end{enumerate}
	This completes the proof.
\end{proof}   
	
\subsubsection{Counting of spanning facets}\label{subsubsection:counting}

\Cref{lemma:S_is_spanning,lemma:spanning_in_S} imply that a facet $F\in\mdg$ is a spanning facet for the shelling order $\so$ on $\Delta_3(\mathcal{L}_n^t)$ if and only if $F\in\Sp$. Therefore, to count the number of spanning facets, it is enough to count the facets in $\Sp$. Note that the conditions $(\Sp_1)$ to $(\Sp_{10})$ are pairwise disjoint. 

Each of $(\Sp_1)$, $(\Sp_2)$ and $(\Sp_7)$ gives $2n-8$ facets, each of $(\Sp_5)$ and $(\Sp_6)$ gives $n-5$ facets, and each of $(\Sp_8)$, $(\Sp_9)$ and $(\Sp_{10})$ gives one facet.

Now, let $F$ satisfy $(\Sp_3)$. For each odd $x$ with $3 \le x \le 2n-7$, we have
$x+5 \le y \le 2n-2$. This gives $2n-6-x$ choices for $y$. Hence the number of
facets satisfying $(\Sp_3)$ is $$\sum_{x\in\{3,5,\ldots,2n-7\}}(2n-6-x)=(2n-9)+(2n-11)+\cdots+3+1=(n-4)^2.$$

Finally, let $F$ satisfy $(\Sp_4)$. For each even $x$ with $4 \le x \le 2n-6$, we have
$x+3 \le y \le 2n-2$ and $y \neq x+4$. This implies that there are $2n-5-x$ choices for $y$.
Therefore, the number of facets satisfying $(\Sp_4)$ is
$$\sum_{x\in\{4,6,\ldots,2n-6\}} (2n-5-x)
= (2n-9)+(2n-11)+\cdots+3+1
= (n-4)^2.$$
Consequently, $$|\Sp|=3(2n-8)+2(n-4)^2+2(n-5)+3=2n^2-8n+1.$$

\begin{proof}[Proof of \Cref{theorem:main_ladders}]
	We proved in \Cref{subsection:shelling_order_ladders} that $\so$ is a shelling order on $\Delta_3(\mathcal{L}_n^t)$ for $n\ge 5$ and $t\in\{0,1\}$. Therefore $\Delta_3(\mathcal{L}_n^t)$ is shellable. In \Cref{subsubsection:counting}, we determined that $\Delta_3(\mathcal{L}_n^t)$ has exactly $2n^2-8n+1$ spanning facets with respect to the shelling order $\so$. 
	By \Cref{theorem:wedge}, \[\Delta_3(\mathcal{L}_n^t)\simeq\bigvee_{2n^2-8n+1}\mathbb{S}^{2n-4}.\qedhere\]
\end{proof}

\section{Conclusion and future directions}\label{section:conclusion}

In this article, we have proved that $\Delta_3(P_2\square C_n)$ and $\Delta_3(M_{2n})$ are shellable for $n\geq 5$. This answers the question of Agarwal et al.\ \cite[Question~9.3]{Agarwal_ladders_2026} affirmatively for $k=3$. Moreover, we characterized and counted the spanning facets for the shelling order $\so$, which gives the number of spheres in the homotopy type of these complexes.

For $4\leq k\leq 2n-5$, the question remains open in general.  It would be interesting to see whether an order similar to $\so$ works for these values of $k$.

Another natural direction is to study the $k$-cut complexes of $P_m\square C_n$ for $m\geq 3$. Since $P_m\square C_n$ is $3$-connected, the induced subgraph on any $k\geq mn-2$ vertices is connected, and hence $\Delta_k(P_m\square C_n)$ is the void complex. For $3\le m\le7$, $3\le n\le 8$ and  $3\leq k\leq mn-3$, we searched for shelling orders of $\Delta_k(P_m\square C_n)$  using SageMath. The results are listed in \Cref{tab:PmCn}.

\begin{table}[ht]
	\centering
	\footnotesize
	\setlength{\tabcolsep}{2.5pt}
	\renewcommand{\arraystretch}{1.3}
	\setcellgapes{2pt}\makegapedcells
	\begin{tabular}{|c|*{6}{c|c|}}
		\hline
		\multirow{2}{*}{\diagbox[height=3.1em]{$m$}{$n$}}
		& \multicolumn{2}{c|}{$3$}
		& \multicolumn{2}{c|}{$4$}
		& \multicolumn{2}{c|}{$5$}
		& \multicolumn{2}{c|}{$6$}
		& \multicolumn{2}{c|}{$7$}
		& \multicolumn{2}{c|}{$8$} \\ \cline{2-13}
		& F & NF & F & NF & F & NF & F & NF & F & NF & F & NF \\ \hline
		$3$
		& $4,5,6$ & $3$
		& $6,7$ & \makecell{$3,4,5$,\\ $8,9$}
		& \makecell{$3,4,5$,\\ $6,8$} & \makecell{$7,9,10$,\\ $11,12$}
		& \makecell{$3,4,5$,\\ $6,7$} & \makecell{$8,9,10$,\\ $11,\ldots,15$}
		& \makecell{$3,4,5,6$,\\ $7,8,9$} & \makecell{$10,11$,\\ $12,\ldots,18$}
		& \makecell{$3,4,5,6$,\\ $7,8,9$} & $10$
		\\ \hline
		$4$
		& \makecell{$4,5,6$,\\ $7,9$} & $3,8$
		& $6,7$ & \makecell{$3,4,5,8$,\\ $9,\ldots,13$}
		& \makecell{$3,4,5$,\\ $6,8$} & \makecell{$7,9,10$,\\ $11,\ldots,17$}
		& \makecell{$3,4,5$,\\ $6,7$} & $8,9$
		& \makecell{$3,4,5$,\\ $6,7$} & \makecell{$21,22,23$,\\ $24,25$}
		& $3,4,5$ & 
		\\ \hline
		$5$
		& \makecell{$4,5,6$,\\ $7,9,12$} & \makecell{$3,8,10,11$}
		& $6,7$ & \makecell{$3,4,5,8$,\\ $9,\ldots,17$}
		& \makecell{$3,4,5$,\\ $6,8$} & $7$
		& \makecell{$3,4,5$,\\ $6$} & & \makecell{$3,4,5$,\\ $6$} & & $3,4,5$ &
		\\ \hline
		$6$
		& \makecell{$4,5,6$,\\ $7,9,15$} & \makecell{$3,8,10,11,$\\ $12,13,14$}
		& $6,7$ & \makecell{$3,4,5$,\\ $8,9$}
		& $3,4,5$ & & $3,4,5$ & & $3,4,5$ & & $3,4,5$ &
		\\ \hline
		$7$
		& \makecell{$4,5,6$,\\ $7,9,18$} & \makecell{$3,8,10$,\\ $11,\ldots,17$}
		& $6,7$ & \makecell{$3,4,5,21$,\\ $22,\ldots,25$}
		& $3,4,5$ & & $3,4,5$ & & $3,4$ & & $3,4$ &
		\\ \hline
	\end{tabular}
	\medskip
	\caption{Values of $k$ $(3\le k\le mn-3)$ for which a shelling order of $\Delta_k(P_m\square C_n)$ was found (F) or not found (NF). For the missing values of $k$ in this range, the computation could not be completed.}
	\label{tab:PmCn}
\end{table}

Observe that the values of $k$ for which a shelling order was found need not be consecutive. The data in \Cref{tab:PmCn} suggest the following question.

\begin{question}
	Let $m\geq 3$ and $n\geq 3$. For which values of $k$ with $3\le k\le mn-3$ is $\Delta_k(P_m\square C_n)$ shellable?
\end{question}

\section*{Acknowledgement}
The first author is supported by the HTRA fellowship of IIT Mandi, India.  The authors also acknowledge the use of Claude to assist with language improvement and grammatical corrections.

\section*{Data Availability} No data has been generated in the writing of this paper.

\section*{Conflict of interest} The authors declare that they have no conflict of interest.

\bibliographystyle{abbrv}
\bibliography{ref}

\end{document}